\documentclass[12pt,oneside]{article}
\usepackage[T1]{fontenc}
\usepackage{lmodern}
\usepackage{fancyhdr,authblk}
\usepackage[margin=1in]{geometry}
\usepackage{amsmath,amssymb,amsthm,mathtools,booktabs,array}
\usepackage{microtype}
\usepackage[square,authoryear]{natbib}
\usepackage{xcolor}
\usepackage[colorlinks=true,linkcolor=blue,citecolor=blue,urlcolor=blue]{hyperref}
\usepackage{enumitem}
\setlist[enumerate]{itemsep=3pt,topsep=5pt}
\numberwithin{equation}{section}
\newtheorem{theorem}{Theorem}[section]
\newtheorem{proposition}[theorem]{Proposition}
\newtheorem{lemma}[theorem]{Lemma}
\newtheorem{corollary}[theorem]{Corollary}
\theoremstyle{remark}
\newtheorem{remark}[theorem]{Remark}

\newcommand{\PP}{\mathcal P_{q,K}}
\newcommand{\E}{\mathbb E}
\newcommand{\Prb}{\mathbb P}
\newcommand{\R}{\mathbb R}
\newcommand{\ind}{\mathbf 1}
\newcommand{\TV}{d_{\mathrm{TV}}}
\newcommand{\KL}{D_{\mathrm{KL}}}
\newcommand{\sig}{\sigma_P}
\newcommand{\hsig}{\widehat\sigma_n}

\newcommand{\CI}{\widehat{\mathrm{CI}}_{n,\alpha}}
\newcommand{\Width}{\operatorname{Width}\mathchoice{\left(\CI\right)}{(\CI)}{(\CI)}{(\CI)}}
\newcommand{\CIRM}{\widehat{\mathrm{CI}}_{n,\alpha}^{\mathrm{RM}}}
\newcommand{\WidthRM}{\operatorname{Width}\mathchoice{\left(\CIRM\right)}{(\CIRM)}{(\CIRM)}{(\CIRM)}}
\DeclareMathOperator{\Pois}{Poisson}
\DeclareMathOperator{\Bin}{Binomial}
\title{Fundamental Limits and Surprises in\\ Statistical Inference for Mean}
\author{Arun Kumar Kuchibhotla}
\affil{Department of Statistics \& Data Science, Carnegie Mellon University}
\date{}

\begin{document}
\maketitle

\begin{abstract}
Constructing confidence intervals for the mean is a fundamental problem and a core component of several methods in Statistics and Machine Learning.
While a finite-sample valid inference is not possible generally, it is known that a known upper bound on an absolute central moment of order $q>2$ permits finite-sample uniformly valid confidence intervals for the mean whose width asymptotically matches that of the Wald interval. This first-order conclusion builds on the bounded-data methods of \citet{RW2000} and \citet{AM2026}, extended using truncation and bias control, and the conditional-moment construction of \citet{RM2026}. We study the second-order behavior, distinguishing expected width, pointwise width bounds, and uniform concentration of width. Every uniformly valid interval has expected width at least of order $K n^{-1+1/q}$ at a point mass, where $K^q$ bounds the absolute central moment. Together with the Gaussian location lower bound, this identifies the two-scale minimax expected-width rate $r_n(P)=\sigma_Pn^{-1/2}+K n^{-1+1/q}$ over variance-restricted subclasses. An inflated Wald interval attains this rate with the optimal Gaussian coefficient and a random coefficient on the second term with a uniformly bounded second moment; this only serves a theoretical purpose but is not practical. On the other hand, none of the existing confidence intervals in the literature attain this two-scale width uniformly. Finally and more interestingly, no uniformly valid interval can have its width, divided by $r_n(P)$, converge uniformly over the model to a finite constant, or to a uniformly bounded deterministic profile. We extend the analysis to bounded observations and relate second-order widths to convolution bounds for estimating the standard deviation.
\end{abstract}

\section{Introduction}
Suppose $X_1, \ldots, X_n$ are independent and identically distributed (IID) from a distribution $P$ with mean $\mu_P$. Constructing a confidence interval for the mean $\mu_P$ is a familiar problem and has several solutions in the literature starting from the Wald interval. Setting the sample standard deviation as
\[
\widehat{\sigma}_n^2 := \frac{1}{n}\sum_{i=1}^n (X_i - \overline{X}_n)^2\quad\mbox{with}\quad \overline{X}_n := \frac{1}{n}\sum_{i=1}^n X_i,
\]
the classical self-normalized CLT implies
\begin{equation}\label{eq:self-normalized-CLT}
\frac{n^{1/2}(\overline{X}_n - \mu_P)}{\widehat{\sigma}_n} ~\overset{d}{\to}~ N(0, 1),\quad\mbox{as}\quad n\to\infty,
\end{equation}
under certain regularity (integrability) conditions on the distribution $P$; see, for example, Theorem 1.4 of~\cite{BG1996}. Setting $z_{\alpha/2} = \Phi^{-1}(1-\alpha/2)$ for $\Phi(\cdot)$ representing the CDF of the standard normal distribution, limit result~\eqref{eq:self-normalized-CLT} yields
\[
\widehat{\mathrm{CI}}_{n,\alpha}^{\mathtt{Wald}} := \left[\overline{X}_n \pm \frac{\widehat{\sigma}_nz_{\alpha/2}}{\sqrt{n}}\right],
\]
satisfies
\begin{equation}\label{eq:Wald-coverage-guarantee}
\liminf_{n\to\infty}\,\mathbb{P}_P\left(\mu_P \in \widehat{\mathrm{CI}}_{n,\alpha}^{\mathtt{Wald}}\right) = 1 - \alpha,
\end{equation}
for all distributions $P$ satisfying the regularity conditions for~\eqref{eq:self-normalized-CLT}. Interestingly, these regularity conditions do not even require a finite variance condition; they do not even require finite first moment but for our problem let us consider distributions that are integrable. For example, Corollary 1.5 shows that~\eqref{eq:self-normalized-CLT} holds as long as the distribution $P$ satisfies
\begin{equation}\label{eq:pointwise-requirement-for-CLT}
\lim_{\tau\to\infty}\, \frac{\tau^2\mathbb{P}_P(|X - \mu_P|^2 > \tau^2)}{\mathbb{E}_P[|X - \mu_P|^2\mathbf{1}\{|X - \mu_P|^2 \le \tau^2\}]} ~=~ 0.
\end{equation}
Also, see~\cite{GineGotzeMason1997} for necessary and sufficient conditions for asymptotic normality of the Student's $t$-statistic.
Results~\eqref{eq:self-normalized-CLT},~\eqref{eq:Wald-coverage-guarantee} and requirement~\eqref{eq:pointwise-requirement-for-CLT} are pointwise (in $P$) statements, i.e., they fix the distribution $P$ while the sample size diverges to $\infty$. When considering uniform in $P$ statements, they can be misleading. For example, it is easy to see that the Bernoulli distribution with success probability $p$ satisfies~\eqref{eq:pointwise-requirement-for-CLT} for all $p\in[0, 1]$; in fact, the ratio in~\eqref{eq:pointwise-requirement-for-CLT} converges to zero uniformly in $p\in[0, 1]$. However, 
\[
\inf_{p\in[0,1]}\,\mathbb{P}_p(p\in\widehat{\mathrm{CI}}_{n,\alpha}^{\mathtt{Wald}}) = 0\quad\mbox{for all}\quad n\ge 2.
\]
This can be seen by considering $p = \lambda/n$ and letting $\lambda$ converge to zero. Theorem 1.4 of~\cite{BG1996} can be used to derive a collection $\mathcal{P}_{\mathtt{CLT}}$ of distributions on the real line such that
\begin{equation}\label{eq:uniformly-valid-inference}
\liminf_{n\to\infty}\,\inf_{P\in\mathcal{P}_{\mathtt{CLT}}}\,\mathbb{P}_{P}\left(\mu_P \in \widehat{\mathrm{CI}}_{n,\alpha}^{\mathtt{Wald}}\right) = 1 - \alpha\quad\mbox{for all}\quad \alpha\in[0, 1].
\end{equation}
Theorem 2 of~\cite{robinson2005self} can be used to provide a refined control on the coverage for the same collection of distributions $\mathcal{P}_{\mathtt{CLT}}$. The argument for requiring uniformly in inference or asymptotics (in general) goes at least as back to~\citet[pg. 250]{Wolfowitz65}.

Note that if the distribution $P$ has a finite variance $\sigma_P^2 > 0$ then by the law of large numbers for $\widehat{\sigma}_n$, the width of the Wald interval satisfies
\begin{equation}\label{eq:width-asymptotics}
\frac{n^{1/2}\mathrm{Width}(\widehat{\mathrm{CI}}_{n,\alpha}^{\mathtt{Wald}})}{2\sigma_Pz_{\alpha/2}} = \frac{\widehat{\sigma}_n}{\sigma_P} \overset{p}{\to} 1\quad\mbox{as}\quad n\to\infty.
\end{equation}

Unfortunately, $\mathcal{P}_{\mathtt{CLT}}$ is hard to describe to a practitioner. For example, $\mathcal{P}_{\mathtt{CLT}}$ does not contain the collection of all distributions supported on the compact interval $[0, 1]$. Statisticians rely on asymptotic coverage guarantees such as~\eqref{eq:uniformly-valid-inference} because they could be attained in a completely data-driven way without requiring further knowledge on the underlying data-generating process. If we know that the random variables are bounded with a known lower and upper bound, then finite-sample valid confidence intervals can be constructed; this follows from classical Hoeffding, Bernstein, and Bennett inequalities. In fact, just the knowledge of an upper bound on variance implies a finite-sample valid confidence interval via Chebyshev's inequality. While the knowledge of such bounds is arguable, researchers have constructed numerous confidence intervals for mean under the knowledge of such bounds. The question of best possible (asymptotic) width of a valid confidence interval for mean of distributions on $[0, 1]$ was studied by~\cite{RW2000}. They proved, in particular, that it is possible to construct confidence intervals that are uniformly valid over all distributions supported on $[0, 1]$ and matches the Wald interval in width (i.e., satisfying~\eqref{eq:width-asymptotics}) for each such distribution. Unfortunately, the latter part of width asymptotics is a pointwise in $P$ statement and does not hold for distributions $P$ with variance converging to zero, i.e., if $\mathcal{P}_{[0, 1]}$ is the collection of all distributions supported on $[0, 1]$, then the confidence interval $\widehat{\mathrm{CI}}_{n,\alpha}^{\mathtt{RW}}$ constructed in~\cite{RW2000} satisfies as $n\to\infty$,
\begin{equation}\label{eq:pointwise-width-asymptotic}
\mathbb{P}_P\left(\left|\frac{n^{1/2}\mathrm{Width}(\widehat{\mathrm{CI}}_{n,\alpha}^{\mathtt{RW}})}{2\sigma_Pz_{\alpha/2}} - 1\right| > \varepsilon\right) \to 0\quad\mbox{for all }P\in\mathcal{P}_{[0, 1]}\mbox{ with }\sigma_P > 0, \varepsilon > 0. 
\end{equation}
But 
\[
\sup_{P\in\mathcal{P}_{[0,1]},\sigma_P > 0}\,\mathbb{P}_P\left(\left|\frac{n^{1/2}\mathrm{Width}(\widehat{\mathrm{CI}}_{n,\alpha}^{\mathtt{RW}})}{2\sigma_Pz_{\alpha/2}} - 1\right| > \varepsilon\right) \to 1\quad\mbox{as}\quad n\to\infty.
\]
This can also be seen by consider the Bernoulli distributions with success probability converging to zero. In these cases, the sample mean converges to the population mean at a rate faster than $n^{1/2}$ because $\sigma_P$ converges to zero and once $\sigma_P$ converges to zero fast enough, the Wald intervals width is too optimistic to achieve. Consequently,~\cite{RW2000} do not characterize the second-order behavior of the width of confidence intervals. 
Recent works~\cite{AM2026,MTR2026betting,MTR2026variance,RM2026} have constructed similar practically better confidence intervals than~\cite{RW2000} and also extended the construction to unbounded random variables with a known upper bound on the $q$-th central absolute moment. The conclusion in all these papers is that the width of their confidence intervals satisfies~\eqref{eq:pointwise-width-asymptotic}. 

The aim of the current note is to study the behavior of width of uniformly valid confidence intervals, {\em uniformly} over different collections of distributions. There are some interesting surprises from the obtained results. For known constants $2<q<\infty$ and $K>0$, we consider the collection of distributions
\begin{equation}\label{eq:model}
\PP=\left\{P:\ \mu_P=\int x\,dP\left(x\right)\in\R,\quad
\int |x-\mu_P|^q\,dP\left(x\right)\le K^q\right\}.
\end{equation}
We identify the optimal width (rate-wise) width any valid confidence interval can achieve at a distribution $P\in\PP$ is $r_n(P) = \sigma_P/n^{1/2} + K/n^{1-1/q}$, i.e., there exists a confidence interval $\widehat{\mathrm{CI}}_{n,\alpha}$ satisfying
\[
\liminf_{n\to\infty}\,\inf_{P\in\PP}\,\mathbb{P}_P\left(\mu_P \in \widehat{\mathrm{CI}}_{n,\alpha}\right) \ge 1 - \alpha,
\]
and for some constant $C_{q,\alpha}$ (depending only on $q, \alpha$)
\[
\limsup_{n\to\infty}\, \sup_{P\in\PP}\, \frac{\mathbb{E}_P[\mathrm{Width}(\widehat{\mathrm{CI}}_{n,\alpha})]}{2\sigma_Pz_{\alpha/2}/\sqrt{n} + C_{q,\alpha}Kn^{-1+1/q}} \le 1. 
\]
However, there {\em cannot} be a confidence interval $\widetilde{\mathrm{CI}}_{n,\alpha}$ sequence satisfying {\em simultaneously}
\begin{equation}\label{eq:coverage-over-q-K}
    \liminf_{n\to\infty}\,\inf_{P\in\PP}\,\mathbb{P}_P\left(\mu_P \in \widetilde{\mathrm{CI}}_{n,\alpha}\right) \ge 1 - \alpha,
\end{equation}
and for some constants $c_1, c_2 \in (0,\infty)$
\begin{equation}\label{eq:uniform-width-over-q-K}
    \limsup_{n\to\infty}\,\sup_{P\in\PP}\,\mathbb{P}_P\left(\mathrm{Width}(\widetilde{\mathrm{CI}}_{n,\alpha}) \ge c_1\frac{\sigma_P}{n^{1/2}} + c_2\frac{K}{n^{1-1/q}}\right) = 0.
\end{equation}
In words, we can get a control on the expectation but there is no finite deterministic bound on the width of the confidence interval, i.e., the width cannot asymptote with any deterministic sequence uniformly over all $P\in\PP$. Moreover, there has to be some randomness left in the width after proper scaling. A pointwise (in $P$) study of the width paints a completely different picture. For any distribution $P$ with $\sigma_P > 0$, one can construct a confidence interval whose width asymptotes (in probability) with $2\sigma_P z_{\alpha/2}/\sqrt{n}$ and for any distribution with $\sigma_P = 0$ (i.e., point masses), the width asymptotes with $C_{q,K}Kn^{-1 + 1/q}$. These surprises continue to hold when $q = \infty$, i.e., the case of bounded random variables.

\section{The model and the first-order benchmark}
Recall the definition of $\PP$ from~\eqref{eq:model}.
We assume access to observations $X_1,\ldots,X_n$ independent with common distribution $P\in\PP$.
Write $\sig^2=\operatorname{Var}_P(X)$; in particular, $0\le\sig\le K$.
The confidence level is $1-\alpha$, with $0<\alpha<1$, is fixed throughout. All constants may depend on $q$ and $\alpha$. No assertion below is uniform as $\alpha$ tends to zero, but some of the results are finite-sample in nature and can allow for $\alpha$ tending to zero.

A confidence interval $\CI=[L_n,U_n]$ is \emph{honest} if
\begin{equation}\label{eq:honesty}\tag{UnifValid}
\inf_{P\in\PP}\Prb_P\left(\mu_P\in \CI\right)\ge 1-\alpha
\qquad\text{for every }n\ge1.
\end{equation}
Unless stated otherwise, intervals may use auxiliary randomness independent of the data; $\Prb_P(\cdot)$ and $\E_P[\cdot]$ include that randomness. A nonrandomized interval is a measurable function of the data alone. Throughout, we use the notation:
\begin{equation}\label{eq:scales}
\Width=U_n-L_n,\qquad
z_{\alpha/2}=\Phi^{-1}\left(1-\alpha/2\right).
\end{equation}
More generally, $z_u=\Phi^{-1}(1-u)$ is an upper-tail Gaussian quantile. Define
\begin{equation}\label{eq:oracle}
\begin{aligned}
r_n\left(P\right) ~&=~ \frac{\sig}{\sqrt n}+\frac{K}{n^{1-1/q}},\\
w_n\left(P;c_1,c_2\right)~&=~ c_1\frac{2z_{\alpha/2}\sig}{\sqrt n}+c_2\frac{K}{n^{1-1/q}}.
\end{aligned}
\end{equation}
Thus $c_1=1$ corresponds to the usual Gaussian width (i.e., the asymptotic width of the Wald interval), and $c_2$ multiplies the full-width contribution of the moment term.

The calibration principle of \citet[Section~4]{RW2000} and the Gaussian approximation bounds of \citet{AM2026} give finite-sample valid, first-order Gaussian-efficient intervals for bounded observations. Truncation, bias control, and moment-based variance bounds extend this conclusion to $\PP$. Theorem~\ref{thm:truncation} in Appendix~\ref{app:truncation} gives one such construction.

Related first-order results include the Gaussian-efficient intervals of \citet[Propositions~3.4--3.5]{DGG2025} under a known bound on standardized kurtosis, and, for a known bounded range, Gaffke's interval as analyzed by \citet{Ming2026} and the betting construction of \citet{MTR2026betting}. A standardized-kurtosis bound essentially implies~\eqref{eq:pointwise-requirement-for-CLT} and excludes the rare-contamination sequences allowed by \eqref{eq:model}. Section~\ref{sec:infiniteq} discusses the bounded-data comparisons, including Gaffke's $1/n$ width at point masses.

\citet[Theorem 5.1]{RM2026} instead work directly under a conditional central-moment assumption. Their finite-sample guarantee is uniform over adapted common-mean sequences for which $X_i-\mu$ are martingale differences and
\[
\E\bigl[|X_i-\mu|^q\mid\mathcal F_{i-1}\bigr]\le K^q
\quad\text{almost surely for every }i.
\]
This model contains the IID class considered here.

At each fixed $P\in\PP$ with $\sig>0$, the interval in \citet{RM2026} satisfies
\begin{equation}\label{eq:RMfirst}
\begin{aligned}
\sqrt n\left(\overline{X}_n-L_n\right)&\longrightarrow z_{\alpha/2}\sig,\\
\sqrt n\left(U_n-\overline{X}_n\right)&\longrightarrow z_{\alpha/2}\sig
\end{aligned}
\qquad\text{almost surely as }n\to\infty.
\end{equation}
Thus its width is asymptotic to $2z_{\alpha/2}\sig/\sqrt n$. Proposition~\ref{prop:RM} studies its second-order width using the formula in Appendix~E.2 of~\cite{RM2026}.

For a fixed $P$ with positive variance, $K n^{-1+1/q}=o(n^{-1/2})$. The two terms in \eqref{eq:oracle} become comparable along sequences $P_n$ of distributions in $\PP$ with
\begin{equation}\label{eq:transition}
\sigma_{P_n}\asymp \frac{K}{n^{1/2-1/q}}.
\end{equation}
First-order efficiency at fixed positive-variance laws does not determine the width in this transition or at point masses.

Other width-optimality results use different restrictions or asymptotic regimes. \citet{HMN2026} characterize sub-Gaussian inference under effective-mass conditions, while \citet{DBJ2025} study optimal interval widths in high-confidence asymptotics. Here the confidence level is fixed, and the absolute central-moment bound allows arbitrarily rare contamination.

\section{Fuk--Nagaev inequalities and width guarantees}
For iid observations from $P\in\PP$, the Fuk--Nagaev inequality separates a variance contribution from a moment contribution; see \citet{FN1971} and \citet[equation (1.7)]{Rio2017}. A sharper version follows from \citet[Corollary~3.2]{Rio2017}. With
\[
\beta_q=1+\min\{1/5,1/q\}+1/q,
\]
it implies
\begin{equation}\label{eq:Rio}
\Prb_P\left(|\overline{X}_n-\mu_P|>
\sig\sqrt{\frac{2\log\left(2/\alpha\right)}n}
+\frac{K}{n^{1-1/q}}\left[\beta_q\left(2/\alpha\right)^{1/q}
+\ind_{\{q>3\}}\frac e3\log\left(2/\alpha\right)\right]\right)
\le\alpha.
\end{equation}
The bound is an oracle statement because $\sig$ is unknown, and its coefficient $\sqrt{2\log(2/\alpha)}$ differs from the Gaussian quantile $z_{\alpha/2}$. Inequality~\eqref{eq:Rio} motivates the width scalings defined in~\eqref{eq:oracle}.

For an honest interval sequence, we compare four requirements on a proposed width bound $w_n(P;c_1,c_2)$. In each criterion, the constants $c_1,c_2\ge0$ are independent of $n$ and $P$:
\begin{alignat}{2}
\sup_{P\in\PP}\bigl\{\E_P\Width-w_n\left(P;c_1,c_2\right)\bigr\}
&\le0
&&\qquad\left(n\ge1\right);\label{eq:expectedcriterion}\\
\sup_{P\in\PP}\Prb_P\left(\Width>w_n\left(P;c_1,c_2\right)\right)
&\le\delta
&&\qquad\left(n\ge1\right);\label{eq:fixedtail}\\
\Prb_P\left(\Width>w_n\left(P;c_1,c_2+\varepsilon\right)\right)
&\longrightarrow0
&&\qquad\left(P\text{ fixed},\ \varepsilon>0\right);\label{eq:pointwisecriterion}\\
\sup_{P\in\PP}\Prb_P\left(\Width>w_n\left(P;c_1,c_2+\varepsilon\right)\right)
&\longrightarrow0
&&\qquad\left(\varepsilon>0\right).\label{eq:uniformcriterion}
\end{alignat}
In \eqref{eq:fixedtail}, the tail probability $\delta\in(0,1)$ is prescribed, and the coefficients may depend on it. In \eqref{eq:pointwisecriterion}--\eqref{eq:uniformcriterion}, the same pair $(c_1, c_2)$ must work for every $\varepsilon>0$, with limits as $n\to\infty$. The uniform condition \eqref{eq:uniformcriterion} implies \eqref{eq:pointwisecriterion} and, after replacing $c_2$ by $c_2+\varepsilon$, the fixed-tail bound \eqref{eq:fixedtail} for all sufficiently large $n$. The distinction is that \eqref{eq:fixedtail} permits the coefficients to grow as $\delta$ decreases, whereas \eqref{eq:uniformcriterion} requires a fixed pair with uniformly vanishing exceedance probability.

For existence of some finite $c_2$, the slack $\varepsilon$ can be absorbed into that constant. It matters when identifying the sharp limiting coefficient. For example, an expansion $\Width=w_n(P;c_1,c_2)+o_P(K n^{-1+1/q})$ at each fixed $P$ implies \eqref{eq:pointwisecriterion}, although a positive vanishing remainder can keep the width above the exact threshold $w_n(P;c_1,c_2)$. This is why \eqref{eq:pointwisecriterion} is used to define the sharp frontier in Proposition~\ref{prop:pointwise}.

We will prove that \eqref{eq:expectedcriterion}--\eqref{eq:pointwisecriterion} are attainable with $c_1=1$, whereas \eqref{eq:uniformcriterion} is impossible for every finite pair $(c_1,c_2)$.

\section{Lower bounds for expected width}\label{sec:lower}
Define, for $0<\gamma<1$,
\begin{equation}\label{eq:dn}
d_n\left(\gamma\right)=K\left[
\gamma^{1/n}+\frac{\gamma^{q/n}}{\left(1-\gamma^{1/n}\right)^{q-1}}
\right]^{-1/q}.
\end{equation}
For fixed $\gamma$, $n^{1-1/q}d_n(\gamma)/K\to\{\log(1/\gamma)\}^{1-1/q}$ as $n\to\infty$. We use the notation $\delta_x$ to denote the Dirac distribution concentrated at $x$. Its central absolute moment is zero, so $\delta_x\in\mathcal P_{q,K}$ for every $q>0$ and $K\ge0$. We use the convention $N(\mu,0)=\delta_\mu$.

\begin{theorem}[Gaussian and point-mass lower bounds]\label{thm:lower}
Suppose $\CI$ satisfies \eqref{eq:honesty}.
\begin{enumerate}[label=(\roman*)]
\item Let $\mathcal N=\{N(\mu,v^2):\mu\in\R,\ v>0\}$ be the collection of all nondegenerate normal distributions. For every $v>0$ such that $N(0,v^2)\in\PP$,
\begin{equation}\label{eq:Gaussianlower}
\sup_{\substack{P\in\mathcal N\cap\PP\\\sig\le v}}\E_P\Width\ge 2z_{\alpha/2}\frac v{\sqrt n}.
\end{equation}
This assertion permits randomized intervals.
\item If $\CI$ is nonrandomized, then for every $x\in\R$,
\begin{equation}\label{eq:atomlower}
\begin{aligned}
\operatorname{Width}\left(\CI\left(x,\ldots,x\right)\right)&\ge 2d_n\left(\alpha\right),\\
\liminf_{n\to\infty}\frac{n^{1-1/q}\E_{\delta_x}\Width}{K}&\ge 2\{\log\left(1/\alpha\right)\}^{1-1/q}.
\end{aligned}
\end{equation}
\item For randomized intervals, the following bound holds:
\begin{equation}\label{eq:randomatomlower}
\begin{aligned}
\E_{\delta_x}\Width
&\ge 2\alpha\int_0^{\log\left(1/\alpha\right)}e^t d_n\left(e^{-t}\right)\,dt\\
&\ge 2\sup_{\alpha<\gamma<1}\left(1-\frac\alpha\gamma\right)d_n\left(\gamma\right).
\end{aligned}
\end{equation}
In particular, the expectation at a point mass is bounded below by a positive multiple of $K n^{-1+1/q}$ asymptotically, even with external randomization.
\end{enumerate}
\end{theorem}

These are separate lower bounds: the Gaussian bound takes a supremum over location, while the moment bound applies at each point mass.

The point-mass argument uses the contamination principle underlying \citet{BS1956}; the known moment bound prescribed by~\eqref{eq:model} here limits the possible mean shift and gives a quantitative width cost.

To express the rate implication precisely, let $\mathfrak C_{n,\alpha}$ be the collection of nonrandomized intervals honest over the \emph{entire} class $\PP$, and define
\begin{equation}\label{eq:variancerisk}
\mathcal M_n\left(v\right)=\inf_{\CI\in\mathfrak C_{n,\alpha}}
\sup_{\substack{P\in\PP\\\sig\le v}}\E_P \Width.
\end{equation}
This distinguishes the class on which coverage is required from the subclass on which expected width is evaluated, as in the adaptation framework of \citet{CL2004}.

\begin{corollary}[Expected width at a prescribed variance scale]\label{cor:rate}
For every $v\ge0$ such that $N(0,v^2)\in\PP$,
\begin{equation}\label{eq:ratebounds}
\max\left\{\frac{2z_{\alpha/2}v}{\sqrt n},2d_n\left(\alpha\right)\right\}
\le\mathcal M_n\left(v\right)
\le\frac{2z_{\alpha/2}v}{\sqrt n}+\frac{2C_{q,\alpha}K}{n^{1-1/q}},
\end{equation}
where $C_{q,\alpha}<\infty$ is supplied by Theorem~\ref{thm:construction} below. Thus $v/\sqrt n+K n^{-1+1/q}$ is the optimal expected-width rate, also for sequences $v=v_n\to0$. With randomized intervals the same rate statement holds, using \eqref{eq:randomatomlower} for the lower bound.
\end{corollary}

\begin{remark}[Minimax and local lower bounds]\label{rem:minimaxlocal}
The Gaussian bound in~\eqref{eq:Gaussianlower} is a minimax bound over a normal location family contained in $\PP$. It does not assert the same expected-width lower bound at every fixed $P$, including at every member of that normal family. The point-mass bounds, in contrast, apply at each fixed $\delta_x$.

In their bounded-support model, \citet[Theorem~2.1 and Remark~2.2]{RW2000} obtain a width obstruction at a fixed $P$ using local asymptotic minimax theory on submodels through $P$. Appendix~\ref{app:locallower} gives a finite-sample version of this argument using a smooth tilting family within the moment class. Theorem~\ref{thm:locallower} bounds the supremum of expected width over that local family, whereas~\eqref{eq:localwidthtail} bounds a width probability under the original law $P$. These are distinct conclusions; the latter does not assert the Gaussian expected-width lower bound at every fixed $P$.
\end{remark}

\begin{remark}[The normal-submodel condition]\label{rem:normalrestriction}
For $Z\sim N(0,1)$, the condition $N(0,v^2)\in\PP$ is equivalent to $v(\E|Z|^q)^{1/q}\le K$. It therefore restricts the variance range covered by the exact Gaussian lower bound in Corollary~\ref{cor:rate}. Corollary~\ref{cor:localrate} in Appendix~\ref{app:localrate} extends the optimal expected-width rate to every $0\le v\le K$ and establishes the sharp Gaussian coefficient asymptotically, using bounded tilted submodels. This extension does not remove the normal-submodel condition from the finite-sample inequality~\eqref{eq:ratebounds}. The same local argument applies to $\mathcal P_{\infty,K}$, where no nondegenerate normal distribution is available.
\end{remark}

The \emph{pointwise} tail criterion \eqref{eq:pointwisecriterion} has the following sharp frontier.

\begin{proposition}[The pointwise width frontier]\label{prop:pointwise}
Among honest nonrandomized interval sequences, the smallest possible $c_2\ge0$ in \eqref{eq:pointwisecriterion}, for a given $c_1\ge0$, is
\begin{equation}\label{eq:pointfrontier}
F_{\mathrm{pt}}\left(c_1\right)=
\begin{cases}
\infty,&c_1<1,\\
2\{\log\left(1/\alpha\right)\}^{1-1/q},&c_1\ge1.
\end{cases}
\end{equation}
The finite minimum in \eqref{eq:pointfrontier} is attained by a single honest nonrandomized interval sequence. That same sequence satisfies
\begin{align}
\Width&=2z_{\alpha/2}\sig/\sqrt n+o_P\left(\frac{K}{n^{1-1/q}}\right)
&&\text{at every fixed }P\text{ with }\sig>0,\label{eq:ptregular}\\
\Width&=\frac{2\{\log\left(1/\alpha\right)\}^{1-1/q}K}{n^{1-1/q}}+o\left(\frac{K}{n^{1-1/q}}\right)
&&\text{at every }P=\delta_x.\label{eq:ptatom}
\end{align}
\end{proposition}

The constant in \eqref{eq:pointfrontier} is forced by point masses; at each fixed positive-variance distribution, the attaining construction has second-order coefficient zero. Appendix~\ref{app:pointwise} gives the pilot-based construction and its proof. The uniform expected-width frontier is discussed separately in~\eqref{eq:expectedfrontier}.

\section{Uniform concentration of scaled width is impossible}\label{sec:impossibility}

\begin{theorem}[No uniform finite upper constant]\label{thm:impossible}
Suppose
\begin{equation}\label{eq:asymhonest}
\liminf_{n\to\infty}\inf_{P\in\PP}\Prb_P\left(\mu_P\in \CI\right)\ge1-\alpha.
\end{equation}
There are no finite nonnegative constants $A,B$ for which
\begin{equation}\label{eq:impossiblebound}
\sup_{P\in\PP}\Prb_P\left(\Width>A\frac{\sig}{\sqrt n}+\frac{BK}{n^{1-1/q}}\right)\longrightarrow0,\quad\mbox{as}\quad n\to\infty.
\end{equation}
Consequently, \eqref{eq:uniformcriterion} is impossible for every finite pair $(c_1,c_2)$.
\end{theorem}

The result requires only uniform asymptotic coverage in \eqref{eq:asymhonest}, a weaker assumption than finite-sample honesty. An interesting implication of this result is that the limiting distribution of the properly normalized sample mean cannot be estimated uniformly consistently over $\PP$.

For $c_1\ge0$ and $c_2>0$, it also excludes uniform convergence over $P\in\PP$ of the laws of $\Width/w_n(P;c_1,c_2)$ to distributions with a common finite upper endpoint. Such convergence would give $\sup_{P\in\PP}\Prb_P(\Width>Mw_n(P;c_1,c_2))\to0$ for some finite $M$, contradicting \eqref{eq:impossiblebound} with $A=2Mc_1z_{\alpha/2}$ and $B=Mc_2$. Uniformity is essential: the interval in Theorem~\ref{thm:construction} satisfies $\Width/w_n(P;1,2C_{q,\alpha})\to1$ in probability at every fixed $P\in\PP$.

\begin{corollary}[Uniform concentration at the optimal rate]\label{cor:degenerate}
An asymptotically honest interval cannot satisfy
\begin{equation}\label{eq:degenerate}
\sup_{P\in\PP}\Prb_P\left(
\left|\frac{\Width}{r_n\left(P\right)}-a_n\left(P\right)\right|>\varepsilon\right)\to0
\qquad\text{for every }\varepsilon>0
\end{equation}
for deterministic profiles $a_n(P)$ bounded uniformly in $n,P$.
More generally, \eqref{eq:degenerate} cannot hold for any deterministic profiles if $\Width/r_n(P)$ is uniformly tight.
\end{corollary}

Here uniform tightness means 
\[
\lim_{M\to\infty}\limsup_n\sup_{P\in\PP}\Prb_P\bigl(\Width/r_n(P)>M\bigr)=0.
\]
Uniform coverage alone does not force a random width: $\overline{X}_n\pm K/\sqrt{n\alpha}$ has deterministic width and is honest. The incompatibility is between honesty, adaptation to the rate $r_n(P)$, and uniform concentration of scaled width. Uniform $O_P(r_n(P))$ bounds and fixed-$\delta$ guarantees such as \eqref{eq:fixedtail} remain possible, as Theorem~\ref{thm:construction} shows.

\section{A fixed Gaussian coefficient and a random second coefficient}\label{sec:construction}
Define the empirical standard deviation with divisor $n$ by
\[
\hsig^2=\frac1n\sum_{i=1}^n\left(X_i-\overline{X}_n\right)^2.
\]
The next result both attains the rate in Corollary~\ref{cor:rate} and locates the necessary width fluctuations on the scale $K n^{-1+1/q}$.

\begin{theorem}[An honest inflated Wald interval]\label{thm:construction}
For every $q>2$ and $0<\alpha<1$, there is a finite constant $C_{q,\alpha}$ such that
\begin{equation}\label{eq:construction}
\CI=\overline{X}_n\ \pm\left[\frac{z_{\alpha/2}\hsig}{\sqrt n}+\frac{C_{q,\alpha}K}{n^{1-1/q}}\right]
\end{equation}
satisfies \eqref{eq:honesty} for every $n\ge1$. One choice is
\[
C_{q,\alpha}=\max\left\{1,\frac{1}{\sqrt\alpha\,t_0\left(q,\alpha\right)}\right\},
\]
where the positive threshold $t_0(q,\alpha)$ is given by the closed formula \eqref{eq:explicitthreshold} in Appendix~\ref{app:coverage}. The interval has the following width properties.
\begin{enumerate}[label=(\roman*)]
\item Uniform expected width:
\begin{equation}\label{eq:constructionmean}
\E_P \Width\le\frac{2z_{\alpha/2}\sig}{\sqrt n}+\frac{2C_{q,\alpha}K}{n^{1-1/q}}
\qquad\left(P\in\PP,\ n\ge1\right).
\end{equation}
\item An exact stochastic decomposition:
\begin{equation}\label{eq:stochdecomp}
\Width=\frac{2z_{\alpha/2}\sig}{\sqrt n}
+\frac{2\left(C_{q,\alpha}+z_{\alpha/2} Z_{n,P}\right)K}{n^{1-1/q}},
\end{equation}
where
\begin{equation}\label{eq:Zmoment}
Z_{n,P}:=\frac{n^{1/2-1/q}\left(\hsig-\sig\right)}{K}\quad\mbox{satisfies}\quad \sup_{n\ge1}\sup_{P\in\PP}\E_P Z_{n,P}^2\le16.
\end{equation}
In particular, for every $0<\delta<1$,
\begin{equation}\label{eq:widthtail}
\sup_{P\in\PP}\Prb_P\left(\Width>
\frac{2z_{\alpha/2}\sig}{\sqrt n}
+\frac{2\left(C_{q,\alpha}+4z_{\alpha/2}/\sqrt\delta\right)K}{n^{1-1/q}}\right)\le\delta.
\end{equation}
\item For each fixed $P\in\PP$, $Z_{n,P}\to0$ in probability. Thus
\begin{equation}\label{eq:pointwiseconstruction}
\Width=\frac{2z_{\alpha/2}\sig}{\sqrt n}+\frac{2C_{q,\alpha}K}{n^{1-1/q}}+o_P\left(\frac{K}{n^{1-1/q}}\right)\qquad\text{as }n\to\infty.
\end{equation}
At a point mass, $\Width=2C_{q,\alpha}K n^{-1+1/q}$ exactly.
\end{enumerate}
\end{theorem}

The choice of $C_{q,\alpha}$ above is conservative and explicit. For $q\ge3$, the relative-error bounds of \citet[Theorem~1]{WH2009}, which involve an unspecified absolute constant, may yield a less conservative dependence on $\alpha$. The confidence interval given in~\eqref{eq:construction} is presented only for theoretical purposes and may not be practical given the large constants $C_{q,\alpha}$ implied by~\eqref{eq:explicitthreshold}. Nevertheless, it is (asymptotically) optimal.

The Gaussian coefficient in \eqref{eq:widthtail} is one for every $\delta$; only the second coefficient depends on the width-tail probability.

\begin{lemma}[Uniform accuracy of the empirical standard deviation]\label{lem:sd}
For all $n\ge1$ and $P\in\PP$,
\begin{equation}\label{eq:sderror}
\|\hsig-\sig\|_{L_2\left(\Prb_P\right)}\le\frac{4K}{n^{1/2-1/q}}.
\end{equation}
For each fixed $P$, $\hsig-\sig=o_P(n^{-1/2+1/q})$.
\end{lemma}
Lemma~\ref{lem:sd} proved in Section~\ref{app:sd} shows why a pointwise (in $P$) the width of a confidence interval can asymptote with a deterministic scaling but uniformly cannot satisfy~\eqref{eq:impossiblebound}. A discussion on the optimality of rate in Lemma~\ref{lem:sd} is presented in Section~\ref{app:sd}.

To describe the width near zero variance, for $a>0$ and $0\le\lambda\le n$ define
\begin{equation}\label{eq:poissonfamily}
P_{n,\lambda}=\left(1-\lambda/n\right)\delta_0
+\left(\lambda/n\right)\delta_{Ka n^{1/q}}.
\end{equation}
Write $\mu_{n,\lambda}$ and $\sigma_{n,\lambda}$ for its mean and standard deviation. If $a^q\lambda\le1$, then $P_{n,\lambda}\in\PP$; see the moment calculation in Appendix~\ref{app:randomlimit}.

\begin{proposition}[A random limit in the transition]\label{prop:randomlimit}
For the family \eqref{eq:poissonfamily}, with fixed $a,\lambda>0$ satisfying $a^q\lambda<1$, the interval \eqref{eq:construction} satisfies
\begin{equation}\label{eq:randomlimit}
\frac{n^{1-1/q}}K\left(\Width-\frac{2z_{\alpha/2}\sigma_{n,\lambda}}{\sqrt n}\right)~\overset{d}{\to}~
2C_{q,\alpha}+2z_{\alpha/2}a\left(\sqrt{N_\lambda}-\sqrt\lambda\right),\quad\mbox{as}\quad n\to\infty.
\end{equation}
Here $N_\lambda\sim\Pois(\lambda)$. The limit is nondegenerate and has unbounded upper support.
\end{proposition}

For this interval, the second-order fluctuations vanish at every fixed $P$ and persist along the rare-contamination sequences in Proposition~\ref{prop:randomlimit}.

Given the lower and upper bounds on widths presented above, it is instructive to consider the behavior of the existing confidence intervals for $\PP$. In particular, we derive width expansions for the recipe in \citet[Appendix~E.2, equations~(E.3)--(E.8)]{RM2026}, with its stated tuning and a supplied moment bound $K^q>0$. Put $\nu=\min(q,3)$ and denote the resulting interval in (E.8) by $\CIRM$.

\begin{proposition}[Width expansions for $\CIRM$]\label{prop:RM}
At every fixed $P\in\PP$ with $\sig>0$,
\begin{equation}\label{eq:RMregular}
\WidthRM-\frac{2z_{\alpha/2}\sig}{\sqrt n}
\sim 2K\sqrt{\frac{2\log\log n}{n\log n}}
\qquad\text{almost surely as }n\to\infty.
\end{equation}
At every point mass, 
\begin{equation}\label{eq:RMatom}
\WidthRM
\sim \frac{4\cdot3^{\left(1-\nu\right)/\left(2\nu\right)}K\left(\log\log n\right)^{1-1/\nu}}{n^{1-1/\nu}}
\qquad\text{as }n\to\infty.
\end{equation}
Consequently, the remainder in \eqref{eq:RMregular} divided by $K n^{-1+1/q}$ diverges. At a point mass, the ratio $n^{1-1/q}\WidthRM/K$ is asymptotic to
\begin{equation}\label{eq:RMratio}
4\cdot3^{\left(1-\nu\right)/\left(2\nu\right)}n^{1/\nu-1/q}\left(\log\log n\right)^{1-1/\nu},
\end{equation}
which also diverges for every $q>2$.
\end{proposition}

For $2<q\le3$, the loss in \eqref{eq:RMratio} is a factor $(\log\log n)^{1-1/q}$. For $q>3$, the effective exponent $\nu=3$ also introduces the power $n^{1/3-1/q}$. Their coverage result applies to a broader conditional-moment model; our construction assumes iid sampling. The constant in Theorem~\ref{thm:construction} is not optimized, so these asymptotic comparisons do not establish practical dominance at moderate sample sizes.

% \section{The expected-width frontier}\label{sec:scope}
Corollary~\ref{cor:rate} identifies the optimal expected-width rate, and Theorem~\ref{thm:construction} attains it with Gaussian coefficient one. Allowing auxiliary randomization, define the uniform expected-width frontier
\begin{equation}\label{eq:expectedfrontier}
F_E\left(c_1\right)=\inf_{\left(\CI\right)}\limsup_{n\to\infty}\sup_{P\in\PP}
\frac{n^{1-1/q}}K\left(\E_P \Width-\frac{2c_1z_{\alpha/2}\sig}{\sqrt n}\right),
\end{equation}
where the infimum is over all interval sequences satisfying \eqref{eq:honesty}. The results prove $F_E(c_1)=\infty$ for $c_1<1$ and, for $c_1\ge1$,
\begin{equation}\label{eq:frontierbounds}
2\alpha\int_0^{\log\left(1/\alpha\right)}e^t t^{1-1/q}\,dt
\le F_E\left(c_1\right)\le 2C_{q,\alpha}.
\end{equation}
If the infimum is restricted to nonrandomized sequences, the lower bound improves to $2\{\log(1/\alpha)\}^{1-1/q}$, while the same upper bound remains valid. 
% On a constant sample, honesty forces a nonrandomized interval to contain every compatible mean in \eqref{eq:atomlower}; for a randomized interval, it constrains the inclusion probabilities as in Theorem~\ref{thm:lower}(iii).

These bounds leave the exact expected-width frontier open, with or without external randomization. A corresponding fixed-tail frontier may be defined by fixing $\delta>0$ in \eqref{eq:fixedtail}; its optimal constants are also left open.

% BEGIN ENDPOINT REVISION: MAIN SECTIONS
\section{The curious case of \texorpdfstring{$q=\infty$}{q=infinity}}\label{sec:infiniteq}
As discussed in~\cite{RM2026}, the case of bounded random variables is extensively discussed in the literature. This essentially corresponds to $q = \infty$:
\begin{equation}\label{eq:boundedmodel}
\mathcal P_{\infty,K}
=\left\{P:\ \operatorname*{ess\,sup}_{P}|X-\mu_P|\le K\right\},
\qquad
r_{n,\infty}\left(P\right)=\frac{\sig}{\sqrt n}+\frac Kn.
\end{equation}
A separate calibration is needed because the approximation exponents in \eqref{eq:explicitthreshold} approach their boundary values as $q\to\infty$.

There is a further distinction between \eqref{eq:boundedmodel} and the usual bounded-data model with a known interval $[0,R]$ containing the support. The latter is contained in $\mathcal P_{\infty,R}$, but a bound around the unknown mean does not specify known absolute endpoints. We use $K$ for the centered bound and $R$ for the known range in the comparisons below.

% Interestingly, for $q = \infty$, even pointwise (in $P$), deterministic width profiles may not be possible; this means that a version of Proposition~\ref{prop:pointwise} does not hold when $q = \infty$ for certain distributions $P$.

\subsection{An honest Gaussian interval with an inflation of order \texorpdfstring{$K/n$}{K/n}}
\begin{theorem}[Upper bounds for $q = \infty$]\label{thm:boundedwald}
For each $\alpha\in(0,1)$ there is a finite constant $C_{\infty,\alpha}$ such that
\begin{equation}\label{eq:boundedwald}
\widehat{\mathrm{CI}}^{\,\infty}_{n,\alpha}
=\overline{X}_n\ \pm\left[
\frac{z_{\alpha/2}\hsig}{\sqrt n}
+\frac{C_{\infty,\alpha}K}{n}\right]
\end{equation}
is finite-sample honest over $\mathcal P_{\infty,K}$. Write $W_n^\infty$ for its width and put $Z^\infty_{n,P}=\sqrt n(\hsig-\sig)/K$. Then
\begin{align}
\E_P W_n^\infty
&\le\frac{2z_{\alpha/2}\sig}{\sqrt n}
+\frac{2C_{\infty,\alpha}K}{n},\quad\mbox{for all}\quad P\in\mathcal{P}_{\infty, K},\label{eq:boundedmean}\\
W_n^\infty
&=\frac{2z_{\alpha/2}\sig}{\sqrt n}
+\frac{2\left(C_{\infty,\alpha}+z_{\alpha/2}Z^\infty_{n,P}\right)K}{n},\label{eq:boundeddecomp}\\
\sup_{n\ge1}\sup_{P\in\mathcal P_{\infty,K}}\E_P\left(Z^\infty_{n,P}\right)^2
&\le4.\label{eq:boundedsdmoment}
\end{align}
For fixed $P$ with $\sig>0$, define
\begin{equation}\label{eq:fourthscatter}
v_P^2=\operatorname{Var}_P\left(\left(X-\mu_P\right)^2\right)
=\E_P|X-\mu_P|^4-\sig^4.
\end{equation}
Then
\begin{equation}\label{eq:boundedwidthlimit}
n\left(W_n^\infty-\frac{2z_{\alpha/2}\sig}{\sqrt n}\right)
\ \overset{d}{\to}\
N\left(2C_{\infty,\alpha}K,\frac{z_{\alpha/2}^2v_P^2}{\sig^2}\right).
\end{equation}
At a point mass, $W_n^\infty=2C_{\infty,\alpha}K/n$ exactly.
\end{theorem}

The proof in Appendix~\ref{app:boundedwald} calibrates the studentized mean directly using the Berry--Esseen theorem of \citet{BG1996}; one could use~\cite{WH2009} for a better dependence on $\alpha$ for $C_{\infty,\alpha}$. Either gives a sufficient $C_{\infty,\alpha}$ in terms of the universal constant in that theorem.

The moment bound \eqref{eq:boundedsdmoment} gives, for every fixed $\delta\in(0,1)$,
\begin{equation}\label{eq:boundedwidthtail}
\sup_{P\in\mathcal P_{\infty,K}}
\Prb_P\left(
W_n^\infty>
\frac{2z_{\alpha/2}\sig}{\sqrt n}
+\frac{2\left(C_{\infty,\alpha}+2z_{\alpha/2}/\sqrt\delta\right)K}{n}
\right)\le\delta.
\end{equation}
Thus expected-width and fixed-tail bounds retain the Gaussian coefficient one. Unlike \eqref{eq:pointwiseconstruction} or Proposition~\ref{prop:pointwise}, the limit in \eqref{eq:boundedwidthlimit} is nondegenerate at a fixed positive-variance law whenever $v_P>0$: estimating $\sig$ contributes fluctuations of order $1/n$, the scale of the boundedness contribution. The case $v_P=0$ includes symmetric two-point distributions.

\subsection{Point masses and uniform concentration}
\begin{proposition}[The bounded point-mass lower bound]\label{prop:boundedatom}
Every nonrandomized interval honest over $\mathcal P_{\infty,K}$ satisfies
\begin{equation}\label{eq:boundedatom}
\operatorname{Width}\left(\widehat{\mathrm{CI}}_{n,\alpha}\left(x,\ldots,x\right)\right)
\ge 2K\min\left\{1,\alpha^{-1/n}-1\right\}.
\end{equation}
Consequently, its width at a point mass is asymptotically at least
$2K\log(1/\alpha)/n$. If auxiliary randomization is allowed, then, for every
$\gamma\in(\alpha,1)$,
\begin{equation}\label{eq:boundedrandomatom}
\E_{\delta_x}\Width
\ge
2K\left(1-\frac\alpha\gamma\right)
\min\left\{1,\gamma^{-1/n}-1\right\}.
\end{equation}
\end{proposition}
For nonrandomized honest intervals over all distributions supported on the known interval $[0,R]$, the corresponding argument gives
\begin{equation}\label{eq:knownrangeatom}
\operatorname{Width}\left(\widehat{\mathrm{CI}}_{n,\alpha}\left(x,\ldots,x\right)\right)
\ge R\left(1-\alpha^{1/n}\right),
\qquad x\in[0,R].
\end{equation}
The two one-sided contaminations move the mean towards $0$ and $R$, respectively, and their required lengths add to the right side. In both models, $1/n$ is necessary at a point mass and is attainable up to a constant.

\begin{theorem}[Uniform nonconcentration at the bounded endpoint]\label{thm:boundednonconcentration}
Suppose a sequence of intervals $\widehat{\mathrm{CI}}_{n,\alpha}, n\ge1$ is uniformly asymptotically honest over $\mathcal P_{\infty,K}$, i.e.,
\[
\liminf_{n\to\infty}\,\inf_{P\in\mathcal{P}_{\infty,K}}\,\mathbb{P}_P\left(\mu_P \in \widehat{\mathrm{CI}}_{n,\alpha}\right) \ge 1 - \alpha.
\]
There are no finite nonnegative constants $A,B$ such that
\begin{equation}\label{eq:boundednonconcentration}
\sup_{P\in\mathcal P_{\infty,K}}
\Prb_P\left(\Width>\frac{A\sig}{\sqrt n}+\frac{BK}{n}\right)
\longrightarrow0,\quad\mbox{as}\quad n\to\infty.
\end{equation}
The assertion remains true if the model is restricted to all distributions supported on the known interval $[0,K]$, and it allows auxiliary randomization.
\end{theorem}

The proof uses
$P_{n,\lambda}=(1-\lambda/n)\delta_0+(\lambda/n)\delta_K$.
For every fixed $\lambda>0$, the number of non-zero observations converges to $\Pois(\lambda)$; different $\lambda$'s yield mutually contiguous sequences of experiments. Unlike the finite-$q$ construction with a growing atom, boundedness here permits every fixed $\lambda>0$ with the same atom $K$. The packing argument in Appendix~\ref{app:boundednonconcentration} then proves the theorem.

Since nondegenerate Gaussian laws are excluded from \eqref{eq:boundedmodel}, the Gaussian benchmark here comes from bounded regular submodels, as in \citet[Theorem~2.1]{RW2000}.

\subsection{Widths of existing confidence intervals}\label{sec:boundedcomparisons}
We compare the intervals of \citet{RW2000}, \citet{AM2026}, \citet{MP2009}, and Gaffke's interval as analyzed by \citet{Ming2026}. Throughout this subsection the support is contained in a known interval $[0,R]$. All four constructions have a deterministic first-order width limit at each fixed positive-variance distribution; the empirical Bernstein interval has a larger Gaussian coefficient. The interval in Theorem~\ref{thm:boundedwald} also has a deterministic first-order limit. The distinctions concern the remainder after subtracting the population Gaussian width and the behavior along distributions with vanishing variance.

For finite $q$, the empirical-standard-deviation error in Theorem~\ref{thm:construction} contributes $o_P(K n^{-1+1/q})$ to the width at every fixed $P$. At $q=\infty$, its contribution is generally of order $1/n$, the same order as the boundedness term. Thus the nondegenerate limit in \eqref{eq:boundedwidthlimit} is compatible with first-order width concentration. The same distinction applies to Gaffke's interval below.

\paragraph{Romano--Wolf and Austern--Mackey.}
The point-mass assertions in the next proposition concern an interior point $x\in(0,R)$.

For the empirical Austern--Mackey interval, we intersect the raw variance confidence interval with $[0,R^2/4]$ before taking square roots. If a raw bound is undefined or the intersection is empty, we use $[0,R^2/4]$; at variance zero, the known-variance quantile is zero.

We derive the following width expansions for the published recipes in Appendix~\ref{app:boundedcomparisons}.

\begin{proposition}[Widths of two bounded-data constructions]\label{prop:boundedcomparisons}
Fix $\alpha\in(0,1)$.
\begin{enumerate}[label=(\roman*)]
\item For the Romano--Wolf intervals $I_{n,1}$ and $I_{n,2}$, with $\beta_n\to0$ and $\log(1/\beta_n)=o(n)$, their equation~(4.24) gives, at each fixed positive-variance law, the width expansion
\begin{equation}\label{eq:RWendpointremainder}
W_n^{\mathrm{RW}}
=\frac{2z_{\alpha/2}\sig}{\sqrt n}
+O_P\left(\frac{R\beta_n}{\sqrt n}
+\frac{R\sqrt{\log\left(1/\beta_n\right)}}{n}\right).
\end{equation}
Here the implicit constant can depend on $P$. With $\beta_n\asymp n^{-1/2}$, the remainder is $O_P(R\sqrt{\log n}/n)$. The explicit interval $I_{n,3}$ in their Remark~4.4 has a positive excess of this order.

At the point mass $P=\delta_x$, with $x\in(0,R)$, all observations equal $x$. Put $\epsilon_n=c_n(1-\beta_n)/\sqrt n$, where $c_n$ is their Kolmogorov--Smirnov critical value. The ideal interval $I_{n,1}$ satisfies
\begin{equation}\label{eq:RWendpointatom}
W_n^{\mathrm{RW},1}
~\sim~
2z_{\alpha/2}\sqrt{x^2+\left(R-x\right)^2}\sqrt{\frac{\epsilon_n}{n}}
~\asymp~\frac{R\left(\log n\right)^{1/4}}{n^{3/4}}
\end{equation}
when $\beta_n\asymp n^{-1/2}$. The formula for $I_{n,3}$ is not defined at $\hsig=0$; a Hoeffding fallback has width of order $R/\sqrt n$.

\item If $\sig>0$ is known, inversion of the zero-bias bound of \citet{AM2026}, or their default quantile bound that includes it, gives
\begin{equation}\label{eq:AMknownendpoint}
W_n^{\mathrm{AM,known}}
=\frac{2z_{\alpha/2}\sig}{\sqrt n}
+O_\alpha\left(\frac Rn\right).
\end{equation}
Their empirical interval instead maximizes a known-variance quantile bound over a confidence interval for $\sig$. For the variance bounds of \citet{MTR2026variance} used in \citet[equations~(13)--(14)]{AM2026}, and the latter paper's default two-sided allocation
$a_n=\alpha z_{\alpha/2}/\sqrt n$ for all sufficiently large $n$, a fixed law with $\sig>0$ and $v_P>0$ satisfies
\begin{equation}\label{eq:AMempiricalendpoint}
W_n^{\mathrm{AM}}
-\frac{2z_{\alpha/2}\sig}{\sqrt n}
=
\frac{z_{\alpha/2}v_P}{\sig}
\frac{\sqrt{\log n}}n\left(1+o_P\left(1\right)\right).
\end{equation}
At a point mass,
\begin{equation}\label{eq:AMendpointatom}
W_n^{\mathrm{AM}}
\sim \frac{2z_{\alpha/2}R\sqrt{\log n}}n.
\end{equation}
The condition $v_P>0$ in \eqref{eq:AMempiricalendpoint} is essential; that expansion does not assert a positive coefficient when squared centered observations are constant.
\end{enumerate}
\end{proposition}

For Romano--Wolf, the extra term arises from the upper estimate of $\sig$ over a shrinking Kolmogorov--Smirnov band. In the Austern--Mackey recipe, the chosen variance bound of \citet{MTR2026variance} has
\begin{equation}\label{eq:AMvarianceexpansion}
\widehat\sigma_{\mathrm{up},a_n}^{\,2}-\sig^2
=
v_P\sqrt{\frac{2\log\left(2/a_n\right)}n}\left(1+o_P\left(1\right)\right)
\end{equation}
at a fixed law with $v_P>0$. At a point mass its behavior changes to
$\widehat\sigma_{\mathrm{up},a_n}^{\,2}\sim2R^2\log(2/a_n)/n$.
The point-mass rates in \eqref{eq:RWendpointatom} and \eqref{eq:AMendpointatom} both exceed $R/n$. Hence the ideal Romano--Wolf interval and the stated empirical Austern--Mackey recipe cannot satisfy a uniform expected-width bound with Gaussian coefficient one and a bounded coefficient on $R/n$.

\paragraph{Gaffke's interval.}
For a random variable $Y$, let $Q_u(Y)=\inf\{t:\Prb(Y\le t)\ge u\}$ denote its lower $u$-quantile. If $(D_0,\ldots,D_n)$ has the Dirichlet distribution with all parameters equal to one, Gaffke's equal-tailed endpoints for a sample $x_1,\ldots,x_n$ are
\begin{equation}\label{eq:gaffkeendpoints}
L_n^{\mathrm G}=Q_{\alpha/2}\left(\sum_{i=1}^n x_iD_i\right),
\qquad
U_n^{\mathrm G}=Q_{1-\alpha/2}\left(RD_0+\sum_{i=1}^n x_iD_i\right).
\end{equation}
These quantiles are taken over the Dirichlet weights, with the observations fixed. The resulting interval is finite-sample honest on $[0,R]$; see \citet[Theorem~5.1]{Ming2026}. Write $W_n^{\mathrm G}=U_n^{\mathrm G}-L_n^{\mathrm G}$. Their Theorem~6.2 gives $\sqrt n W_n^{\mathrm G}\to2z_{\alpha/2}\sig$ almost surely at every fixed positive-variance law. On a constant sample, their Section~6.3 gives
\begin{equation}\label{eq:gaffkeatom}
W_n^{\mathrm G}\left(x,\ldots,x\right)
=R\left[1-\left(\frac\alpha2\right)^{1/n}\right]
\sim\frac{R\log\left(2/\alpha\right)}n,
\qquad x\in[0,R].
\end{equation}
The following result gives a uniform refinement and describes the width in the transition to zero variance. Its proof is in Appendix~\ref{app:gaffkewidth}.

\begin{proposition}[Uniform and second-order widths of Gaffke's interval]\label{prop:gaffkewidth}
Fix $\alpha\in(0,1)$.
\begin{enumerate}[label=(\roman*)]
\item There is a finite constant $C_\alpha$, depending only on $\alpha$, such that, for every $n\ge1$ and every sample in $[0,R]^n$,
\begin{equation}\label{eq:gaffkeuniform}
\left|W_n^{\mathrm G}-\frac{2z_{\alpha/2}\hsig}{\sqrt n}\right|
\le\frac{C_\alpha R}{n}.
\end{equation}
Consequently, for every distribution supported on $[0,R]$,
\begin{equation}\label{eq:gaffkemean}
\E_P W_n^{\mathrm G}
\le\frac{2z_{\alpha/2}\sig}{\sqrt n}+\frac{C_\alpha R}{n}.
\end{equation}
For every $\delta\in(0,1)$, uniformly over the same class,
\begin{equation}\label{eq:gaffketail}
\Prb_P\left(
\left|W_n^{\mathrm G}-\frac{2z_{\alpha/2}\sig}{\sqrt n}\right|
>\frac{\left(C_\alpha+4z_{\alpha/2}/\sqrt\delta\right)R}{n}
\right)\le\delta.
\end{equation}

\item If $X_i/R$ are iid Bernoulli with a fixed parameter $p\in(0,1)$, then
\begin{align}
W_n^{\mathrm G}
&=\frac{2z_{\alpha/2}\hsig}{\sqrt n}+\frac Rn
+O_P\left(\frac{R}{n^{3/2}}\right),\label{eq:gaffkebernoulliexpansion}\\
n\left(W_n^{\mathrm G}-\frac{2z_{\alpha/2}\sig}{\sqrt n}\right)
&\ \overset{d}{\to}\
N\left(R,z_{\alpha/2}^2R^2\left(1-2p\right)^2\right).
\label{eq:gaffkebernoullilimit}
\end{align}
In particular, the coefficient after subtracting the population Gaussian width is nondegenerate unless $p=1/2$.

\item Use the bounded version of the family $P_{n,\lambda}$ in \eqref{eq:poissonfamily}, with $q = \infty$, $a=1$, $K=R$, and $n^{1/q}=1$. For every fixed $\lambda>0$,
\begin{equation}\label{eq:gaffkepoisson}
\frac{nW_n^{\mathrm G}}R\ \overset{d}{\to}\ g_\alpha\left(N_\lambda\right),
\qquad N_\lambda\sim\Pois\left(\lambda\right),
\end{equation}
where
\begin{equation}\label{eq:gaffkegammawidth}
g_\alpha\left(k\right)
=Q_{1-\alpha/2}\left(\Gamma_{k+1}\right)
-Q_{\alpha/2}\left(\Gamma_k\right),\qquad k=0,1,\ldots.
\end{equation}
Here $\Gamma_k$ has the gamma distribution with shape $k$ and rate one for $k\ge1$, and $\Gamma_0=0$ almost surely.
\end{enumerate}
\end{proposition}

Equation~\eqref{eq:gaffkeuniform} is uniform over samples, including those with zero empirical variance. Together with \eqref{eq:gaffketail}, it implies relative Gaussian-width convergence uniformly over laws satisfying $n\sig^2/R^2\ge m_n$, for any $m_n\to\infty$. Thus Gaffke's interval attains the same form of uniform expected-width and fixed-tail bounds as Theorem~\ref{thm:boundedwald}, with Gaussian coefficient one, on the known-support model. The latter theorem instead assumes only a known bound around the unknown mean.

For Bernoulli data, Gaffke's interval is the Clopper--Pearson interval \citep[Corollary~5.3]{Ming2026}, and \eqref{eq:gaffkebernoulliexpansion} follows from the endpoint expansions of \citet[Appendix]{Thulin2014}. Its deterministic correction $R/n$ is relative to the empirical Gaussian width. The sampling fluctuation of $\hsig$ produces the random correction in \eqref{eq:gaffkebernoullilimit} relative to the population Gaussian width.

The function in \eqref{eq:gaffkegammawidth} is the width of the equal-tailed exact Poisson interval, and
\begin{equation}\label{eq:gaffkegammaasymptotics}
g_\alpha\left(0\right)=\log\left(2/\alpha\right),
\qquad
g_\alpha\left(k\right)=2z_{\alpha/2}\sqrt k+1+O_\alpha\left(k^{-1/2}\right)
\quad\text{as }k\to\infty.
\end{equation}
Thus $g_\alpha(N_\lambda)$ has unbounded support for every $\lambda>0$. Since $n\sigma_{n,\lambda}/(R\sqrt n)\to\sqrt\lambda$, \eqref{eq:gaffkepoisson} also gives
\begin{equation}\label{eq:gaffkepoissonrelative}
\frac{W_n^{\mathrm G}}{\sigma_{n,\lambda}/\sqrt n+R/n}
\ \overset{d}{\to}\
\frac{g_\alpha\left(N_\lambda\right)}{\sqrt\lambda+1}.
\end{equation}
This makes the failure of uniform deterministic width explicit. For comparison, the interval of Theorem~\ref{thm:boundedwald}, with $K=R$, has limiting width $2C_{\infty,\alpha}+2z_{\alpha/2}\sqrt{N_\lambda}$ after multiplication by $n/R$. Both limits depend on the same Poisson count.

\paragraph{Empirical Bernstein.}
The two-sided empirical Bernstein confidence interval obtained from \citet[Theorem~4]{MP2009} has, for $n\ge2$, width
\begin{equation}\label{eq:EBendpointwidth}
W_n^{\mathrm{EB}}
=\frac{2a_\alpha\hsig}{\sqrt{n-1}}
+\frac{2b_\alpha R}{n-1},
\qquad
a_\alpha=\sqrt{2\log\left(4/\alpha\right)},\quad
b_\alpha=\frac73\log\left(4/\alpha\right).
\end{equation}
The denominator $n-1$ accounts for its use of the unbiased sample variance. At a fixed law with $\sig>0$,
\begin{equation}\label{eq:EBendpointlimit}
\sqrt n W_n^{\mathrm{EB}} ~\overset{p}{\to}~ 2a_\alpha\sig,
\qquad
n\left(W_n^{\mathrm{EB}}-\frac{2a_\alpha\sig}{\sqrt n}\right)
~\overset{d}{\to}~
N\left(2b_\alpha R,\frac{a_\alpha^2v_P^2}{\sig^2}\right).
\end{equation}
At a point mass its width is exactly $2b_\alpha R/(n-1)$. Equation~\eqref{eq:EBendpointwidth} and the uniform standard-deviation bound also give expected-width and fixed-tail bounds of order $\sig/\sqrt n+R/n$, with Gaussian coefficient $a_\alpha/z_{\alpha/2}>1$. Thus first-order concentration holds, but the $1/n$ coefficient in \eqref{eq:EBendpointlimit} is generally random. Along the same bounded family $P_{n,\lambda}$ used in \eqref{eq:gaffkepoisson},
\begin{equation}\label{eq:EBpoissonwidth}
\frac{nW_n^{\mathrm{EB}}}{R}
~\overset{d}{\to}~2a_\alpha\sqrt{N_\lambda}+2b_\alpha,
\qquad N_\lambda\sim\Pois\left(\lambda\right).
\end{equation}

\section{Potential convolution theorems for width}\label{sec:convolution}
The uniform nonconcentration results permit deterministic width limits at every fixed distribution. At $q=\infty$, however, the $1/n$ remainder after subtracting the population Gaussian width can remain random even at a fixed positive-variance law, as \eqref{eq:boundedwidthlimit} and \eqref{eq:gaffkebernoullilimit} illustrate. This raises the question of a lower bound on the randomness of that remainder. If an interval $\widehat{\mathrm{CI}}_{n,\alpha}$ with width $W_n$ has first-order width $2c_1z_{\alpha/2}\sig/\sqrt n$, then $\sqrt n W_n/(2c_1z_{\alpha/2})$ is a consistent estimator of $\sig$. (This holds irrespective of validity of the confidence interval.) Classical convolution theorems for estimating the standard deviation therefore provide one approach. Note that a lower bound on the randomness can be understood in two different ways: convolution theorems are useful when there exists a limiting distribution for the scaled width. Without such a limiting distribution assumption, one can use concentration functions to describe minimal randomness; see~\cite{Pfanzagl2003} and~\eqref{eq:concentration-instead-of-convolution}. For simplicity, we only consider the first approach.

For an interval width $W_n$, measure its second-order remainder on the scale $K n^{-1+1/q}$ by
\begin{equation}\label{eq:momentcoefficient}
B_{n,q}\left(P;c_1\right)=
\frac{n^{1-1/q}}K\left(W_n-\frac{2c_1z_{\alpha/2}\sig}{\sqrt n}\right).
\end{equation}
A convolution representation writes the limiting coefficient as a prescribed random variable plus an \emph{independent} remainder.

\subsection{Convolution at a fixed bounded distribution}
At $q=\infty$, define
\begin{equation}\label{eq:widthasestimator}
T_n=\frac{\sqrt n\,W_n}{2c_1z_{\alpha/2}},
\qquad
B_{n,\infty}\left(P;c_1\right)
=\frac{2c_1z_{\alpha/2}}K\sqrt n\left(T_n-\sig\right).
\end{equation}
Thus a second-order width limit is a first-order estimation limit for the standard deviation.

\begin{theorem}[A distribution-dependent convolution factor]\label{thm:widthconvolution}
Fix $c_1>0$ and $P\in\mathcal P_{\infty,K}$ with $\sig>0$.
Suppose $T_n$ in \eqref{eq:widthasestimator} is regular for the standard-deviation functional at $P$ along all bounded mean-zero tilts of $P$, with a limiting distribution for its centered $\sqrt n$ error. Then
\begin{equation}\label{eq:widthconvolution}
B_{n,\infty}\left(P;c_1\right)~\overset{d}{\to}~G_{P,c_1}+V_P,
\qquad
G_{P,c_1}\ \text{independent of }V_P,
\end{equation}
where
\begin{equation}\label{eq:widthconvolutionvariance}
G_{P,c_1}\sim
N\left(0,\frac{c_1^2z_{\alpha/2}^2v_P^2}{K^2\sig^2}\right).
\end{equation}
If the limiting law has finite variance, its variance is at least the variance in \eqref{eq:widthconvolutionvariance}.
\end{theorem}

Regularity here means that the limit of
$\sqrt n(T_n-\sigma_{P_{h/\sqrt n}})$ under $P_{h/\sqrt n}^{\,n}$ is the same for every fixed $h$ in every such parametric submodel. The proof applies the semiparametric convolution theorem to the influence function
$((X-\mu_P)^2-\sig^2)/(2\sig)$; see \citet[Theorem~25.20]{vdV1998}.
This estimation bound does not require honesty of the confidence interval leading to width $W_n$.

An almost-everywhere statement avoids imposing regularity on the procedure at a chosen point.
\begin{corollary}[An arbitrary procedure on a Bernoulli submodel]\label{cor:widthae}
Let $X=K Y$ with $Y\sim\operatorname{Bernoulli}(p)$, where $p$ ranges over an open interval $J\subset(0,1/2)$, and fix $c_1>0$. Suppose, for every $p\in J$, the coefficient $B_{n,\infty}(P_p;c_1)$ converges in distribution to a probability law $L_p$ on $\R$. Then, for Lebesgue-almost every $p\in J$,
\begin{equation}\label{eq:widthae}
L_p=N\left(0,c_1^2z_{\alpha/2}^2\left(1-2p\right)^2\right)*M_p
\end{equation}
for some probability law $M_p$. In particular, a finite deterministic second coefficient cannot hold throughout $J$.
\end{corollary}

The corollary follows from the almost-everywhere convolution theorem; see \citet[Theorem~8.9]{vdV1998} and \citet{vdV1997}. Auxiliary randomization is allowed. Both results require a second-order limit, whose existence does not follow from first-order efficiency alone. The Gaussian convolution results above have an extension that requires neither regularity nor convergence in distribution. On the Bernoulli submodel of Corollary~\ref{cor:widthae},~\citet[Theorem~2.1(ii)]{Pfanzagl2003}, applied to the estimator $T_n$,
implies that, for every fixed subsequence $(n_j)$ and for
Lebesgue-almost every $p\in J$,
\begin{equation}\label{eq:concentration-instead-of-convolution}
\liminf_{j\to\infty}
\Prb_{P_p}\left(
  \left|B_{n_j,\infty}(P_p;c_1)\right|\le t
\right)
\le
2\Phi\left(
  \frac{t}{c_1z_{\alpha/2}(1-2p)}
\right)-1,
\qquad t>0.
\end{equation}
The exceptional null set may depend on the subsequence. Consequently,
convergence in probability to a finite deterministic second coefficient
can occur only on a Lebesgue-null subset of $J$. This conclusion does
not assert a convolution representation for arbitrary procedures;
it preserves the Gaussian concentration restriction without assuming
a limiting distribution.

For finite $q$, the situation at a fixed distribution is different. For every $c_1\ge1$, the honest interval
\begin{equation}\label{eq:c1inflated}
\overline{X}_n\ \pm\left[
\frac{c_1z_{\alpha/2}\hsig}{\sqrt n}
+\frac{C_{q,\alpha}K}{n^{1-1/q}}\right]
\end{equation}
contains the interval of Theorem~\ref{thm:construction}, and
$B_{n,q}(P;c_1)\overset{p}{\to}2C_{q,\alpha}$ as $n\to\infty$ for every fixed $P\in\PP$.
Hence there is no nondegenerate convolution factor common to all fixed distributions on the finite-$q$ moment scale. At $q=\infty$, even the Gaussian factor in \eqref{eq:widthconvolutionvariance} depends on $P$, not just on the moment exponent.

\subsection{The Poisson limits have no common nondegenerate factor}
Consider again $P_{n,\lambda}$ from \eqref{eq:poissonfamily}, now with $a=1$ and $0<\lambda<1$. For $q=\infty$, use $n^{1/q}=1$, as in the bounded version already considered in Section~\ref{sec:infiniteq}. These laws belong to the corresponding moment class, and satisfy $n^{1/2-1/q}\sigma_{n,\lambda}/K\to\sqrt\lambda$ as $n\to\infty$.

For $c_1\ge1$, use \eqref{eq:c1inflated} or its bounded counterpart, and put $C=C_{q,\alpha}$ or $C=C_{\infty,\alpha}$, respectively. Proposition~\ref{prop:randomlimit}, with $a=1$, already gives the limiting second coefficient for $c_1=1$; replacing the empirical Gaussian width component by $c_1$ multiplies its Poisson fluctuation by $c_1$. The same calculation applies at $q=\infty$. Each limiting coefficient law is therefore a translate of the law of $2c_1z_{\alpha/2}\sqrt{N_\lambda}$. The additional issue is whether these laws can share a nondegenerate convolution factor.

\begin{lemma}[Indecomposability of a square-root Poisson law]\label{lem:sqrtpoisson}
If $N\sim\Pois(\lambda)$ with $\lambda>0$ and $\sqrt N$ has the same distribution as $U+V$ for independent real random variables $U,V$, then at least one of $U,V$ is almost surely constant.
\end{lemma}

Consequently, coefficient laws at distinct intensities $\lambda_1,\lambda_2\in(0,1)$ cannot share a nondegenerate convolution factor. Such a factor would force the two laws to be translates of each other, whereas their lower-endpoint atoms have different masses, $e^{-\lambda_1}$ and $e^{-\lambda_2}$. Thus even within this single interval construction there is no compulsory nondegenerate factor depending only on $(q,c_1,\alpha)$. Appendix~\ref{app:sqrtpoisson} proves the lemma.

Randomness is not forced along every sequence approaching a point mass. For example, set
$s_n=K/n^{1/2-1/q}$ and
$P_n=(\delta_{-s_n}+\delta_{s_n})/2$.
Then $P_n$ belongs to the moment class, $n^{1/2-1/q}\sigma_{P_n}/K=1$, and
$\hsig/s_n=(1-\bar\varepsilon_n^2)^{1/2}$ for iid symmetric signs $\varepsilon_i$.
Consequently, the same interval has $B_{n,q}(P_n;c_1)\overset{p}{\to}2C$ as $n\to\infty$. The moment constraint allows different local experiments even when the two oracle terms have the same order.

\subsection{A limit-experiment representation in place of convolution}
\begin{proposition}[Representation of limiting widths]\label{prop:poissonrepresentation}
Fix $2<q\le\infty$ and use the same family $P_{n,\lambda}$ with $a=1$. Suppose the width $W_n$ of a sequence of intervals satisfies
\[
\frac{n^{1-1/q}W_n}{K} ~\overset{d}{\to}~ Q_\lambda
\quad\text{under }P_{n,\lambda}^{\,n}
\quad\text{for every }\lambda\in\left(0,1\right),
\]
where $Q_\lambda$ is a probability law on $[0,\infty)$.
There exists one measurable map $\mathcal A:\{0,1,\ldots\}\times[0,1]\to[0,\infty)$, independent of $\lambda$, such that
\begin{equation}\label{eq:poissonrepresentation}
Q_\lambda=\mathcal L\left(\mathcal A\left(N_\lambda,U\right)\right),
\qquad
N_\lambda\sim\Pois\left(\lambda\right),\quad
U\sim\operatorname{Uniform}\left(0,1\right),\quad U\perp N_\lambda.
\end{equation}
Thus the limiting moment coefficient has the representation
\begin{equation}\label{eq:coefficientrepresentation}
\mathcal A\left(N_\lambda,U\right)-2c_1z_{\alpha/2}\sqrt\lambda.
\end{equation}
\end{proposition}

Proposition~\ref{prop:poissonrepresentation} identifies the information
available for determining the limiting width. In the family
$P_{n,\lambda}$, all information about $\lambda$ is contained in the
number of nonzero observations. Conditional on this count, the
distribution of the sample does not depend on $\lambda$. Consequently,
the limiting width can be generated from a Poisson count and an
independent uniform variable, using the same rule $\mathcal A$ for
every $\lambda$. The variable $U$ represents the remaining conditional
randomness, including observation order and any auxiliary randomization. Proposition~\ref{prop:poissonrepresentation} is also a special case of the limit-experiment representation theorem in \citet[Theorem~21]{JO2013}.

This representation does not require the limiting width to be a sum
of independent terms: $\mathcal A$ may depend jointly on both arguments. It therefore provides a description of the possible limiting laws without specifying a common convolution factor.

To obtain width lower bounds, coverage must also be retained.
If the rescaled endpoints have joint finite limits, the same argument
represents their limiting interval as $J(N_\lambda,U)$. Uniform
asymptotic honesty then implies
\begin{equation}\label{eq:poissoncoverageproblem}
\Prb_\lambda\left(
  \lambda\in J(N_\lambda,U)
\right)\ge 1-\alpha,
\qquad 0<\lambda<1.
\end{equation}
Thus the original problem contains the problem of constructing a
confidence interval for a Poisson intensity from one observation.
Lower bounds for the width of such intervals give corresponding
bounds in the original problem. Establishing sharpness over the
entire moment class requires considering additional submodels.

\section*{On the use of AI.} This manuscript was developed in collaboration with ChatGPT-6 under my direction. Many of the results follow from classical techniques. ChatGPT generated much of the initial draft (from Section 2), and I subsequently revised selected portions. The manuscript will not be submitted for publication and is made available solely for research and educational purposes.

\bibliography{Uniform_mean_confidence_intervals}
\bibliographystyle{apalike}

\clearpage
\appendix
\section{Truncation and first-order Gaussian efficiency}\label{app:truncation}
In this section, we construct a Gaussian-efficient confidence interval for the mean of unbounded data starting from an efficient confidence interval for the mean of bounded data.
The construction has three steps: truncate the observations, apply a
bounded-data confidence interval to the truncated sample, and enlarge its
endpoints by a bound on the truncation bias. We implement the second step
using the empirical construction of \citet[Section~5, Lemma~7]{AM2026}.
An independent pilot sample supplies the center of truncation, since the
moment assumption bounds deviations from the unknown mean.

For $n\ge2$, put
\begin{equation}\label{eq:trunctuning}
k=\lfloor\sqrt n\rfloor,\quad m=n-k,\quad
\epsilon_n=\frac1k,\quad
T_n=K n^{q/\{4(q-1)\}},\quad
b_n=\frac{(2K)^q}{T_n^{q-1}}=2^qK n^{-q/4}.
\end{equation}
If $m<2$ or $2\epsilon_n\ge\alpha$, use
$\overline X_n\pm K/\sqrt{n\alpha}$. Otherwise proceed as follows.
\begin{enumerate}
\item Compute $\widetilde\mu=k^{-1}\sum_{i=1}^kX_i$ and truncate the
remaining observations to the interval
$[\widetilde\mu-T_n,\widetilde\mu+T_n]$:
\[
Y_j=\widetilde\mu+
\max\{-T_n,\min(X_{k+j}-\widetilde\mu,T_n)\},
\qquad j=1,\ldots,m.
\]
\item Apply the Austern--Mackey empirical construction to
$Y_1,\ldots,Y_m$, with known range length $2T_n$ and miscoverage level
$\alpha-\epsilon_n$. Use the standard-deviation confidence interval
specified below, with error probability $\epsilon_n$.
Write the resulting interval, on the original scale of the $Y_j$, as
$[L_n^{\mathrm{AM}},U_n^{\mathrm{AM}}]$.
\item Enlarge the interval by the bias bound:
\begin{equation}\label{eq:truncinterval}
\widehat I^{\mathrm{tr}}_{n,\alpha}
=[L_n^{\mathrm{AM}}-b_n,\ U_n^{\mathrm{AM}}+b_n].
\end{equation}
\end{enumerate}
For $n=1$, use the same Chebyshev interval as above.

\paragraph{Specification of the bounded-data step.}
The empirical construction in \citet[Lemma~7]{AM2026} accepts any valid
confidence interval for the standard deviation. Here use the bound of
\citet[Theorem~10]{MP2009}. Write
\[
\bar Y_m=\frac1m\sum_{j=1}^mY_j,\qquad
s_m^2=\frac1{m-1}\sum_{j=1}^m(Y_j-\bar Y_m)^2,\qquad
h_n=2T_n\sqrt{\frac{2\log(2/\epsilon_n)}{m-1}},
\]
and set
\[
\widehat{\mathcal S}_n
=[(s_m-h_n)_+,s_m+h_n]\cap[0,T_n].
\]
If this intersection is empty, replace it by $[0,T_n]$.
Let $q_m^{\mathrm{AM}}(R,\delta,s)$ denote the two-sided, known-variance
quantile bound of \citet[Theorem~6 and Remarks~1--2]{AM2026} for
$\sqrt m\,|\bar Y_m-\E Y_1|$, with range length $R$ and standard
deviation $s$. Use their auxiliary bounds, including the ordinary
Berry--Esseen and Hoeffding bounds, and set
$q_m^{\mathrm{AM}}(R,\delta,0)=0$.
Step~2 is then precisely
\begin{equation}\label{eq:truncradius}
[L_n^{\mathrm{AM}},U_n^{\mathrm{AM}}]
=\bar Y_m\ \pm\frac1{\sqrt m}
\sup_{s\in\widehat{\mathcal S}_n}
q_m^{\mathrm{AM}}(2T_n,\alpha-2\epsilon_n,s).
\end{equation}
To use an implementation for observations in $[0,1]$, pass
$(Y_j-\widetilde\mu+T_n)/(2T_n)$ to the method and transform its
endpoints back. This is a specified choice within their empirical
construction; their default variance confidence interval is not needed.

\begin{theorem}[Validity and Efficiency]
\label{thm:truncation}
The preceding procedure satisfies
\[
\inf_{P\in\PP}
\Prb_P(\mu_P\in\widehat I^{\mathrm{tr}}_{n,\alpha})
\ge1-\alpha\qquad(n\ge1).
\]
For every fixed $P\in\PP$ with $\sig>0$,
\begin{equation}\label{eq:truncefficiency}
\sqrt n\,\operatorname{Width}(\widehat I^{\mathrm{tr}}_{n,\alpha})
\longrightarrow2z_{\alpha/2}\sig
\quad\text{in probability as }n\to\infty.
\end{equation}
\end{theorem}

\begin{proof}
The Chebyshev branch is honest because $\sig\le K$. Consider the
truncation branch and condition on the pilot observations. The $Y_j$
are then iid in a known interval of length $2T_n$. Denote their
conditional mean and standard deviation by $\theta_n$ and $\tau_n$.

\paragraph{The truncation bias.}
Since $\operatorname{Var}_P(\widetilde\mu)=\sig^2/k\le K^2/k$,
Chebyshev's inequality gives
\[
\Prb_P(|\widetilde\mu-\mu_P|>K)\le\epsilon_n.
\]
On the complementary event, the triangle inequality in $L_q$ gives
$\E_P[|X-\widetilde\mu|^q\mid\widetilde\mu]\le(2K)^q$ for an
independent observation $X\sim P$. Also, truncation changes an observation
only when $|X-\widetilde\mu|>T_n$. Consequently,
\[
|\theta_n-\mu_P|
\le\E_P[|X-\widetilde\mu|
  \ind_{\{|X-\widetilde\mu|>T_n\}}\mid\widetilde\mu]
\le\frac{(2K)^q}{T_n^{q-1}}=b_n.
\]

\paragraph{Coverage of the enlarged interval.}
After rescaling the truncated sample to $[0,1]$, the two inequalities
in \citet[Theorem~10]{MP2009}, each used at error probability
$\epsilon_n/2$, imply
\begin{equation}\label{eq:truncvarianceevent}
\Prb_P(|s_m-\tau_n|>h_n\mid\widetilde\mu)\le\epsilon_n.
\end{equation}
Here the unbiased sample variance is used, so its conditional
expectation is $\tau_n^2$. Since $\tau_n\le T_n$, the same bound controls
the probability that $\tau_n\notin\widehat{\mathcal S}_n$.
On the event $\tau_n\in\widehat{\mathcal S}_n$, the supremum in
\eqref{eq:truncradius} is at least
$q_m^{\mathrm{AM}}(2T_n,\alpha-2\epsilon_n,\tau_n)$.
The known-variance guarantee and a union bound therefore give
\[
\Prb_P(\theta_n\notin[L_n^{\mathrm{AM}},U_n^{\mathrm{AM}}]
  \mid\widetilde\mu)
\le(\alpha-2\epsilon_n)+\epsilon_n=\alpha-\epsilon_n.
\]
This is the empirical calibration of \citet[Lemma~7]{AM2026}.
Let $E_n=\{|\widetilde\mu-\mu_P|\le K\}$. The bias bound yields
\[
E_n\cap\{\theta_n\in[L_n^{\mathrm{AM}},U_n^{\mathrm{AM}}]\}
\subseteq\{\mu_P\in\widehat I^{\mathrm{tr}}_{n,\alpha}\}.
\]
Taking complements and then conditional expectations therefore gives
\[
\begin{aligned}
\Prb_P(\mu_P\notin\widehat I^{\mathrm{tr}}_{n,\alpha})
&\le\Prb_P(E_n^c)
 +\E_P\Prb_P(\theta_n\notin[L_n^{\mathrm{AM}},U_n^{\mathrm{AM}}]
       \mid\widetilde\mu)\\
&\le\epsilon_n+(\alpha-\epsilon_n)=\alpha.
\end{aligned}
\]

\paragraph{Efficiency for the increasing truncation range.}
Fix $P\in\PP$ with $\sig>0$. Because $q>2$, the chosen cutoff satisfies
\[
T_n\to\infty,\qquad
T_n\sqrt{\frac{\log n}{n}}\to0,\qquad
\sqrt n\,b_n=2^qK n^{-(q-2)/4}\to0,
\qquad \frac mn\to1.
\]
To see that $\tau_n\to\sig$ in probability, let $Y$ be the truncation
of an independent $X\sim P$. On $|\widetilde\mu-\mu_P|\le K$,
\[
\E_P[(Y-X)^2\mid\widetilde\mu]
\le\E_P\bigl[(|X-\mu_P|+K)^2
  \ind_{\{|X-\mu_P|>T_n-K\}}\bigr]\longrightarrow0.
\]
Dominated convergence applies because $P$ has a finite second moment.
For any square-integrable $U,V$ on the same probability space,
\[
|\operatorname{sd}(U)-\operatorname{sd}(V)|
\le\|(U-V)-\E(U-V)\|_2\le\|U-V\|_2.
\]
Apply this inequality conditionally to $Y$ and $X$. The preceding
deterministic bound tends to zero, and the pilot event has probability
at least $1-\epsilon_n\to1$. Hence $\tau_n\to\sig$ in probability.
For every $\eta>0$, \eqref{eq:truncvarianceevent} also gives, once
$h_n<\eta/2$,
\[
\Prb_P(|s_m-\sig|>\eta)
\le\epsilon_n+\Prb_P(|\tau_n-\sig|>\eta/2)\longrightarrow0.
\]
Writing $\ell_n,u_n$ for the endpoints of $\widehat{\mathcal S}_n$,
the facts $T_n\to\infty$ and $s_m\to\sig>0$ imply
\[
\Prb_P(\widehat{\mathcal S}_n=[s_m-h_n,s_m+h_n])\to1,
\qquad (\ell_n,u_n)\xrightarrow{P}(\sig,\sig).
\]

We next give the normal-quantile comparison with its dependence on the
range explicit. Suppose $0<s\le R/2$, and put
$e_m=R/(s\sqrt m)$. For any iid law $H$ in an interval of length $R$
with standard deviation $s$, $\E_H|Y-\E_HY|^3\le Rs^2$.
Berry--Esseen with the valid constant one gives, for
$T_m=\sqrt m(\bar Y_m-\E_HY)/s$,
\[
\sup_x|\Prb_H(T_m\le x)-\Phi(x)|\le e_m,
\qquad
\left|\Prb_H(|T_m|\le x)-\{2\Phi(x)-1\}\right|\le2e_m
\quad(x\ge0).
\]
The second inequality also holds for discrete laws, by taking the
left limit of the CDF at $-x$. If $2e_m<\min(\delta,1-\delta)$,
inversion of the upper-tail bound gives
\[
q_m^{\mathrm{AM}}(R,\delta,s)\le s z_{\delta/2-e_m},
\]
because this Berry--Esseen bound is one of the auxiliary bounds
included in the Austern--Mackey construction.
For a lower bound, take $Y=RB$ with
\[
B\sim\operatorname{Bernoulli}(p),\qquad
p=\frac{1-\sqrt{1-4s^2/R^2}}2.
\]
This law has variance $s^2$. Validity of the universal quantile bound
and the preceding CDF comparison imply
\[
1-\delta
\le\Prb_H\left(|T_m|\le q_m^{\mathrm{AM}}(R,\delta,s)/s\right)
\le2\Phi\left(q_m^{\mathrm{AM}}(R,\delta,s)/s\right)-1+2e_m.
\]
Consequently,
\begin{equation}\label{eq:AMquantilesandwich}
s z_{\delta/2+e_m}
\le q_m^{\mathrm{AM}}(R,\delta,s)
\le s z_{\delta/2-e_m}.
\end{equation}
For $\delta\in[\delta_-,\delta_+]\subset(0,1)$ and sufficiently small
$e_m$, all three quantile levels lie in a fixed compact subinterval
of $(0,1)$. Since $|dz_u/du|=1/\phi(z_u)$, the mean value theorem gives
\begin{equation}\label{eq:AMquantileuniformerror}
\left|q_m^{\mathrm{AM}}(R,\delta,s)-z_{\delta/2}s\right|
\le C_{\delta_-,\delta_+}\,s e_m
=C_{\delta_-,\delta_+}\frac R{\sqrt m}.
\end{equation}
This bound is uniform over all admissible $R,s$ for which $e_m$ is
sufficiently small; no fixed-range assumption is being used.

With probability tending to one,
$\widehat{\mathcal S}_n\subset[\sig/2,2\sig]$.
On that event, $2T_n/(s\sqrt m)\le4T_n/(\sig\sqrt m)\to0$
uniformly over $s\in\widehat{\mathcal S}_n$. Since
$\delta_n=\alpha-2\epsilon_n\to\alpha$, it follows that
\[
\left|\sup_{s\in\widehat{\mathcal S}_n}
 q_m^{\mathrm{AM}}(2T_n,\delta_n,s)-z_{\alpha/2}\sig\right|
\le z_{\delta_n/2}|u_n-\sig|
 +\sig|z_{\delta_n/2}-z_{\alpha/2}|
 +C_\alpha\frac{2T_n}{\sqrt m}
\xrightarrow{P}0.
\]
Finally, \eqref{eq:truncinterval}--\eqref{eq:truncradius} give
\[
\sqrt n\,\operatorname{Width}(\widehat I^{\mathrm{tr}}_{n,\alpha})
=2\sqrt{\frac nm}\,
\sup_{s\in\widehat{\mathcal S}_n}
q_m^{\mathrm{AM}}(2T_n,\alpha-2\epsilon_n,s)
+2\sqrt n\,b_n
\longrightarrow2z_{\alpha/2}\sig.
\]
This completes the proof.
\end{proof}

\section{Proofs of the main results}\label{app:proofs}

\subsection{Proof of Theorem~\ref{thm:lower}}\label{app:lower}
\begin{proof}
Part (i) averages the coverage requirement over a normal prior and bounds how much posterior probability an interval of a given width can contain. Parts (ii) and (iii) instead compare different distributions that can produce the same constant sample.

For (i), the assumption $N(0,v^2)\in\PP$ ensures that the entire location family $\{N(\mu,v^2):\mu\in\R\}$ belongs to the subclass in \eqref{eq:Gaussianlower}. Fix $\tau>0$ and put a $N(0,\tau^2)$ prior on $\mu$. Let $U$ denote any auxiliary randomness, independent of $\mu$ and the observations. The factors involving $\mu$ in the prior times likelihood are proportional to
\[
\exp\left\{-\frac12\left[\left(\tau^{-2}+n/v^2\right)\mu^2
-2\frac{n\bar X_n}{v^2}\mu\right]\right\}.
\]
Completing the square therefore gives
\[
\mu\mid X_1,\ldots,X_n,U\sim N\left(m_{n,\tau},v_{n,\tau}^2\right),\qquad
v_{n,\tau}^2=\left(\tau^{-2}+n/v^2\right)^{-1},\qquad
m_{n,\tau}=v_{n,\tau}^2\frac{n\overline{X}_n}{v^2}.
\]
Conditioning on $U$ does not change the posterior because $U$ is independent of $\mu$ and the data.

For a realized interval $\widehat{\mathrm{CI}}_{n,\alpha}$ of finite width $w$, let $s$ be its midpoint minus $m_{n,\tau}$, so that $\widehat{\mathrm{CI}}_{n,\alpha} = [s + m_{n,\tau} - w/2,\, s + m_{n,\tau} + w/2]$. Its posterior probability is
\[
\mathbb{P}(\mu\in \widehat{\mathrm{CI}}_{n,\alpha}|X_1, \ldots, X_n, U) ~=~ \Phi\left(\frac{s+w/2}{v_{n,\tau}}\right)
-\Phi\left(\frac{s-w/2}{v_{n,\tau}}\right).
\]
As a function of $s$, this expression is symmetric about zero. For $s\ge0$ its derivative is nonpositive, since $|s+w/2|\ge|s-w/2|$ and the standard normal density decreases with the absolute value of its argument. The maximum is therefore attained at $s=0$. Consequently, every interval of width $w$ has posterior probability at most
\[
g_{n,\tau}\left(w\right):=2\Phi\left(\frac{w}{2v_{n,\tau}}\right)-1.
\]
This function is increasing and concave on $[0,\infty)$, as follows from
\[
g'_{n,\tau}\left(w\right)=\frac{1}{v_{n,\tau}}\phi\left(\frac{w}{2v_{n,\tau}}\right)\ge0,
\qquad
g''_{n,\tau}\left(w\right)=-\frac{w}{4v_{n,\tau}^3}\phi\left(\frac{w}{2v_{n,\tau}}\right)\le0.
\]

Write $\E_{\mathrm{prior}}$ for expectation over the prior, the observations, and $U$. If the average width under the prior is infinite, the desired supremum lower bound is immediate. In the finite case, honesty at every normal mean, the tower property, the posterior bound, and Jensen's inequality for the concave function $g_{n,\tau}$ \citep[Theorem~1.6.2]{Durrett2019} give, respectively,
\[
\begin{aligned}
1-\alpha
&\le\int_{\R}\Prb_{N\left(\mu,v^2\right)}\left(\mu\in\CI\right)
\frac{\phi\left(\mu/\tau\right)}{\tau}\,d\mu\\
&=\E_{\mathrm{prior}}\left[\Prb\left(\mu\in\CI\mid X_1,\ldots,X_n,U\right)\right]\\
&\le\E_{\mathrm{prior}}\left[g_{n,\tau}\left(\Width\right)\right]\\
&\le g_{n,\tau}\left(\E_{\mathrm{prior}}\Width\right)
=2\Phi\left(\frac{\E_{\mathrm{prior}}\Width}{2v_{n,\tau}}\right)-1.
\end{aligned}
\]
Inverting $\Phi$ yields $\E_{\mathrm{prior}}\Width\ge2z_{\alpha/2}v_{n,\tau}$. A supremum over $\mu$ is at least its average under the prior, so
\[
\sup_{\mu\in\R}\E_{N\left(\mu,v^2\right)}\Width
\ge\E_{\mathrm{prior}}\Width
\ge2z_{\alpha/2}v_{n,\tau}.
\]
Finally, $v_{n,\tau}\uparrow v/\sqrt n$ as $\tau\to\infty$. Since the normal location family is contained in the supremum in \eqref{eq:Gaussianlower}, this proves (i), including for randomized intervals.

This argument is related to the expected-length identity of \citet[Section~1, equation~(2)]{Pratt1961}. In the present model, Tonelli's theorem gives, for every $\mu\in\R$,
\[
\E_{N\left(\mu,v^2\right)}\Width
=\int_{\R}\Prb_{N\left(\mu,v^2\right)}\left(\theta\in\CI\right)\,d\theta.
\]
Removing the single point $\theta=\mu$ does not change the integral, so expected width equals the integrated probability of covering false means. Averaging over the $N(0,\tau^2)$ prior gives $\E_{\mathrm{prior}}\Width$, the weighted expected-length criterion considered in Section~4 of that paper.

For (ii), fix $p\in(0,1)$ and consider
\[
Q_\pm=p\delta_x+\left(1-p\right)\delta_{x\pm a},\qquad
a=K\{p\left(1-p\right)^q+\left(1-p\right)p^q\}^{-1/q}.
\]
Their means are $x\pm(1-p)a$. The deviations from these means have magnitudes $(1-p)a$ and $pa$, with probabilities $p$ and $1-p$. Thus their central $q$th moments equal
\[
a^q\left\{p\left(1-p\right)^q+\left(1-p\right)p^q\right\}=K^q.
\]
Both distributions belong to $\PP$, and their means are $x\pm d$, where
\begin{equation}\label{eq:atomdistance}
d=K\left[p+\frac{p^q}{\left(1-p\right)^{q-1}}\right]^{-1/q}.
\end{equation}
Put $E_x=\{X_1=\cdots=X_n=x\}$. For either sign, the exact
decomposition and the bound on its second term are
\[
\begin{aligned}
1-\alpha
&\le\Prb_{Q_\pm}(x\pm d\in\CI)\\
&=p^n\ind_{\{x\pm d\in\CI(x,\ldots,x)\}}
  +\Prb_{Q_\pm}(\{x\pm d\in\CI\}\cap E_x^c)\\
&\le p^n\ind_{\{x\pm d\in\CI(x,\ldots,x)\}}+1-p^n.
\end{aligned}
\]
If $p^n>\alpha$, either inclusion indicator being zero would
contradict this inequality. Hence
\[
\operatorname{Width}(\CI(x,\ldots,x))\ge2d.
\]
Taking $p=\gamma^{1/n}$ and then $\gamma\downarrow\alpha$ proves
\eqref{eq:atomlower}. For its limiting constant, write
$p_n=\alpha^{1/n}$ and $a=1-1/q$. Then
\[
\frac{n^a d_n(\alpha)}K
=\frac{\{n(1-p_n)\}^a}
       {\{p_n(1-p_n)^{q-1}+p_n^q\}^{1/q}}
\longrightarrow\{\log(1/\alpha)\}^a\quad\mbox{as}\quad n\to\infty.
\]

For (iii), let $U$ denote the external randomization and fix $\gamma>\alpha$. For every $\theta\in[x-d_n(\gamma),x+d_n(\gamma)]\setminus\{x\}$,
a two-point law with mass $p=\gamma^{1/n}$ at $x$ and mean $\theta$
belongs to $\PP$: take its other support point to be
$x+(\theta-x)/(1-p)$ and use the preceding moment calculation.
At $\theta=x$, honesty at $\delta_x$ already gives inclusion
probability at least $1-\alpha\ge1-\alpha/\gamma$.
For $\theta\ne x$, the alternative law's coverage is at most
\[
1-\gamma+\gamma\Prb_U\left(\theta\in \CI\left(x,\ldots,x;U\right)\right).
\]
Hence its last probability is at least $1-\alpha/\gamma$. Integration over $\theta$ and Tonelli's theorem yield
\[
\E_{\delta_x}\Width\ge2d_n\left(\gamma\right)\left(1-\alpha/\gamma\right).
\]
One obtains a stronger bound by using a different $\gamma$ at each distance from $x$. The function $d_n$ is continuous and strictly decreasing. For $0<u<d_n(\alpha)$, let $\gamma_n(u)\in(\alpha,1)$ solve $d_n(\gamma_n(u))=u$. Applying the preceding inclusion-probability argument to $x+u$ and $x-u$, then integrating, gives
\[
\E_{\delta_x}\Width
\ge2\int_0^{d_n\left(\alpha\right)}
\left(1-\frac\alpha{\gamma_n\left(u\right)}\right)\,du
=2\alpha\int_0^{\log\left(1/\alpha\right)}e^t d_n\left(e^{-t}\right)\,dt.
\]
To verify the equality, put $T=\log(1/\alpha)$ and $D(t)=d_n(e^{-t})$. Substitution and integration by parts give
\[
\int_0^{D(T)}\left(1-\frac\alpha{\gamma_n(u)}\right)\,du
=\int_0^T\left(1-\alpha e^t\right)D'(t)\,dt
=\alpha\int_0^T e^tD(t)\,dt.
\]
Both boundary terms vanish: $D(0)=0$ by continuity and $\alpha e^T=1$. The substitution can first be made away from zero and then extended by monotone convergence. For every fixed $\gamma\in(\alpha,1)$, the integrand in the first integral is at least $1-\alpha/\gamma$ on $0<u<d_n(\gamma)$. This proves both inequalities in \eqref{eq:randomatomlower}.
Finally,
\[
0\le\frac{n^{1-1/q}d_n\left(e^{-t}\right)}K
\le e^{t/n}t^{1-1/q},
\qquad 0\le t\le\log\left(1/\alpha\right).
\]
The bound follows by retaining the second term in \eqref{eq:dn} and using $n(1-e^{-t/n})\le t$. Dominated convergence and the limit following \eqref{eq:dn} show that the normalized integral lower bound tends to
$2\alpha\int_0^{\log(1/\alpha)}e^t t^{1-1/q}\,dt>0$, also justifying the lower constant in \eqref{eq:frontierbounds}.
\end{proof}

\subsection{Proof of Corollary~\ref{cor:rate}}\label{app:rate}
\begin{proof}
Fix any interval in the infimum defining $\mathcal M_n(v)$. Its maximum expected width over the variance-restricted subclass is at least its expected width at each point mass. For $v>0$, the subclass also contains the entire normal location family with variance $v^2$. The two parts of Theorem~\ref{thm:lower} therefore give the two lower bounds for every admissible interval; taking the infimum preserves both bounds. When $v=0$, only the point-mass argument is needed.

For the upper bound, choose the particular interval in Theorem~\ref{thm:construction} and take the supremum of~\eqref{eq:constructionmean} over $\sig\le v$. Finally, $d_n(\alpha)/(K n^{-1+1/q})$ has a strictly positive finite limit and is positive for each $n$. Its infimum over all $n$ is therefore positive. Combining this observation with
\[
\max\{a,b\}\le a+b\le2\max\{a,b\},\qquad a,b\ge0,
\]
gives the claimed rate, including when $v$ varies with $n$. For randomized intervals the same argument uses~\eqref{eq:randomatomlower}.
\end{proof}

\subsection{Proof of Proposition~\ref{prop:pointwise}}\label{app:pointwise}
We first record the atom inequality used in the construction. If
$P(\{x\})=p\in(0,1)$, then
\[
\E_P[X-\mu_P\mid X\ne x]=-\frac{p(x-\mu_P)}{1-p}.
\]
Conditional Jensen's inequality therefore gives
\begin{equation}\label{eq:atomJensen}
\begin{aligned}
\E_P|X-\mu_P|^q
&=p|x-\mu_P|^q+(1-p)\E_P[|X-\mu_P|^q\mid X\ne x]\\
&\ge p|x-\mu_P|^q+(1-p)|\E_P[X-\mu_P\mid X\ne x]|^q\\
&=|x-\mu_P|^q\left[p+\frac{p^q}{(1-p)^{q-1}}\right].
\end{aligned}
\end{equation}
The bracket is strictly increasing, since its derivative is
\[
1+\frac{q p^{q-1}}{(1-p)^{q-1}}
 +\frac{(q-1)p^q}{(1-p)^q}>0.
\]
If $p^m\ge\gamma$, then $p\ge\gamma^{1/m}$, so
\eqref{eq:atomJensen} and the moment bound imply
$|\mu_P-x|\le d_m(\gamma)$. Taking the contrapositive gives
\begin{equation}\label{eq:atomcoverage}
|\mu_P-x|>d_m(\gamma)
\quad\Longrightarrow\quad
\Prb_P(X_1=\cdots=X_m=x)<\gamma.
\end{equation}
For $p=0$ the probability is zero; for $p=1$ the mean equals $x$.

\begin{proof}[Construction and upper bound in Proposition~\ref{prop:pointwise}]
We specify one procedure for every $P\in\PP$ and every sample size.
In particular, its initial cutoff will depend only on $q,\alpha$,
not on the unknown variance.

For $n\ge4$, put $k=\lfloor\sqrt n\rfloor$, $m=n-k$, and
\begin{equation}\label{eq:pilottuning}
\epsilon_n=\frac\alpha4 n^{-5(q-2)/(8q)},\qquad
v_n=K^2 n^{-3(q-2)/(4q)}.
\end{equation}
Throughout this proof, $\bar X_m$ and $\widehat\sigma_m$ are computed
from $X_{k+1},\ldots,X_n$, with divisor $m$ for the variance.

We first choose the deterministic inflation sequence and initial cutoff.
Put $a=1/2-1/q>0$. Lemma~\ref{lem:smallinflation}, uniformly over
miscoverage levels in $[\alpha/2,\alpha]$, supplies a number
$t_j\in(0,1]$ for each inflation $b=1/j$.
One explicit choice is supplied by
\eqref{eq:uniformsmallinflationthreshold} below.
Starting with $N_0=3$, choose
\[
N_j=\max\left\{N_{j-1}+1,\,4,\,
 \left\lceil(2^a/t_j)^{4/a}\right\rceil\right\},
\qquad
b_n=\frac1j\quad(N_j\le n<N_{j+1}).
\]
Then $N_j\uparrow\infty$, $b_n\downarrow0$, and all these choices
depend only on $q,\alpha$. If $\sig^2\ge v_n$ and $n\ge N_j$, then
\[
t_{m,P}=\frac K\sig m^{-a}
\le n^{3a/4}m^{-a}
\le2^a n^{-a/4}\le t_j,
\]
where $m\ge n/2$ for $n\ge4$. Since
$\alpha-\epsilon_n\in[\alpha/2,\alpha]$, it follows that, for
every $n\ge N_1$,
\begin{equation}\label{eq:pilotGaussian}
I_n^{\mathrm G}
=\bar X_m\ \pm\left[
 z_{(\alpha-\epsilon_n)/2}\frac{\widehat\sigma_m}{\sqrt m}
 +\frac{b_nK}{m^{1-1/q}}\right]
\end{equation}
satisfies
\[
\sup_{P\in\PP:\,\sig^2\ge v_n}
\Prb_P(\mu_P\notin I_n^{\mathrm G})\le\alpha-\epsilon_n.
\]

For $n<N_1$, report the confidence interval $[\overline X_n\pm K/\sqrt{n\alpha}]$.
For $n\ge N_1$, compute the pilot variance
$\widehat V_k=k^{-1}\sum_{i=1}^k(X_i-\bar X_k)^2$ and put
\[
\mathcal F_k=\sigma(X_1,\ldots,X_k),\qquad
G_n=\{\widehat V_k\ge v_n/\epsilon_n\},\qquad x=X_1.
\]
On $G_n$, report $I_n^{\mathrm G}$. On $G_n^c$, check whether
all $m$ main observations equal the first pilot observation:
\[
A_n=\{X_{k+1}=\cdots=X_n=x\}.
\]
Report $x\pm d_m(\alpha-2\epsilon_n)$ on $G_n^c\cap A_n$,
and otherwise report
\begin{equation}\label{eq:pilotfallback}
\bar X_m\ \pm\frac K{\sqrt{m\epsilon_n}}.
\end{equation}
For the proof, let $I_n^{\mathrm F}$ denote the interval defined by
these last two cases on every sample. Thus
\[
I_n^{\mathrm F}=
\begin{cases}
x\pm d_m(\alpha-2\epsilon_n),&A_n,\\
\bar X_m\pm K/\sqrt{m\epsilon_n},&A_n^c,
\end{cases}
\qquad
\CI=
\begin{cases}I_n^{\mathrm G},&G_n,\\I_n^{\mathrm F},&G_n^c.
\end{cases}
\]

\paragraph{Finite-sample coverage.}
The initial Chebyshev interval has failure probability at most
$\alpha\sig^2/K^2\le\alpha$. Now let $n\ge N_1$.
Conditional on $\mathcal F_k$, the main sample is iid from $P$
and $x$ is fixed. With $p_x=P(\{x\})$,
\[
\Prb_P(A_n\mid\mathcal F_k)=p_x^m,
\qquad
\ind_{\{|\mu_P-x|>d_m(\alpha-2\epsilon_n)\}}p_x^m
\le\alpha-2\epsilon_n,
\]
where the second assertion is \eqref{eq:atomcoverage}.
Also, by conditional Chebyshev,
\[
\Prb_P\left(|\bar X_m-\mu_P|>\frac K{\sqrt{m\epsilon_n}}
       \,\middle|\,\mathcal F_k\right)
\le\frac{\sig^2/m}{K^2/(m\epsilon_n)}\le\epsilon_n.
\]
Decomposing according to $A_n$ and enlarging the second failure
event therefore yields, almost surely,
\begin{equation}\label{eq:pilotconditionalcoverage}
\begin{aligned}
\Prb_P(\mu_P\notin I_n^{\mathrm F}\mid\mathcal F_k)
&=\ind_{\{|\mu_P-x|>d_m(\alpha-2\epsilon_n)\}}p_x^m\\
&\quad+\Prb_P\left(A_n^c\cap
 \left\{|\bar X_m-\mu_P|>\frac K{\sqrt{m\epsilon_n}}\right\}
 \,\middle|\,\mathcal F_k\right)\\
&\le(\alpha-2\epsilon_n)+\epsilon_n=\alpha-\epsilon_n.
\end{aligned}
\end{equation}
No independence between $A_n$ and $\bar X_m$ is used here.

If $\sig^2\ge v_n$, the Gaussian calibration is also valid
conditionally on the pilot, because $I_n^{\mathrm G}$ uses only the
independent main sample and deterministic tuning parameters. Hence
\[
\begin{aligned}
\Prb_P(\mu_P\notin\CI\mid\mathcal F_k)
&=\ind_{G_n}\Prb_P(\mu_P\notin I_n^{\mathrm G}\mid\mathcal F_k)
 +\ind_{G_n^c}\Prb_P(\mu_P\notin I_n^{\mathrm F}\mid\mathcal F_k)\\
&\le\alpha-\epsilon_n.
\end{aligned}
\]
If $\sig^2<v_n$, use instead
\[
\E_P\widehat V_k=(1-1/k)\sig^2<v_n,
\qquad
\Prb_P(G_n)\le\frac{\epsilon_n\E_P\widehat V_k}{v_n}
\le\epsilon_n.
\]
Combining this Markov bound with \eqref{eq:pilotconditionalcoverage},
\[
\begin{aligned}
\Prb_P(\mu_P\notin\CI)
&\le\Prb_P(G_n)
 +\E_P[\ind_{G_n^c}\Prb_P(\mu_P\notin I_n^{\mathrm F}\mid\mathcal F_k)]\\
&\le\Prb_P(G_n)+(\alpha-\epsilon_n)\Prb_P(G_n^c)
\le\alpha.
\end{aligned}
\]
These cases establish honesty for every $P$ and every $n$.

\paragraph{Width at a fixed distribution.}
Fix $P$ with $\sig>0$. The law of large numbers gives
$\widehat V_k\xrightarrow{P}\sig^2$, while
\[
\frac{v_n}{\epsilon_n}
=\frac{4K^2}{\alpha}n^{-(q-2)/(8q)}\longrightarrow0.
\]
For all sufficiently large $n$ (in this pointwise argument only),
\[
\Prb_P(G_n^c)
\le\Prb_P(|\widehat V_k-\sig^2|>\sig^2/2)\longrightarrow0.
\]
Put $z=z_{\alpha/2}$ and $z_n=z_{(\alpha-\epsilon_n)/2}$.
The width $W_n^{\mathrm G}$ of \eqref{eq:pilotGaussian} satisfies
the exact identity
\[
\begin{aligned}
W_n^{\mathrm G}-\frac{2z\sig}{\sqrt n}
={}&\frac{2z_n(\widehat\sigma_m-\sig)}{\sqrt m}
 +\frac{2\sig(z_n-z)}{\sqrt m}\\
&+2z\sig\left(\frac1{\sqrt m}-\frac1{\sqrt n}\right)
 +\frac{2b_nK}{m^{1-1/q}}.
\end{aligned}
\]
Lemma~\ref{lem:sd} makes the first term $o_P(Kn^{-1+1/q})$.
The remaining terms have this order because $b_n\to0$, $m/n\to1$,
and
\[
\begin{gathered}
z_n-z=O(\epsilon_n),\qquad
\epsilon_n n^{1/2-1/q}
=\frac\alpha4 n^{-(q-2)/(8q)}\to0,\\
\frac1{\sqrt m}-\frac1{\sqrt n}
=\frac{k}{\sqrt m\sqrt n(\sqrt n+\sqrt m)}=O(n^{-1}).
\end{gathered}
\]
For every $\eta>0$, therefore,
\[
\begin{aligned}
&\Prb_P\left(\left|\Width-\frac{2z\sig}{\sqrt n}\right|
      >\eta K n^{-1+1/q}\right)\\
&\quad\le\Prb_P(G_n^c)
 +\Prb_P\left(\left|W_n^{\mathrm G}-\frac{2z\sig}{\sqrt n}\right|
      >\eta K n^{-1+1/q}\right)\longrightarrow0.
\end{aligned}
\]
This proves \eqref{eq:ptregular}.

At $P=\delta_x$, $\widehat V_k=0$ and $A_n$ occurs surely.
Thus for $n\ge N_1$ the width is exactly
$2d_m(\alpha-2\epsilon_n)$. If
$p_n=(\alpha-2\epsilon_n)^{1/m}$ and $a=1-1/q$, then
\[
\frac{n^a d_m(\alpha-2\epsilon_n)}K
=\left(\frac nm\right)^a
 \frac{\{m(1-p_n)\}^a}
 {\{p_n(1-p_n)^{q-1}+p_n^q\}^{1/q}}
\longrightarrow\{\log(1/\alpha)\}^a.
\]
This proves \eqref{eq:ptatom}; the finitely many initial intervals
also cover $x$ surely. The same sequence attains the stated
pointwise bound for every $c_1\ge1$.
\end{proof}

\begin{proof}[Lower bounds in Proposition~\ref{prop:pointwise}]
The point-mass and Gaussian arguments constrain different coefficients. At a point mass, the reported width is deterministic for a nonrandomized interval. If $c_2<2\{\log(1/\alpha)\}^{1-1/q}$, choose the slack in~\eqref{eq:pointwisecriterion} smaller than the difference. Theorem~\ref{thm:lower}(ii) then makes the exceedance probability equal to one for all sufficiently large $n$, a contradiction. Thus $c_2\ge2\{\log(1/\alpha)\}^{1-1/q}$.

To show $c_1\ge1$, fix an admissible normal variance $v^2>0$ and a proper normal prior on its location parameter. Such a variance exists because a standard normal variable has a finite absolute moment of every order, so $v$ can be chosen sufficiently small. If \eqref{eq:pointwisecriterion} held with $c_1<1$, then for every fixed $\mu$ and every $\eta>0$,
\[
\Prb_{N\left(\mu,v^2\right)}\left(\Width>2\left(c_1z_{\alpha/2}+\eta\right)v/\sqrt n\right)\to0.
\]
To obtain this implication, fix any positive slack in~\eqref{eq:pointwisecriterion} and use $K n^{-1+1/q}=o(n^{-1/2})$. Each probability in the display is bounded by one, so dominated convergence permits integration over the fixed proper prior. The same probability therefore tends to zero under the prior predictive law; no uniform convergence in $\mu$ is required.

Write $b_n=2(c_1z_{\alpha/2}+\eta)v/\sqrt n$. The normal posterior calculation in Appendix~\ref{app:lower} gives $v_{n,\tau}\sim v/\sqrt n$ and bounds posterior coverage by the increasing function $g_{n,\tau}(\Width)$. Splitting according to $\{\Width\le b_n\}$ and using $0\le g_{n,\tau}\le1$ gives
\[
\E_{\mathrm{prior}}g_{n,\tau}(\Width)
\le g_{n,\tau}(b_n)
+\Prb_{\mathrm{prior}}(\Width>b_n).
\]
The right side tends to $2\Phi(c_1z_{\alpha/2}+\eta)-1$. Choose $\eta>0$ so small that $c_1z_{\alpha/2}+\eta<z_{\alpha/2}$. The limiting upper bound is then strictly smaller than $1-\alpha$, contradicting honest prior-averaged coverage. This argument also permits randomized intervals.
\end{proof}

\subsection{Proof of Theorem~\ref{thm:impossible}}\label{app:impossible}
\begin{proof}
The argument first transfers a proposed width bound between rare-event
experiments and then compares several means that cannot all fit in an
interval of that width. We use the convention
$\TV(P,Q)=\sup_E|P(E)-Q(E)|$.

For a fixed $a>0$ and $0<\lambda<a^{-q}$, consider
\eqref{eq:poissonfamily} for $n>\lambda$. If $B\sim\operatorname{Bernoulli}(p)$,
then $\E|B-p|^q\le\E(B-p)^2\le p$. Consequently,
\[
\E_{P_{n,\lambda}}|X-\mu_{n,\lambda}|^q
\le K^qa^qn\frac\lambda n<K^q.
\]
Put $s_n=K n^{-1+1/q}$. The mean and standard deviation satisfy
\begin{equation}\label{eq:poissonparameters}
\frac{\mu_{n,\lambda}}{s_n}=a\lambda,
\qquad
\frac{\sigma_{n,\lambda}}{\sqrt n\,s_n}
=a\sqrt{\lambda(1-\lambda/n)}.
\end{equation}
The count $N_n$ of nonzero observations has law $\Bin(n,\lambda/n)$.
Le Cam's Poisson approximation \citep{LeCam1960} gives, for example,
\[
\TV\{\mathcal L_{P_{n,\lambda}}(N_n),\Pois(\lambda)\}
\le\frac{2\lambda^2}{n}.
\]

For two positive intensities $\lambda,\lambda_0$, the sample likelihood
ratio is
\begin{equation}\label{eq:LR}
\frac{dP_{n,\lambda}^{\otimes n}}{dP_{n,\lambda_0}^{\otimes n}}
=\left(\frac\lambda{\lambda_0}\right)^{N_n}
 \left(\frac{1-\lambda/n}{1-\lambda_0/n}\right)^{n-N_n}.
\end{equation}
For $n\ge2\max(\lambda,\lambda_0)$ and $N_n\le M$, this ratio is
at most
\[
C_M=\exp(2|\lambda-\lambda_0|)
       \max\{1,(\lambda/\lambda_0)^M\}.
\]
Indeed, the mean value theorem gives
$|\log(1-\lambda/n)-\log(1-\lambda_0/n)|
\le2|\lambda-\lambda_0|/n$.
For every sample event $E_n$, therefore,
\[
\begin{aligned}
\Prb_{P_{n,\lambda}}(E_n)
&\le C_M\Prb_{P_{n,\lambda_0}}(E_n)
    +\Prb_{P_{n,\lambda}}(N_n>M)\\
&\le C_M\Prb_{P_{n,\lambda_0}}(E_n)+\frac\lambda{M+1}.
\end{aligned}
\]
Taking first $n\to\infty$ and then $M\to\infty$ proves contiguity;
interchanging the intensities proves mutual contiguity. This proof
also applies after adjoining independent auxiliary randomness,
because the likelihood ratio is unchanged.

Suppose finite $A,B\ge0$ satisfy \eqref{eq:impossiblebound}.
Choose an integer $J$ and a number $h>0$ such that
\[
J(1-\alpha)/2>1,\qquad (J-1)h/2<(1-\alpha)/4.
\]
Choose $a>0$ sufficiently small that, with
\[
\lambda_*=\tfrac12a^{-q},\qquad
\lambda_j=\lambda_*+jh\sqrt{\lambda_*},\quad 0\le j<J,
\]
all $\lambda_j<a^{-q}$ and
\begin{equation}\label{eq:spacing}
a h\sqrt{\lambda_*}=\frac h{\sqrt2}a^{1-q/2}>B+1.
\end{equation}
Such an $a$ exists because $q>2$. Finally, choose
$\lambda_0\in(0,a^{-q})$ with $Aa\sqrt{\lambda_0}<1$.
The assumed width bound implies
\[
\Prb_{P_{n,\lambda_0}}(\Width>(B+1)s_n)\to0,
\]
since $A\sigma_{n,\lambda_0}/\sqrt n+Bs_n<(B+1)s_n$.
Contiguity transfers this conclusion to $P_{n,\lambda_*}$.

It remains to transfer coverage of the different means to that
single experiment. The relative entropy of two Poisson laws is
\[
\begin{aligned}
\KL\{\Pois(\lambda_*)\|\Pois(\lambda_j)\}
&=\lambda_*\log(\lambda_*/\lambda_j)+\lambda_j-\lambda_*\\
&=\lambda_*\{u-\log(1+u)\}
\le\frac{j^2h^2}{2},\qquad u=\frac{jh}{\sqrt{\lambda_*}}.
\end{aligned}
\]
Pinsker's inequality \citep[Lemma~2.5]{Tsybakov2009} gives a total
variation bound $jh/2$. Conditional on the count, the sample has
the same law for every intensity. Taking the count and reconstructing
the sample through this common conditional law give the two inequalities
needed for
\[
\begin{aligned}
\TV(P_{n,\lambda_*}^{\otimes n},P_{n,\lambda_j}^{\otimes n})
&=\TV\{\Bin(n,\lambda_*/n),\Bin(n,\lambda_j/n)\}\\
&\le\frac{jh}{2}+\frac{2(\lambda_*^2+\lambda_j^2)}n.
\end{aligned}
\]
These distances are also unchanged by independent randomization.
Write
\[
\rho_n=\left(1-\alpha-inf_{P\in\PP}
                    \Prb_P(\mu_P\in\CI)\right)_+\longrightarrow0.
\]
For every $j$, the preceding bound implies
\[
\begin{aligned}
\Prb_{P_{n,\lambda_*}}(\mu_{n,\lambda_j}\in\CI)
&\ge\Prb_{P_{n,\lambda_j}}(\mu_{n,\lambda_j}\in\CI)
   -\TV(P_{n,\lambda_*}^{\otimes n},P_{n,\lambda_j}^{\otimes n})\\
&\ge1-\alpha-\rho_n-jh/2-O(n^{-1})
\ge(1-\alpha)/2
\end{aligned}
\]
for all sufficiently large $n$.
Let $C_n=\sum_{j=0}^{J-1}\ind_{\{\mu_{n,\lambda_j}\in\CI\}}$.
The means are separated by $ah\sqrt{\lambda_*}s_n>(B+1)s_n$,
so
\[
C_n\le1+(J-1)\ind_{\{\Width>(B+1)s_n\}}.
\]
Taking expectations under $P_{n,\lambda_*}$ yields the contradiction
\[
1<\frac{J(1-\alpha)}2
\le\liminf_n\E_{P_{n,\lambda_*}}C_n
\le\limsup_n\E_{P_{n,\lambda_*}}C_n\le1.
\]
Finally, $A=2c_1z_{\alpha/2}$ and $B=c_2+\varepsilon$ exclude
\eqref{eq:uniformcriterion} for any finite pair $(c_1,c_2)$.
\end{proof}

\subsection{Proof of Corollary~\ref{cor:degenerate}}\label{app:degenerate}
\begin{proof}
Write $Y_{n,P}=\Width/r_n(P)$. If $a_n(P)\le M$ uniformly, enlarge $M$ if necessary so that $M\ge0$. Then
\[
\{Y_{n,P}>M+1\}\subseteq\{|Y_{n,P}-a_n(P)|>1\}.
\]
Taking probabilities and the supremum over $P$ yields the forbidden upper bound in Theorem~\ref{thm:impossible}, with $A=B=M+1$.

For the more general assertion, uniform tightness supplies $M<\infty$ for which $\sup_P\Prb_P(Y_{n,P}>M)<1/4$ for all sufficiently large $n$. Uniform concentration at tolerance one also makes $\sup_P\Prb_P(|Y_{n,P}-a_n(P)|>1)<1/4$. If $a_n(P)>M+1$ for some $P$, then
\[
\frac34<\Prb_P(Y_{n,P}\le M)
\le\Prb_P(|Y_{n,P}-a_n(P)|>1)<\frac14,
\]
a contradiction. The profiles are therefore uniformly bounded above eventually, and the first part applies. This uses only the definition of tightness, not a distributional limit; compare \citet[Chapter~2]{vdV1998}.
\end{proof}

\subsection{Proof of Theorem~\ref{thm:construction}}\label{app:coverage}
We first prove the existence of $C_{q,\alpha}$ in Theorem~\ref{thm:construction}. The auxiliary lemmas also justify the construction in Appendix~\ref{app:pointwise}.

For $\sig>0$, put
\begin{equation}\label{eq:t}
t=t_{n,P}=\frac K\sig n^{-1/2+1/q}
=\frac{K\sqrt n}{\sig\,n^{1-1/q}},\qquad
\gamma_q=\begin{cases}q,&2<q\le3,\\q/\left(q-2\right),&q>3.\end{cases}
\end{equation}
In particular, $\gamma_q>1$ and $t\ge n^{-1/2+1/q}$.

\begin{lemma}[Normal approximation]\label{lem:BE}
With $B_q=32$ for $2<q<3$ and $B_q=1$ for $q\ge3$,
\begin{equation}\label{eq:BE}
\sup_x\left|\Prb_P\left(\frac{\sqrt n\left(\overline{X}_n-\mu_P\right)}\sig\le x\right)-\Phi\left(x\right)\right|
\le B_qt^{\gamma_q}.
\end{equation}
\end{lemma}

\begin{proof}
For moments of order at least three, the ordinary Berry--Esseen theorem suffices. For a moment between two and three, we first remove observations larger than the natural cutoff $\sqrt n\,\sig$ and keep track of the truncation probability, the induced mean shift, and the variance change.

The iid Berry--Esseen inequality states that the normal-approximation error is at most $\E|X-\mu_P|^3/(\sig^3\sqrt n)$ when the third absolute moment is finite; constant one is valid by \citet{KS2010}. See also \citet[Chapter~5]{Petrov1995} for the theorem and its proof. This proves the case $q=3$. For $q>3$, apply H\"older's inequality to $|Y|^3=(|Y|^2)^{(q-3)/(q-2)}(|Y|^q)^{1/(q-2)}$, with $Y=X-\mu_P$. This gives
\[
\E|X-\mu_P|^3\le\sig^{2\left(q-3\right)/\left(q-2\right)}K^{q/\left(q-2\right)},
\]
so the same inequality gives \eqref{eq:BE} with $B_q=1$.

For $2<q<3$, a truncation argument gives the stated constant. Let $Y=(X-\mu_P)/\sig$ and $L=\E|Y|^q/n^{(q-2)/2}\le t^q$. If $L>1/4$, the trivial bound 1 suffices. Otherwise put $V=Y\ind\{|Y|\le\sqrt n\}$, $u=\E V$, and $v^2=\operatorname{Var}(V)$. Then
\[
n\Prb\left(|Y|>\sqrt n\right)\le L,\qquad
\sqrt n|u|\le L,\qquad
1-L-L^2\le v^2\le1.
\]
For example, $u=-\E[Y\ind\{|Y|>\sqrt n\}]$ because $\E Y=0$, and the tail first and second moments are bounded by $\E|Y|^q$ divided by the appropriate power of $\sqrt n$. This proves the three displayed bounds; in particular $v^2\ge1/2$. Also
\[
\frac{\E|V-u|^3}{\sqrt n}
\le\frac{8\E|V|^3}{\sqrt n}\le8L.
\]
Construct the two sums from the same $Y_i$. They differ only if at least one $|Y_i|>\sqrt n$, an event of probability at most $n\Prb(|Y|>\sqrt n)\le L$. Their distribution functions consequently differ by at most $L$. Berry--Esseen for the centered truncated sum costs at most $8L/v^3\le16\sqrt2 L$. For the normal shift and scale corrections, the mean value theorem gives
\[
\begin{aligned}
\sup_x|\Phi((x-\sqrt n u)/v)-\Phi(x/v)|
&\le\frac{\sqrt n|u|}{v\sqrt{2\pi}}\le L,\\
\sup_x|\Phi(x/v)-\Phi(x)|
&\le\frac{v^{-1}-1}{\sqrt{2\pi e}}\le L.
\end{aligned}
\]
For the last inequality, use
$v^{-1}-1=(1-v^2)/(v(1+v))$, $1-v^2\le L+L^2$, and
$v\ge1/\sqrt2$. The triangle inequality now gives
\[
\sup_x\left|\Prb\left(n^{-1/2}\sum_iY_i\le x\right)-\Phi(x)\right|
\le L+16\sqrt2 L+L+L<32L\le32t^q.
\] General moment versions are also available in \citet[Chapter~5]{Petrov1995}.
\end{proof}

\begin{lemma}[Underestimation of the standard deviation]\label{lem:lowerSD}
For each fixed $a>0$, there are explicit positive constants $c_{q,a}$ and $\eta_q$ such that, whenever $at\le1$,
\begin{equation}\label{eq:lowerSD}
\Prb_P\left(\hsig<\sig\left(1-at\right)\right)
\le \exp\{-c_{q,a}t^{-\eta_q}\}
+\frac2a t^{\left(q+2\right)/\left(q-2\right)},
\end{equation}
where
\begin{equation}\label{eq:SDconstants}
\eta_q=\begin{cases}q/\left(q-2\right),&2<q\le4,\\4/\left(q-2\right),&q>4,\end{cases}
\qquad
c_{q,a}=\begin{cases}
\dfrac{q-2}{2}\left(\dfrac aq\right)^{q/\left(q-2\right)},&2<q\le4,\\[3pt]
a^2/8,&q>4.
\end{cases}
\end{equation}
In particular the right side is $o(t)$, uniformly over pairs $(n,P)$ with $t_{n,P}\to0$.
\end{lemma}

\begin{proof}
The empirical variance can be too small because the average of $Y_i^2$ is too small or because subtracting the squared sample mean removes too much. We bound these two events separately. The first uses exponential Markov applied to a nonnegative variable, whose negative exponential moment always exists.

Set $Y_i=X_i-\mu_P$, $v=\sig^2$, and $V_n=n^{-1}\sum_iY_i^2$. If $V_n\ge v(1-at/2)$ and $\bar Y_n^2\le avt/2$, then
\[
\hsig^2=V_n-\bar Y_n^2\ge v\left(1-at\right)\ge v\left(1-at\right)^2.
\]
Chebyshev's inequality and $n^{-1}\le t^{2q/(q-2)}$ give
\begin{equation}\label{eq:mean-square}
\Prb_P\left(\bar Y_n^2>avt/2\right)\le\frac2{ant}
\le\frac2a t^{\left(q+2\right)/\left(q-2\right)}.
\end{equation}
It remains to bound $\Prb_P\bigl(V_n-v<-avt/2\bigr)$.

For $2<q\le4$, put $p=q/2\in(1,2]$. For $0\le u\le1$, Taylor's inequality gives $e^{-u}\le1-u+u^2/2\le1-u+u^p$; for $u\ge1$, the same bound follows from $u^p\ge u$ and $e^{-u}\le1$. Using also $\log(1+x)\le x$, we obtain
\[
\log\E e^{-sY_1^2}\le-sv+s^pK^q\qquad\left(s\ge0\right).
\]
Independence and Markov's inequality imply, for every $s\ge0$,
\[
\Prb_P\left(V_n-v<-u\right)
\le\exp\left\{n\left(-su+s^pK^q\right)\right\}.
\]
The minimizing value is $s=(u/(pK^q))^{1/(p-1)}$. Substituting it, and then $u=avt/2$, gives
\[
\Prb_P\left(V_n-v<-u\right)
\le\exp\left\{-\left(p-1\right)p^{-p/\left(p-1\right)}
n u^{p/\left(p-1\right)}K^{-q/\left(p-1\right)}\right\}
=\exp\{-c_{q,a}t^{-q/\left(q-2\right)}\},
\]
where $c_{q,a}=(p-1)p^{-p/(p-1)}(a/2)^{p/(p-1)}$.

For $q>4$, the quadratic exponential bound $e^{-u}\le1-u+u^2/2$ gives the sharper exponent $-nu^2/(2\E Y_1^4)$. H\"older's inequality, with weights $(q-4)/(q-2)$ and $2/(q-2)$ on the second and $q$th moments, gives
\[
\E Y_1^4\le\sig^{2\left(q-4\right)/\left(q-2\right)}K^{2q/\left(q-2\right)}.
\]
The optimized bound becomes
\[
\Prb_P\left(V_n-v<-avt/2\right)
\le\exp\left\{-\frac{na^2v^2t^2}{8\E Y_1^4}\right\}
\le\exp\{-\left(a^2/8\right)t^{-4/\left(q-2\right)}\}.
\]
Combine this with~\eqref{eq:mean-square} using the union bound. Finally, the polynomial exponent $(q+2)/(q-2)$ is greater than one, and $e^{-c t^{-\eta}}/t\to0$ for every $c,\eta>0$; this proves the uniform $o(t)$ assertion. The exponential-Markov method is the Chernoff method; see \citet[Chapter~2]{BLM2013}.
\end{proof}

A similar bound follows from \citet[Lemma~C.2, equation~(C.1)]{CK2025}, applied to the squared centered observations $Y_i^2$ with $\varepsilon=\min(q/2,2)-1$.

\begin{lemma}[Arbitrarily small inflation in the Gaussian regime]\label{lem:smallinflation}
For each fixed $b>0$ and $\alpha\in(0,1)$, there exists $t_*=t_*(q,\alpha,b)>0$ such that
\begin{equation}\label{eq:smallinflation}
\Prb_P\left(|\overline{X}_n-\mu_P|>
\frac{z_{\alpha/2}\hsig}{\sqrt n}+\frac{bK}{n^{1-1/q}}\right)\le\alpha
\quad\text{whenever }0<t_{n,P}\le t_*.
\end{equation}
The threshold can be chosen uniformly for $\alpha$ in any compact subinterval of $(0,1)$.
\end{lemma}

\begin{proof}
We compare the improvement from a slightly larger Gaussian cutoff, which is linear in $t$, with the normal-approximation and variance-underestimation errors, which are smaller than linear in $t$.

Take $a=b/(2z_{\alpha/2})$ in \eqref{eq:lowerSD}. On the complement of the event bounded there,
\[
z_{\alpha/2}\hsig/\sig+bt\ge z_{\alpha/2}+bt/2.
\]
Lemma~\ref{lem:BE} and \eqref{eq:lowerSD} bound the left side of \eqref{eq:smallinflation} by
\begin{equation}\label{eq:calibration}
2\{1-\Phi(z_{\alpha/2}+bt/2)\}+2B_qt^{\gamma_q}
+e^{-c_{q,a}t^{-\eta_q}}+\frac2a t^{\left(q+2\right)/\left(q-2\right)}.
\end{equation}
There are two normal-approximation errors because the interval has two tails. The final two terms bound the event on which the standard deviation is underestimated. All three error terms are $o(t)$ by $\gamma_q>1$ and Lemma~\ref{lem:lowerSD}. On the other hand, integration of the normal density gives
\[
\alpha-2\{1-\Phi(z_{\alpha/2}+bt/2)\}=b\phi\left(z_{\alpha/2}\right)t+o\left(t\right).
\]
Choose $t_*$ small enough that $at_*\le1$ and \eqref{eq:calibration} is at most $\alpha$ throughout $(0,t_*]$. Uniformity in $\alpha$ follows explicitly on every compact subinterval of $(0,1)$: $z_{\alpha/2}$ and $a=b/(2z_{\alpha/2})$ then stay in compact subsets of $(0,\infty)$, the exponential constants have a positive lower bound, and the density in
\[
2\int_{z_{\alpha/2}}^{z_{\alpha/2}+bt/2}\phi\left(x\right)\,dx
\ge bt\phi\left(z_{\alpha/2}+b/2\right),\qquad 0<t\le1,
\]
has a positive uniform lower bound.
\end{proof}

For use in Appendix~\ref{app:pointwise}, the uniform threshold can
also be made explicit. Fix $b>0$ and $\beta\in[\alpha/2,\alpha]$, and put
\[
a_b=\frac{b}{2z_{\alpha/4}},\qquad
h_b=b\phi(z_{\alpha/4}+b/2).
\]
Then $z_{\beta/2}a_b\le b/2$, and, for $0<t\le1$,
\[
\beta-2\{1-\Phi(z_{\beta/2}+bt/2)\}\ge h_b t.
\]
With the constants of Lemmas~\ref{lem:BE} and~\ref{lem:lowerSD}, set
\begin{equation}\label{eq:uniformsmallinflationthreshold}
\begin{split}
t_*(q,[\alpha/2,\alpha],b)=\min\biggl\{&1,a_b^{-1},
 \left(\frac{h_b}{6B_q}\right)^{1/(\gamma_q-1)},
 \left(\frac{a_bh_b}{6}\right)^{(q-2)/4},\\
 &\frac{h_b}{3}\left(\frac{e\eta_q c_{q,a_b}}2\right)^{2/\eta_q}
 \biggr\}.
\end{split}
\end{equation}
For $t$ below this threshold, each of
$2B_qt^{\gamma_q}$,
$(2/a_b)t^{(q+2)/(q-2)}$, and
$\exp\{-c_{q,a_b}t^{-\eta_q}\}$ is at most $h_bt/3$.
The calibration bound is therefore at most $\beta$, simultaneously
for all $\beta\in[\alpha/2,\alpha]$. In the definition of $N_j$,
take $t_j=t_*(q,[\alpha/2,\alpha],1/j)$.

\paragraph{An explicit value of the inflation constant.}
For the choice $b=1$, define the following quantities, all depending only on $q,\alpha$:
\[
a=\frac{1}{2z_{\alpha/2}},\qquad h=\phi(z_{\alpha/2}+1/2),
\]
and take $B_q,\gamma_q$ as in Lemma~\ref{lem:BE} and \eqref{eq:t}, with $c_{q,a},\eta_q$ as in \eqref{eq:SDconstants}. A closed-form threshold is
\begin{equation}\label{eq:explicitthreshold}
t_0\left(q,\alpha\right)=\min\left\{1,a^{-1},
\left(\frac h{6B_q}\right)^{1/\left(\gamma_q-1\right)},
\left(\frac{ah}{6}\right)^{\left(q-2\right)/4},
\frac h3\left(\frac{e\eta_qc_{q,a}}2\right)^{2/\eta_q}\right\}.
\end{equation}
Indeed, for $0<t\le1$, the Gaussian tail improvement is at least $ht$:
\[
\alpha-2\{1-\Phi(z_{\alpha/2}+t/2)\}\ge ht.
\]
The third and fourth entries in \eqref{eq:explicitthreshold} bound the polynomial error terms in \eqref{eq:calibration} by $ht/3$ each. For the remaining term, $\sup_{u>0}u^{2/\eta_q}e^{-u}=(2/(e\eta_q))^{2/\eta_q}$ gives
\[
e^{-c_{q,a}t^{-\eta_q}}
\le\left(\frac2{e\eta_qc_{q,a}}\right)^{2/\eta_q}t^2\le ht/3.
\]
Thus $t_0(q,\alpha)$ is an admissible choice of $t_*(q,\alpha,1)$ in Lemma~\ref{lem:smallinflation}.

\begin{proof}[Proof of Theorem~\ref{thm:construction}]
Coverage is proved by dividing the model according to $t_{n,P}$: small $t$ permits the Gaussian comparison just established, while large $t$ is handled by the deterministic moment term and Chebyshev's inequality.

Use $t_0=t_0(q,\alpha)$ from \eqref{eq:explicitthreshold} and choose
\begin{equation}\label{eq:Cchoice}
C_{q,\alpha}=\max\{1,\alpha^{-1/2}/t_0\}.
\end{equation}
For $t\le t_0$, the radius in \eqref{eq:construction} is at least the valid radius in \eqref{eq:smallinflation}. For $t>t_0$, it is at least $C_{q,\alpha}K n^{-1+1/q}$, and Chebyshev's inequality gives
\[
\Prb_P\left(|\overline{X}_n-\mu_P|>\frac{C_{q,\alpha}K}{n^{1-1/q}}\right)
\le\frac{\sig^2 n^{1-2/q}}{C_{q,\alpha}^2K^2}
=\frac1{C_{q,\alpha}^2t^2}\le\alpha.
\]
At zero variance $\overline{X}_n=\mu_P$ almost surely. This proves coverage for every $n$.

For expected width, the identity $\hsig^2=n^{-1}\sum_i(X_i-\mu_P)^2-(\bar X_n-\mu_P)^2$ gives $\E\hsig^2=(1-1/n)\sig^2$. Jensen's inequality therefore yields $\E\hsig\le\sqrt{\E\hsig^2}\le\sig$, proving~\eqref{eq:constructionmean}.

For the stochastic decomposition, add and subtract $2z_{\alpha/2}\sig/\sqrt n$ in the width and factor out $K n^{-1+1/q}$. Lemma~\ref{lem:sd} gives $\E Z_{n,P}^2\le16$. Hence, by Markov's inequality,
\[
\Prb_P\left(Z_{n,P}>\frac4{\sqrt\delta}\right)
\le\frac{\delta\E_P Z_{n,P}^2}{16}\le\delta,
\]
which proves~\eqref{eq:widthtail}. The fixed-$P$ part of the same lemma gives $Z_{n,P}\to0$ in probability and therefore~\eqref{eq:pointwiseconstruction}. At a point mass $\hsig=0$ exactly.
\end{proof}

\subsection{Proof of Lemma~\ref{lem:sd}}\label{app:sd}
\begin{proof}
For the uniform bound, we truncate the observations before comparing empirical and population second moments. This avoids dividing by the possibly very small population standard deviation. Write $\|Z\|_2=(\E_P|Z|^2)^{1/2}$ throughout this proof.

Let $Y_i=X_i-\mu_P$, $T=Kn^{1/q}$, and define
\[
W=\left(\frac1n\sum_iY_i^2\right)^{1/2},\quad
W_T=\left(\frac1n\sum_iY_i^2\ind_\{|Y_i|\le T\}\right)^{1/2},\quad
v_T=\left(\E Y_1^2\ind\{|Y_1|\le T\}\right)^{1/2}.
\]
On $\{|Y_1|>T\}$ we have $Y_1^2\le |Y_1|^qT^{2-q}$. Thus $\E Y_1^2\ind\{|Y_1|>T\}\le K^qT^{2-q}=K^2n^{-1+2/q}$. Applying $(\sqrt u-\sqrt v)^2\le|u-v|$ to the empirical and population second moments gives
\[
\|W-W_T\|_2\le \frac{K}{n^{1/2-1/q}},\qquad |\sig-v_T|\le \frac{K}{n^{1/2-1/q}}.
\]
If $v_T>0$, use $|W_T-v_T|=|W_T^2-v_T^2|/(W_T+v_T)\le |W_T^2-v_T^2|/v_T$. The mean of $W_T^2$ is $v_T^2$, independence divides its variance by $n$, and $Y_1^4\ind\{|Y_1|\le T\}\le T^2Y_1^2\ind\{|Y_1|\le T\}$. Consequently,
\[
\E\left(W_T-v_T\right)^2
\le\frac{\operatorname{Var}\left(n^{-1}\sum_iY_i^2\ind\{|Y_i|\le T\}\right)}{v_T^2}
\le\frac{T^2}{n}=\frac{K^2}{n^{1-2/q}}.
\]
If $v_T=0$, this difference is zero. Finally, $W^2=\hsig^2+\bar Y_n^2$, so
\[
\|W-\hsig\|_2\le\|\bar Y_n\|_2=\sig/\sqrt n\le \frac{K}{n^{1/2-1/q}}.
\]
The four bounds combine as
\[
\|\hsig-\sig\|_2
\le\|\hsig-W\|_2+\|W-W_T\|_2
   +\|W_T-v_T\|_2+|v_T-\sig|
\le4K n^{-1/2+1/q},
\]
which proves \eqref{eq:sderror}.

For the pointwise assertion, fix $P$ with positive variance. If $2<q<4$, take $p=q/2\in(1,2)$. Then $\E|Y_i^2-\sig^2|^p<\infty$. The Marcinkiewicz--Zygmund strong law \citep[Theorem~2.5.12]{Durrett2019} gives $n^{-1/p}\sum_i(Y_i^2-\sig^2)\to0$ almost surely, and in particular
\[
\frac1n\sum_iY_i^2-\sig^2=o_P\left(n^{-1+2/q}\right).
\]
Also $\bar Y_n^2=O_P(n^{-1})$. The law of large numbers gives $\hsig\to\sig$, so the denominator in $\hsig-\sig=(\hsig^2-\sig^2)/(\hsig+\sig)$ converges to the positive number $2\sig$. Since $n^{-1+2/q}=o(n^{-1/2+1/q})$, division proves the asserted rate. If $q\ge4$, then $\operatorname{Var}(Y_i^2)<\infty$, and Chebyshev gives $n^{-1}\sum_iY_i^2-\sig^2=O_P(n^{-1/2})$. The same division yields $\hsig-\sig=O_P(n^{-1/2})=o_P(n^{-1/2+1/q})$. At a point mass the difference is identically zero.
\end{proof}
\paragraph{On the Optimality of Lemma~\ref{lem:sd}.} The uniform rate in the lemma is optimal in order for every fixed
$2<q<\infty$. To see this, consider
\[
P_n=\left(1-\frac1n\right)\delta_0
+\frac{1}{2n}
 \left(\delta_{K n^{1/q}}+\delta_{-K n^{1/q}}\right).
\]
This distribution has mean zero,
$\mathbb E_{P_n}|X|^q=K^q$, and
$\sigma_{P_n}=K n^{-1/2+1/q}$, so $P_n\in\mathcal P_{q,K}$.
With probability $(1-1/n)^n$, all observations are zero and
$\widehat{\sigma}_n=0$. Consequently,
\[
\sup_{P\in\mathcal P_{q,K}}
\mathbb E_P\left(\widehat{\sigma}_n-\sigma_P\right)^2
\ge
K^2 n^{-1+2/q}\left(1-\frac1n\right)^n.
\]
Since $(1-1/n)^n\to e^{-1}$, this lower bound and the upper bound
in the lemma establish the uniform $L_2$ rate
$K n^{-1/2+1/q}$.

For each fixed $P$ with $\sigma_P>0$ and $q\ge4$, however, the
finite fourth moment gives
$\widehat{\sigma}_n^2-\sigma_P^2=O_P(n^{-1/2})$.
The identity
\[
\widehat{\sigma}_n-\sigma_P
=
\frac{\widehat{\sigma}_n^2-\sigma_P^2}
     {\widehat{\sigma}_n+\sigma_P},
\]
then yields $\widehat{\sigma}_n-\sigma_P=O_P(n^{-1/2})$.
At a point mass, the estimation error is identically zero.
Thus the pointwise conclusion can be sharpened when $q\ge4$.

The pointwise argument does not provide a uniform root-$n$ rate,
because the denominator has no positive lower bound over
$\mathcal P_{q,K}$. For clarity, put $\mu_{4,P}=\E_P(X-\mu_P)^4$. Direct expansion of
the sample variance gives
\[
\begin{aligned}
\operatorname{Var}_P(\widehat\sigma_n^2)
&=\frac{(n-1)^2}{n^3}\mu_{4,P}
 -\frac{(n-1)(n-3)}{n^3}\sig^4,\\
\E_P(\widehat\sigma_n^2-\sig^2)^2
&=\operatorname{Var}_P(\widehat\sigma_n^2)+\frac{\sig^4}{n^2}
\le\frac{2K^4}{n}\qquad(q\ge4).
\end{aligned}
\]
Here the variance formula is zero for $n=1$, and for $n\ge2$ it
follows by expanding $n^{-1}\sum_iY_i^2-\bar Y_n^2$ and using
independence and $\E Y_i=0$. Thus the variance itself has a uniform
root-$n$ mean-square bound, but taking its square root is unstable
near zero. In the sequence above, rare nonzero observations carry
the entire variance, but a sample misses all of them with
probability tending to $e^{-1}$. On that event,
\[
\sqrt n\left|\widehat{\sigma}_n-\sigma_{P_n}\right|
=K n^{1/q}\longrightarrow\infty.
\]
Hence the root-$n$ scaled errors are not uniformly tight, even
when $q\ge4$ is finite. The slower uniform rate reflects this
behavior along distributions approaching a point mass.

\subsection{Proof of Proposition~\ref{prop:randomlimit}}\label{app:randomlimit}
\begin{proof}
Both the empirical variance and the true variance can be written in terms of the nonzero count. We first check the moment constraint, and then use the Poisson limit for that count.

First, with $p=\lambda/n\in[0,1]$, direct calculation gives
\[
\begin{aligned}
\frac{\E_{P_{n,\lambda}}|X-\mu_{n,\lambda}|^q}{K^q}
&=a^q n\left\{p\left(1-p\right)^q+\left(1-p\right)p^q\right\}\\
&=a^q\lambda\left(1-p\right)\left\{\left(1-p\right)^{q-1}+p^{q-1}\right\}
\le a^q\lambda.
\end{aligned}
\]
The last inequality uses $q>2$ and $(1-p)^{q-1}+p^{q-1}\le1$. Thus $a^q\lambda\le1$ ensures membership in $\PP$ for every $0\le\lambda\le n$.

Writing $N_n$ for the nonzero count,
\[
\frac{n^{1/2-1/q}\hsig}{K}=a\sqrt{N_n\left(1-N_n/n\right)},
\qquad
\frac{n^{1/2-1/q}\sigma_{n,\lambda}}{K}=a\sqrt{\lambda\left(1-\lambda/n\right)}.
\]
The count has law $\Bin(n,\lambda/n)$, so $N_n\overset{d}{\to} N_\lambda$ by \citet{LeCam1960}. Tightness also gives $N_n/n\to0$ in probability. The continuous mapping theorem and Slutsky's lemma \citep[Chapter~2]{vdV1998} imply
\[
\sqrt{N_n\left(1-N_n/n\right)}\overset{d}{\to}\sqrt{N_\lambda},
\qquad \sqrt{\lambda\left(1-\lambda/n\right)}\longrightarrow\sqrt\lambda.
\]
Substitution in~\eqref{eq:stochdecomp} proves the limit. A Poisson variable with positive mean has positive probability at every nonnegative integer, so the transformed limit is nonconstant and has unbounded upper support.
\end{proof}

\subsection{Proof of Proposition~\ref{prop:RM}}\label{app:RM}
\begin{proof}
We expand the two candidate radii separately and then determine which is smaller. All statements in this proof concern the specific tuning in \citet[Appendix~E.2, equations~(E.3)--(E.8)]{RM2026}. The moment exponent used by that recipe is $\nu=\min(q,3)$.

Write $k=\lfloor\sqrt n\rfloor$, $N=n-k$, and $\ell=\log(n+e)$. Let $\bar X_k$ be the pilot mean and $\bar X_N^{\mathrm{sc}}=N^{-1}\sum_{i=k+1}^nX_i$ the scoring mean. The two empirical quantities are
\[
\widehat v=\frac1k\sum_{i=1}^k\left(X_i-\bar X_k\right)^2,
\qquad Q=\sum_{i=k+1}^n\left(X_i-\bar X_N^{\mathrm{sc}}\right)^2.
\]
The reported interval is centered at $\bar X_N^{\mathrm{sc}}$ and has radius equal to the minimum of a Gaussian-continuation radius and a practical exponential radius. We retain the source's notation for these calculations.

At a fixed positive-variance law, the finite $q$th moment and the Marcinkiewicz--Zygmund law imply, for some $c>0$,
\[
\widehat v-\sig^2=O\left(n^{-c}\right),\qquad Q/N-\sig^2=O\left(n^{-c}\right)
\qquad\text{almost surely}.
\]
Indeed, fix $1<p<\min(q/2,2)$ and put $Y_i=X_i-\mu_P$.
The Marcinkiewicz--Zygmund law \citep[Theorem~2.5.12]{Durrett2019} gives
\[
\sum_{i=1}^j(Y_i^2-\sig^2)=o(j^{1/p}),\qquad
\sum_{i=1}^jY_i=o(j^{1/p})\quad\text{almost surely}.
\]
With $c=(p-1)/(2p)>0$, $k\asymp\sqrt n$ and $N\asymp n$ imply
\[
\begin{aligned}
\widehat v-\sig^2
&=\frac1k\sum_{i=1}^k(Y_i^2-\sig^2)-\bar Y_k^2
=o(n^{-c}),\\
Q/N-\sig^2
&=\frac1N\left\{\sum_{i=1}^n(Y_i^2-\sig^2)
               -\sum_{i=1}^k(Y_i^2-\sig^2)\right\}
 -(\bar X_N^{\mathrm{sc}}-\mu_P)^2
=o(n^{-2c}).
\end{aligned}
\]
All limits in these displays are almost sure. For the Gaussian branch, its allocated error is $\alpha_H=\alpha-\delta_n$, where $\delta_n=10\alpha/(10+\ell)$. Put $\beta_H=\alpha_H/(4\ell)$, $a=(\alpha_H-\beta_H)/2$, and $\eta=1/(8\ell)$. In the source's notation,
\[
R_H^2=\frac{K^2}{N\beta_H},\qquad
\tau=\left(\frac{3K^\nu N}{a\eta}\right)^{2/\nu},\qquad
A_H=N\left(\widehat v+K^2/\ell\right)+NR_H^2+2\tau.
\]
Thus the heat budget in (E.3), after substituting the moment bound, has
\begin{equation}\label{eq:RMbudget}
A_H=N\left(\widehat v+K^2/\ell\right)+O\left(K^2\ell\right)
+O\{K^2\left(N\ell\right)^{2/\nu}\}.
\end{equation}
Since $\nu>2$,
\[
\frac{\ell}{N/\ell}=\frac{\ell^2}{N}\to0,
\qquad
\frac{(N\ell)^{2/\nu}}{N/\ell}
=N^{2/\nu-1}\ell^{1+2/\nu}\to0,
\qquad \ell n^{-c}\to0.
\]
Therefore
\[
A_H-Q\sim NK^2/\ell,\qquad A_H/N=\sig^2+K^2/\ell+o\left(1/\ell\right)
\quad\text{almost surely}.
\]
The budget condition $Q/N\le\widehat v+K^2/\ell$ eventually holds because $Q/N-\widehat v$ decays at a polynomial rate. The noncoarse Gaussian radius is
\[
\frac{\sqrt{A_H}\,z_{a(1-2\eta)}+z_\eta\sqrt{A_H-Q}}{N},
\]
where the source's lower-CDF quantiles have been converted to our upper-tail notation. Its first quantile is $z_{\alpha/2}+O(1/\ell)$, by differentiability of $\Phi^{-1}$ near $1-\alpha/2$, and its second is
\[
z_{1/\left(8\ell\right)}\sim\sqrt{2\log\ell}.
\]
The latter equivalence follows, for example, from the normal tail bounds $x\phi(x)/(1+x^2)\le1-\Phi(x)\le\phi(x)/x$ for $x>0$: taking logarithms gives $z_u^2\sim2\log(1/u)$ as $u\downarrow0$. The first numerator term divided by $N$ is $z_{\alpha/2}\sig/\sqrt n+O(1/(\sqrt n\ell))$; the second is asymptotic to $K\sqrt{2\log\ell/(n\ell)}$. The coarse radius is of order $K\sqrt{\ell/n}$ and does not truncate this sum.

For the practical branch, put $\beta=\delta_n/4$, $L=\log\{2/(\delta_n-\beta)\}$, $R=K/\sqrt{N\beta}$, and $\kappa=3^{(1-\nu)/2}K^\nu$. Then $L\sim\log\ell$, and (E.6)--(E.7) use
\[
\begin{aligned}
\lambda&=\min\left\{K^{-1},\sqrt{\frac{2L}{N(\widehat v+K^2/k)}},
\left(\frac{L}{\kappa N}\right)^{1/\nu}\right\},\\
B&=\frac{L}{N\lambda}+\frac{\lambda Q}{2N}+\kappa\lambda^{\nu-1},
\qquad
\frac{2B}{1+\sqrt{1-2\lambda B}}
\end{aligned}
\]
as the bet, basic radius quantity, and smaller quadratic root. The other radius candidates are $R$ and $B+\lambda R^2/2$. At positive variance, the ratio of the square-root cap to the power
cap is $O((L/N)^{1/2-1/\nu})\to0$, and its ratio to $K^{-1}$
also tends to zero. Hence
\[
\lambda\sim\sqrt{\frac{2L}{N\sig^2}},\quad
\frac{L}{N\lambda}\sim\frac{\lambda Q}{2N}
\sim\sig\sqrt{\frac L{2N}},\quad
\frac{\kappa\lambda^{\nu-1}}{\sqrt{L/N}}
=O((L/N)^{(\nu-2)/2})\to0.
\]
Thus $B\sim\sig\sqrt{2L/N}$. Furthermore,
\[
\begin{gathered}
\lambda R=O(\sqrt{L\ell}/N)\to0,\qquad
\lambda B=O(L/N)\to0,\\
\frac RB\asymp\sqrt{\ell/L}\to\infty,\qquad
\frac{2B}{1+\sqrt{1-2\lambda B}}=B(1+o(1)).
\end{gathered}
\]
Every practical radius candidate is at least $B$ eventually and
the quadratic-root candidate is $B(1+o(1))$; their minimum is
therefore $B(1+o(1))$. Its ratio to the Gaussian-continuation radius
is asymptotic to $\sqrt{2L}/z_{\alpha/2}\to\infty$. Doubling the selected radius proves \eqref{eq:RMregular}.

At a point mass, $\widehat v=Q=0$. Equation \eqref{eq:RMbudget} then gives $A_H\sim NK^2/\ell$, so the heat radius is asymptotic to $K\sqrt{2\log\ell/(n\ell)}$. In the practical branch, $\kappa=3^{(1-\nu)/2}K^\nu$ and the selected bet is eventually the power cap
\[
\lambda=\left(\frac L{\kappa N}\right)^{1/\nu}.
\]
Indeed, its ratio to the variance-based cap is
\[
O\left(n^{1/4-1/\nu}L^{1/\nu-1/2}\right)\to0
\qquad(2<\nu\le3),
\]
and its ratio to $K^{-1}$ tends to zero as well. With $Q=0$, its quantity $B$ satisfies
\[
B=\frac L{N\lambda}+\kappa\lambda^{\nu-1}
=2\kappa^{1/\nu}\left(L/N\right)^{1-1/\nu}.
\]
Moreover, $\lambda R$ is of order $n^{-1/2-1/\nu}(\log n)^{1/2}(\log\log n)^{1/\nu}$ and tends to zero; $\lambda B=2L/N\to0$; and $B=o(R)$, where $R$ is the coarse practical radius. The smaller quadratic root is asymptotic to $B$, and all remaining practical candidates are at least $B$ eventually. Thus the practical radius is asymptotic to $B$. Its ratio to the heat radius has order
\[
n^{-1/2+1/\nu}\ell^{1/2}(\log\ell)^{1/2-1/\nu}\longrightarrow0.
\]
Doubling this radius proves \eqref{eq:RMatom}. Division by $K n^{-1+1/q}$ gives \eqref{eq:RMratio}.
\end{proof}

\section{Proofs for the bounded endpoint and convolution results}\label{app:endpointproofs}

\subsection{Proof of Theorem~\ref{thm:boundedwald}}\label{app:boundedwald}
\begin{proof}
For coverage, we use the Studentized normal approximation when $\sigma\sqrt n/K$ is large, and Chebyshev's inequality otherwise. The remaining conclusions follow from the empirical second moment and its ordinary central limit theorem.

Write $Y_i=X_i-\mu_P$, $\sigma=\sig$, $z=z_{\alpha/2}$, and
$V_n=n^{-1}\sum_iY_i^2$. The case $\sigma=0$ is immediate, so suppose
$\sigma>0$ and put $t=K/(\sigma\sqrt n)$.
The Studentized Berry--Esseen theorem of \citet{BG1996} bounds the error in normal approximation by a universal constant times the standardized third absolute moment divided by $\sqrt n$. Their usual sample standard deviation uses divisor $n-1$. Replacing it by our divisor $n$ multiplies the statistic by $\sqrt{n/(n-1)}$; the resulting change in the normal distribution function is $O(n^{-1})$ and can be absorbed in the bound. Thus there is
a constant $A_{\mathrm{ST}}\ge1$ such that
\begin{equation}\label{eq:endpointstudent}
\sup_{u\in\R}
\left|\Prb_P\left(\frac{\sqrt n\,\bar Y_n}{\hsig}\le u\right)
-\Phi\left(u\right)\right|
\le
\frac{A_{\mathrm{ST}}\E_P|Y_1|^3}{\sigma^3\sqrt n}
\le A_{\mathrm{ST}}t.
\end{equation}
Here the ratio has its extended-real value when $\hsig=0$ and
$\bar Y_n\ne0$, and is set to zero when both vanish. Enlarging the
constant covers the finitely many smallest sample sizes as well.
Since $\hsig^2=V_n-\bar Y_n^2\le V_n$ and
$\operatorname{Var}_P(V_n)\le K^2\sigma^2/n$,
\[
\Prb_P\left(\hsig>2\sigma\right)
\le \Prb_P\left(V_n-\sigma^2>3\sigma^2\right)
\le\frac{t^2}{9}.
\]
On $\{0<\hsig\le2\sigma\}$, divide the noncoverage inequality by $\hsig/\sqrt n$. Its threshold is $z+bK/(\hsig\sqrt n)\ge z+bt/2$. When $\hsig=0$, noncoverage requires $\bar Y_n\ne0$, and the extended-real absolute statistic also exceeds this threshold.
Consequently,
\begin{equation}\label{eq:endpointcoveragebound}
\Prb_P\left(
|\bar Y_n|>\frac{z\hsig}{\sqrt n}+\frac{bK}{n}\right)
\le 2\left\{1-\Phi\left(z+\frac{bt}{2}\right)\right\}
+2A_{\mathrm{ST}}t+\frac{t^2}{9}.
\end{equation}
Let $\varphi$ denote the standard normal density and choose
\begin{equation}\label{eq:endpointconstant}
h=\varphi\left(z+1\right),\qquad
b=\frac{2A_{\mathrm{ST}}+1}{h},\qquad
t_0=\min\left\{1,\frac2b\right\},\qquad
C_{\infty,\alpha}=\max\left\{b,\frac1{\sqrt\alpha\,t_0}\right\}.
\end{equation}
For $t\le t_0$, $bt/2\le1$ and
\[
\alpha-2\{1-\Phi(z+bt/2)\}
=2\int_z^{z+bt/2}\varphi(u)\,du
\ge bt\varphi(z+1)=(2A_{\mathrm{ST}}+1)t.
\]
The right side of \eqref{eq:endpointcoveragebound} is therefore
at most $\alpha-t+t^2/9\le\alpha$. When $t>t_0$, Chebyshev's inequality gives
\[
\Prb_P\left(|\bar Y_n|>\frac{C_{\infty,\alpha}K}{n}\right)
\le\frac1{C_{\infty,\alpha}^2t^2}\le\alpha.
\]
Increasing $b$ to $C_{\infty,\alpha}$ cannot decrease coverage.
This proves finite-sample honesty.

Jensen's inequality and $\E_P\hsig^2=(1-1/n)\sigma^2$ imply
$\E_P\hsig\le\sigma$, proving \eqref{eq:boundedmean}.
For the second-moment bound, the identities above give
\[
\E_P\left(\sqrt{V_n}-\sigma\right)^2
\le\frac{\E_P\left(V_n-\sigma^2\right)^2}{\sigma^2}
\le\frac{K^2}{n},
\qquad
0\le\sqrt{V_n}-\hsig\le|\bar Y_n|.
\]
The $L_2$ triangle inequality gives
\[
\|\hsig-\sigma\|_2
\le\|\sqrt{V_n}-\sigma\|_2+\|\bar Y_n\|_2
\le\frac{K+\sigma}{\sqrt n}\le\frac{2K}{\sqrt n},
\]
which proves \eqref{eq:boundedsdmoment}, including the trivial
case $\sigma=0$. Adding and subtracting $2z\sigma/\sqrt n$ gives
\[
W_n^\infty=\frac{2z\sigma}{\sqrt n}
 +\frac{2K}{n}\left(C_{\infty,\alpha}
                +z\frac{\sqrt n(\hsig-\sigma)}K\right),
\]
which is \eqref{eq:boundeddecomp}.

Finally, fix a law with $\sigma>0$. Boundedness implies $\operatorname{Var}(Y_i^2)=v_P^2<\infty$, so the ordinary central limit theorem applies to $n^{-1/2}\sum_i(Y_i^2-\sigma^2)$. Also $\sqrt n\,\bar Y_n^2=o_P(1)$, and the law of large numbers gives $\hsig+\sigma\to2\sigma$ in probability. Using $\hsig-\sigma=(\hsig^2-\sigma^2)/(\hsig+\sigma)$ therefore yields
\[
\sqrt n\left(\hsig-\sigma\right)
=\frac1{2\sigma\sqrt n}\sum_{i=1}^n
\left(Y_i^2-\sigma^2\right)+o_P\left(1\right)
\ \overset{d}{\to}\
N\left(0,\frac{v_P^2}{4\sigma^2}\right).
\]
This is the delta method for the square-root function at $\sigma^2>0$; see \citet[Theorem~3.1]{vdV1998}. Substitution in the width formula proves~\eqref{eq:boundedwidthlimit}.
The normal law is interpreted as a point mass when $v_P=0$.
\end{proof}

\subsection{The bounded point-mass bounds}
\begin{proof}[Proof of Proposition~\ref{prop:boundedatom}]
We determine which alternative means are compatible with the constant sample. Honesty then forces the interval to contain those means, either certainly or with a specified probability over its auxiliary randomization.

Consider $Q=p\delta_x+(1-p)\delta_{x+a}$ with $0<p<1$. Its mean is $x+(1-p)a$, so its two centered support points have absolute values $(1-p)|a|$ and $p|a|$. Thus $Q\in\mathcal P_{\infty,K}$ precisely when $\max(p,1-p)|a|\le K$. For fixed $p$, the possible mean differences
therefore fill the interval
\[
\left[-K\min\left\{1,\frac{1-p}{p}\right\},
K\min\left\{1,\frac{1-p}{p}\right\}\right].
\]
Write $d(p)=K\min\{1,(1-p)/p\}$ and $I_x=\CI(x,\ldots,x)$.
For $0<|u|\le d(p)$, the corresponding two-point alternative $Q_u$
has mean $x+u$ and assigns probability $p^n$ to the constant sample.
Consequently, for a nonrandomized interval,
\[
\alpha\ge\Prb_{Q_u}(x+u\notin\CI)
\ge p^n\ind\{x+u\notin I_x\}.
\]
If $p^n>\alpha$, this forces $x+u\in I_x$. Honesty at $\delta_x$
also gives $x\in I_x$. Therefore
\[
\operatorname{Width}(I_x)\ge2d(p),\qquad p>\alpha^{1/n}.
\]
Letting $p\downarrow\alpha^{1/n}$ proves \eqref{eq:boundedatom}.
Only the limiting length is used; inclusion of a limiting endpoint
is not needed.

For a randomized interval, fix $p=\gamma^{1/n}$ with $\gamma>\alpha$.
For each compatible mean $x+u$, honesty gives
\[
\Prb\left(x+u\in\widehat{\mathrm{CI}}_{n,\alpha}
\left(x,\ldots,x;U\right)\right)\ge1-\frac{\alpha}{\gamma},
\]
where the probability is over the auxiliary random variable $U$.
The value $u=0$ follows from honesty at $\delta_x$ and does not affect
the integral. Tonelli's theorem \citep[Section~1.7]{Durrett2019} gives
\[
\begin{aligned}
\E_{\delta_x}\Width
&\ge\E_U\int_{-d(p)}^{d(p)}
  \ind\{x+u\in\CI(x,\ldots,x;U)\}\,du\\
&=\int_{-d(p)}^{d(p)}
  \Prb_U(x+u\in\CI(x,\ldots,x;U))\,du\\
&\ge2d(p)(1-\alpha/\gamma).
\end{aligned}
\]
Since $p=\gamma^{1/n}$, this is \eqref{eq:boundedrandomatom}.

For the known range $[0,R]$, use instead
$p\delta_x+(1-p)\delta_0$ and $p\delta_x+(1-p)\delta_R$.
Their means differ by $(1-p)R$. Letting $p\downarrow\alpha^{1/n}$
gives~\eqref{eq:knownrangeatom}. The asserted limiting constants follow from $n(\gamma^{-1/n}-1)\to\log(1/\gamma)$ and $n(1-\alpha^{1/n})\to\log(1/\alpha)$, obtained by expanding the exponential function at zero.
\end{proof}

\subsection{Proof of Theorem~\ref{thm:boundednonconcentration}}\label{app:boundednonconcentration}
\begin{proof}
The argument has two steps. First, contiguity transfers an assumed deterministic width bound between fixed Poisson intensities. Second, several nearby intensities have means too far apart for such a short interval to cover them all with the required probabilities.

It suffices to use the submodel
$P_{n,\lambda}=(1-\lambda/n)\delta_0+(\lambda/n)\delta_K$,
for each fixed $\lambda>0$ and all sufficiently large $n$.
Its mean and standard deviation satisfy
\[
\mu_{n,\lambda}=\frac{K\lambda}{n},
\qquad
\frac{\sqrt n\,\sigma_{n,\lambda}}K
=\sqrt{\lambda\left(1-\frac{\lambda}{n}\right)}.
\]
For any positive $\lambda,\lambda'$, the likelihood ratio is exactly
\eqref{eq:LR}, with $\lambda_0=\lambda'$. The proof in
Appendix~\ref{app:impossible} therefore gives, for every event $E_n$
and every fixed integer $M\ge0$,
\[
\Prb_{P_{n,\lambda}}(E_n)
\le C_M\Prb_{P_{n,\lambda'}}(E_n)+\frac{\lambda}{M+1}
\qquad(n\text{ sufficiently large}),
\]
where $C_M<\infty$ does not depend on $n$. Taking first
$n\to\infty$ and then $M\to\infty$, and interchanging
$\lambda,\lambda'$, proves mutual contiguity. The likelihood ratio
does not change when independent auxiliary randomness is included.

Suppose \eqref{eq:boundednonconcentration} held. Choose $\lambda_0>0$
so small that $A\sqrt{\lambda_0}\le1$. Under $P_{n,\lambda_0}^n$,
\[
\Prb\left(\frac{nW_n}{K}>B+1\right)\longrightarrow0.
\]
Contiguity implies the same assertion under every fixed
$P_{n,\lambda_*}^n$, however large $\lambda_*>0$ is.

Choose $\varepsilon=(1-\alpha)/2$ and an integer $m$ with
$m(1-\alpha-\varepsilon)>1$. Choose $h>0$ with $mh<\varepsilon$,
and then choose $\lambda_*$ so large that $h\sqrt{\lambda_*}>B+1$.
Put $\lambda_j=\lambda_*+jh\sqrt{\lambda_*}$ for $1\le j\le m$.
The Bernoulli relative-entropy inequality
\[
\KL\{\operatorname{Bernoulli}(p)\|
\operatorname{Bernoulli}(r)\}
\le\frac{(p-r)^2}{r(1-r)},\qquad 0<r<1,
\]
follows by applying $\log x\le x-1$ separately to the two logarithms in its definition and simplifying. Relative entropies add for independent observations. Substitute $p=\lambda_j/n$ and $r=\lambda_*/n$, and then apply Pinsker's inequality. For all sufficiently large $n$, this gives
\begin{align*}
D_{\mathrm{KL}}\left(P_{n,\lambda_j}^n\,\middle\|\,P_{n,\lambda_*}^n\right)
&\le
\frac{\left(\lambda_j-\lambda_*\right)^2}
{\lambda_*\left(1-\lambda_*/n\right)},\\
\TV\left(P_{n,\lambda_j}^n,P_{n,\lambda_*}^n\right)
&\le jh<\varepsilon.
\end{align*}
Independent auxiliary randomness leaves these distances unchanged.
Uniform asymptotic honesty therefore implies
\[
\sum_{j=1}^m
\Prb_{P_{n,\lambda_*}}\left(\mu_{n,\lambda_j}\in\CI\right)
\ge m\left(1-\alpha-\varepsilon\right)-o\left(1\right)>1
\]
eventually. But the means are separated by
$Kh\sqrt{\lambda_*}/n>K(B+1)/n$. On
$\{nW_n/K\le B+1\}$ an interval contains at most one of them.
More explicitly,
\[
\sum_{j=1}^m\ind\{\mu_{n,\lambda_j}\in\CI\}
\le1+(m-1)\ind\{nW_n/K>B+1\}.
\]
Taking expectation under $P_{n,\lambda_*}$ yields
\[
\limsup_n\sum_{j=1}^m
\Prb_{P_{n,\lambda_*}}(\mu_{n,\lambda_j}\in\CI)\le1,
\]
contradicting the preceding strict lower bound.
\end{proof}

\subsection{Proof of Proposition~\ref{prop:boundedcomparisons}}\label{app:boundedcomparisons}
\begin{proof}
We work with each interval's defining formula. At positive variance, Taylor expansion identifies its leading excess width. At a point mass, the empirical variance vanishes, so we instead evaluate the confidence set for the variance or the tuning quantities directly.

Throughout this proof, $R$ and $\alpha$ are fixed.

\paragraph{Romano--Wolf at positive variance.}
Apply \citet[equation~(4.24)]{RW2000} to $Y_i=X_i/R$.
Since $\sigma_Y=\sig/R$, rescaling the two endpoint errors gives
\[
W_n^{\mathrm{RW}}
=\frac{2z_{\alpha/2}\sig}{\sqrt n}
+O_P\!\left(\frac{R\beta_n}{\sqrt n}
+\frac{R\sqrt{\log(1/\beta_n)}}{n}\right).
\]
The constants may depend on the fixed positive-variance law.
This is \eqref{eq:RWendpointremainder}.
For the explicit interval in their Remark~4.4, the resulting formula is
\[
W_n^{\mathrm{RW},3}
=\frac{2z_{\alpha/2-\beta_n}}{\sqrt n}
\left(\hsig+\frac{3R^2c_n\left(1-\beta_n\right)}{\sqrt n\,\hsig}\right)
\left(1+\widehat\delta_{n,U}\right).
\]
At a fixed positive-variance law,
$\widehat\delta_{n,U}=O_P(n^{-1/2})$,
$\hsig-\sig=O_P(n^{-1/2})$, and
$z_{\alpha/2-\beta_n}-z_{\alpha/2}=O(\beta_n)$. For the first statement, the normal-CDF increment required in \citet[equation~(4.11) and Remark~4.4]{RW2000}, after rescaling, is
\[
\frac{C_{\mathrm{BE}}R}{\sqrt n}
\left(\hsig-\frac{3R^2c_n\left(1-\beta_n\right)}{\sqrt n\,\hsig}\right)^{-1}.
\]
Here $C_{\mathrm{BE}}$ is a valid Berry--Esseen constant. The bracket converges to $\sig>0$ and is eventually positive with probability tending to one. The increment is therefore $O_P(n^{-1/2})$; inverting the normal CDF near the fixed quantile gives $\widehat\delta_{n,U}=O_P(n^{-1/2})$. The standard-deviation rate was proved in Appendix~\ref{app:boundedwald}. The last statement follows by differentiating $z_u=\Phi^{-1}(1-u)$, whose derivative is $-1/\phi(z_u)$.
For $\beta_n\asymp n^{-1/2}$, the Kolmogorov--Smirnov critical value
$c_n(1-\beta_n)$ is of order $\sqrt{\log n}$. Hence
\[
W_n^{\mathrm{RW},3}-\frac{2z_{\alpha/2}\sig}{\sqrt n}
=\frac{6z_{\alpha/2}R^2c_n\left(1-\beta_n\right)}{\sig n}
\left(1+o_P\left(1\right)\right).
\]
This is a positive leading excess of order $\sqrt{\log n}/n$.
The reciprocal of $\hsig$ in the definition explains why that
formula itself does not apply on a constant sample.

\paragraph{Romano--Wolf at a point mass.}
At the constant sample $x$, the Kolmogorov--Smirnov band consists of
distributions $F$ on $[0,R]$ with
$\|F-\delta_x\|_\infty\le\epsilon_n$.
Such a distribution places at most $\epsilon_n$ probability below
$x$ and at most $\epsilon_n$ above $x$. Put $S_x^2=x^2+(R-x)^2$.
Then
\[
\operatorname{Var}_F\left(X\right)
\le\E_F\left(X-x\right)^2\le\epsilon_n S_x^2.
\]
For $\epsilon_n<1/2$, the distribution
$F_n^*=(1-2\epsilon_n)\delta_x+\epsilon_n\delta_0+
\epsilon_n\delta_R$ belongs to the band and has variance
\[
\operatorname{Var}_{F_n^*}\left(X\right)
=\epsilon_n S_x^2-\epsilon_n^2\left(R-2x\right)^2
\sim\epsilon_n S_x^2.
\]
Let $a_n$ be the one-sided error level in the ideal recipe;
$a_n\to\alpha/2$. Write $q_F^+$ and $q_F^-$ for the lower
$(1-a_n)$- and $a_n$-quantiles of $\sqrt n(\bar X-\mu_F)$.
For any fixed $\eta>0$, Berry--Esseen and inversion of the normal
CDF imply
\[
\begin{aligned}
\sup_{\substack{F\text{ in the band}\\
 \sigma_F\ge\eta S_x\sqrt{\epsilon_n}}}
\sup_y\left|\Prb_F\left(\frac{\sqrt n(\bar X-\mu_F)}{\sigma_F}
 \le y\right)-\Phi(y)\right|
&\le\frac{CR}{\eta S_x\sqrt{n\epsilon_n}}\longrightarrow0,\\
q_F^+&=z_{a_n}\sigma_F+O_\alpha(R/\sqrt n),\\
q_F^-&=-z_{a_n}\sigma_F+O_\alpha(R/\sqrt n).
\end{aligned}
\]
These errors are uniform on the displayed portion of the band.
On its complement, Chebyshev's inequality gives
\[
\max\{|q_F^-|,|q_F^+|\}
\le\frac{\sigma_F}{\sqrt{a_n}}
\le C_\alpha\eta S_x\sqrt{\epsilon_n}.
\]
Choose $\eta$ so that $C_\alpha\eta<z_{\alpha/2}/2$.
Since every band member satisfies $\sigma_F\le S_x\sqrt{\epsilon_n}$
and $F_n^*$ attains this bound asymptotically, the two estimates yield
\[
\frac{\sup_F q_F^+}{S_x\sqrt{\epsilon_n}}\longrightarrow z_{\alpha/2},
\qquad
\frac{\inf_F q_F^-}{S_x\sqrt{\epsilon_n}}\longrightarrow-z_{\alpha/2}.
\]
The ideal width is $(\sup_Fq_F^+-\inf_Fq_F^-)/\sqrt n$,
which proves \eqref{eq:RWendpointatom}.
Here is a justification of the critical-value order for the tuning $\beta_n\asymp n^{-1/2}$ used here. The Dvoretzky--Kiefer--Wolfowitz inequality with the sharp constant of \citet{Massart1990} gives
\[
\Prb\left(\sqrt n\,\|F_n-F\|_\infty>x\right)\le2e^{-2x^2},
\]
and hence $c_n(1-\beta_n)=O(\sqrt{\log n})$. For the reverse bound, take $F$ uniform on $[0,1]$ and evaluate $F_n-F$ at $1/2$. The variable $nF_n(1/2)$ is $\Bin(n,1/2)$. At $x=\sqrt{\log n}/4$, its standardized threshold is $2x=\sqrt{\log n}/2$. The normal tail there has order $n^{-1/8}/\sqrt{\log n}$, whereas both the Berry--Esseen error and $\beta_n$ are of order $n^{-1/2}$. Thus this one binomial deviation already has probability larger than $\beta_n$ for large $n$. This proves $c_n(1-\beta_n)\asymp\sqrt{\log n}$ and $\epsilon_n\asymp\sqrt{\log n/n}$.

\paragraph{Austern--Mackey with known variance.}
Write $q_n(R,\delta,s)$ for their default two-sided quantile bound
for $\sqrt n(\bar X-\mu)$ when the standard deviation is $s$.
The Gaussian term and the additive error in their zero-bias
inequality give
\begin{equation}\label{eq:AMquantilelocal}
q_n\left(R,\delta,s\right)
=z_{\delta/2}s+O_\delta\left(\frac R{\sqrt n}\right)
\quad\text{when }0<s\le R/2\text{ and }\frac{R}{s\sqrt n}\longrightarrow0.
\end{equation}
For the default bound, the quantile sandwich proved in
Appendix~\ref{app:truncation} applies with $e_n=R/(s\sqrt n)$:
\[
s z_{\delta/2+e_n}\le q_n(R,\delta,s)
\le s z_{\delta/2-e_n},
\qquad 2e_n<\min\{\delta,1-\delta\}.
\]
Thus $|q_n(R,\delta,s)-z_{\delta/2}s|\le C_\delta R/\sqrt n$.
For inversion of the zero-bias bound alone, its error at a fixed
standardized quantile is also $O(e_n)$, giving the same upper bound;
the two-point alternative gives the same lower bound. Constants
can be chosen uniformly when $\delta$ stays in a compact subset
of $(0,1)$. For fixed $s=\sig>0$, multiplication by $2/\sqrt n$ gives
\[
\left|W_n^{\mathrm{AM,known}}
-\frac{2z_{\alpha/2}\sig}{\sqrt n}\right|
\le\frac{C_\alpha R}{n},
\]
for all sufficiently large $n$, proving \eqref{eq:AMknownendpoint}.

\paragraph{The empirical variance upper bound at positive variance.}
For the variance bounds of \citet{MTR2026variance}, with the tuning used by \citet{AM2026}, set $\ell_n=\log(2/a_n)$ and write the predictable estimates as
\begin{align*}
m_i&=\frac{R}{2i}+\frac1i\sum_{j<i}X_j,&
s_i^2&=\frac{R^2}{4i}+\frac1i\sum_{j<i}\left(X_j-m_j\right)^2,\\
d_i^2&=\frac{R^4}{8i}+\frac1i\sum_{j<i}
\left(\left(X_j-m_j\right)^2-s_j^2\right)^2,&
\lambda_i&=\min\left\{\sqrt{\frac{2R^4\ell_n}{nd_i^2}},\frac12\right\}.
\end{align*}
Put $D_i=(X_i-m_i)^2-s_i^2$ and
$\psi(u)=-\log(1-u)-u$. Their upper bound is
\begin{equation}\label{eq:AMupproof}
\widehat\sigma_{\mathrm{up},a_n}^{\,2}
=\frac{R^2\ell_n+\sum_i\lambda_i\left(X_i-m_i\right)^2
+R^{-2}\sum_i\psi\left(\lambda_i\right)D_i^2}
{\sum_i\lambda_i}.
\end{equation}
Suppose $v_P>0$. The strong law first gives $m_i\to\mu_P$. Since all observations and predictors are in $[0,R]$,
\[
\left|\left(X_i-m_i\right)^2-\left(X_i-\mu_P\right)^2\right|
\le2R|m_i-\mu_P|.
\]
The Cesaro averages of the right side tend to zero. Applying the strong law to $(X_i-\mu_P)^2$ therefore gives $s_i^2\to\sig^2$. The same argument for the bounded squared differences defining $d_i^2$ gives $d_i^2\to\E[((X-\mu_P)^2-\sig^2)^2]=v_P^2$ almost surely. The strong law is stated, for example, in \citet[Theorem~2.5.10]{Durrett2019}.
All $d_i^2$ are strictly positive, so their infimum is positive
almost surely. Since $\ell_n/n\to0$, no weight is capped for
all sufficiently large $n$, on each such sample path.
Cesaro convergence and $\psi(u)\sim u^2/2$ consequently give
\begin{equation}\label{eq:AMweightsproof}
\sum_{i=1}^n\lambda_i
\sim\frac{R^2\sqrt{2n\ell_n}}{v_P},
\qquad
\frac1{R^2}\sum_{i=1}^n\psi\left(\lambda_i\right)D_i^2
\sim R^2\ell_n
\quad\text{almost surely}.
\end{equation}
Indeed, with $d_i=\sqrt{d_i^2}$, the uncapped formula gives
\[
\begin{aligned}
\frac{\sum_i\lambda_i}{R^2\sqrt{2n\ell_n}}
&=\frac1n\sum_{i=1}^n\frac1{d_i}\longrightarrow\frac1{v_P},\\
\frac{R^{-2}\sum_i\psi(\lambda_i)D_i^2}{R^2\ell_n}
&=(1+o(1))\frac1n\sum_{i=1}^n\frac{D_i^2}{d_i^2}
\longrightarrow1.
\end{aligned}
\]
The second limit follows from $n^{-1}\sum_iD_i^2\to v_P^2$,
$d_i^2\to v_P^2>0$, and boundedness of $D_i$. The Taylor remainder
is uniform because $\max_{i\le n}\lambda_i\to0$ almost surely.

We also need a rate for the weighted empirical term. Put
$\mathcal F_i=\sigma(X_1,\ldots,X_i)$ and
\[
\xi_i=(X_i-m_i)^2-\sig^2-(m_i-\mu_P)^2.
\]
Then $\E(\xi_i\mid\mathcal F_{i-1})=0$, $|\xi_i|\le R^2$, and
\[
\E(m_i-\mu_P)^2
=\frac{(i-1)\sig^2+(R/2-\mu_P)^2}{i^2},
\qquad
\sum_{i\le n}(m_i-\mu_P)^2=O_P(\log n).
\]
For $\varepsilon>0$ define the predictable localized weights
\[
\lambda_{i,\varepsilon}
=\lambda_i\ind\{\min_{j\le i}d_j^2\ge\varepsilon\}.
\]
Orthogonality of martingale differences and the weight bound give
\[
\begin{aligned}
\E\left(\sum_{i=1}^n\lambda_{i,\varepsilon}\xi_i\right)^2
&=\sum_{i=1}^n\E\left[
 \lambda_{i,\varepsilon}^2\E(\xi_i^2\mid\mathcal F_{i-1})\right]\\
&\le R^4\sum_{i=1}^n\E\lambda_{i,\varepsilon}^2
\le\frac{2R^8\ell_n}{\varepsilon}.
\end{aligned}
\]
See \citet[Section~4.4]{Durrett2019} for the martingale
second-moment identity. Since
\[
\Prb\{\inf_{i\ge1}d_i^2<\varepsilon\}\longrightarrow0
\quad(\varepsilon\downarrow0),
\]
Chebyshev's inequality, first for fixed $\varepsilon$ and then with
$\varepsilon\downarrow0$, gives $\sum_i\lambda_i\xi_i=O_P(\sqrt{\ell_n})$.
Moreover, \eqref{eq:AMweightsproof} and
$\max_i\lambda_i=O_P(\sqrt{\ell_n/n})$ imply
\[
\frac{\sum_i\lambda_i(m_i-\mu_P)^2}{\sum_i\lambda_i}
\le\frac{\max_i\lambda_i}{\sum_i\lambda_i}
     \sum_i(m_i-\mu_P)^2
=O_P(\log n/n).
\]
Adding these two contributions proves
\begin{equation}\label{eq:AMweightedproof}
\frac{\sum_i\lambda_i((X_i-m_i)^2-\sig^2)}{\sum_i\lambda_i}
=O_P(n^{-1/2}+\log n/n)
=o_P(\sqrt{\ell_n/n}).
\end{equation}
The two positive terms $R^2\ell_n$ in
\eqref{eq:AMupproof}--\eqref{eq:AMweightsproof} now yield
\eqref{eq:AMvarianceexpansion}.

The consistency calculation in the proof of
\citet[Theorem~7]{AM2026} gives, under the present tuning,
\[
\max\left\{
 |\widehat\sigma_{\mathrm{low},a_n}^{\,2}-\sig^2|,
 |\widehat\sigma_{\mathrm{up},a_n}^{\,2}-\sig^2|
\right\}\longrightarrow0\quad\text{almost surely}.
\]
Here $0<\sig^2<R^2/4$: equality at the upper endpoint would force
the symmetric endpoint Bernoulli law and hence $v_P=0$.
The clipping at $0$ and $R^2/4$ is therefore asymptotically inactive.
An empty raw interval has probability at most $a_n$, by joint validity
of the variance bounds, and the denominator in the lower bound is
eventually positive by the same consistency proof.
Thus the stated replacement convention affects an event of probability
tending to zero. Equation~\eqref{eq:AMquantilelocal}, uniformly over
the resulting interval,
and $z_{(\alpha-a_n)/2}-z_{\alpha/2}=O(a_n)$ imply
\[
W_n^{\mathrm{AM}}
=\frac{2z_{\alpha/2}\widehat\sigma_{\mathrm{up},a_n}}{\sqrt n}
+O_P\left(\frac Rn+\frac{a_nR}{\sqrt n}\right).
\]
Since $\sig>0$, the square-root identity gives
\[
\widehat\sigma_{\mathrm{up},a_n}-\sig
=\frac{\widehat\sigma_{\mathrm{up},a_n}^2-\sig^2}
       {\widehat\sigma_{\mathrm{up},a_n}+\sig}
=\frac{v_P}{2\sig}\sqrt{\frac{2\ell_n}{n}}(1+o_P(1)).
\]
Substituting in the width formula and using
$2\ell_n\sim\log n$ and $a_n=O(n^{-1/2})$ yields
\[
W_n^{\mathrm{AM}}-\frac{2z_{\alpha/2}\sig}{\sqrt n}
=\frac{z_{\alpha/2}v_P}{\sig}\frac{\sqrt{\log n}}n
+o_P(\sqrt{\log n}/n),
\]
which is \eqref{eq:AMempiricalendpoint}.

\paragraph{The empirical bound on a constant sample.}
If $X_i=x$ for every $i$, put $d=R/2-x$. Then
$m_i=x+d/i$ and $(X_i-m_i)^2=d^2/i^2$.
There are finite positive constants $A,D$ such that
$is_i^2\to A$ and $id_i^2\to D$. Indeed, the defining sums
converge, since their summands are respectively $O(i^{-2})$
and $O(i^{-2})$, and their initial positive terms remain.
In particular, $d_i^2\le C/i$ for some finite $C$ and every $i$.
Hence
\[
i\ge\frac{Cn}{8R^4\ell_n}
\quad\Longrightarrow\quad
\sqrt{\frac{2R^4\ell_n}{nd_i^2}}\ge\frac12,
\]
so at most $O(n/\ell_n)$ weights are uncapped and
$\sum_i\lambda_i=n/2+O(n/\ell_n)\sim n/2$.
Furthermore, $D_i=O(i^{-1})$ and
\[
\sum_i\lambda_i(X_i-m_i)^2\le\frac{d^2}{2}\sum_{i\ge1}i^{-2}<\infty,
\qquad
\sum_i\psi(\lambda_i)D_i^2
\le\psi(1/2)\sum_{i\ge1}D_i^2<\infty.
\] Thus
\[
\widehat\sigma_{\mathrm{up},a_n}^{\,2}
\sim\frac{2R^2\ell_n}{n},
\qquad
\frac{\sqrt n\,\widehat\sigma_{\mathrm{up},a_n}}R
\longrightarrow\infty.
\]
We also check that the raw lower bound is defined and nonpositive
eventually, so the replacement convention is not used on this
constant sample. In the notation of \citet[equation~(14)]{AM2026}, put
\[
\widetilde\ell_n=\log\{(2+2\log n)/a_n\},\qquad
\widetilde\lambda_{i,n}
=\min\left\{\sqrt{\frac{2R^2\widetilde\ell_n}
 {i s_i^2\log(1+i)}},\,2\right\}.
\]
Since $\sup_i i s_i^2<\infty$ and
$\widetilde\ell_n\sim(\log n)/2$, there is $c>0$ such that
$c\le\widetilde\lambda_{i,n}\le2$ for all $i\le n$ and large $n$.
Writing $\psi_P(u)=e^u-u-1$, the gate for the lower weights obeys
\[
\frac{\widetilde\ell_n+(s_i^2/R^2)
                 \sum_{j<i}\psi_P(\widetilde\lambda_{j,n})}
     {\sum_{j<i}\widetilde\lambda_{j,n}}
\le\frac{\widetilde\ell_n+C}{c(i-1)}\le1
\quad\text{if }i\ge C'\log n.
\]
Thus some lower weights $\lambda'_i$ are positive, and their sum is
positive. Its numerator is at most
\[
-R^2\ell_n+\sum_i\lambda'_i d^2/i^2
\le-R^2\ell_n+\frac{d^2}{2}\sum_{i\ge1}i^{-2}<0
\]
eventually. The clipped standard-deviation interval is consequently
$[0,\widehat\sigma_{\mathrm{up},a_n}]$ for large $n$.

For $s\ge\eta\widehat\sigma_{\mathrm{up},a_n}$, with any fixed
$\eta>0$, equation~\eqref{eq:AMquantilelocal} is uniformly Gaussian
to relative error $o(1)$. For smaller $s$, the Bernstein bound
included in the default recipe, of the usual form described in \citet[Chapter~2]{BLM2013}, gives
$q_n(R,\alpha-a_n,s)\le C_\alpha s+C_\alpha R/\sqrt n$.
Write $u_n=\widehat\sigma_{\mathrm{up},a_n}$. Choose $\eta>0$
with $C_\alpha\eta<z_{\alpha/2}/2$. Then
\[
\begin{aligned}
\sup_{0\le s<\eta u_n}q_n(R,\alpha-a_n,s)
&\le C_\alpha\eta u_n+C_\alpha R/\sqrt n,\\
\sup_{\eta u_n\le s\le u_n}q_n(R,\alpha-a_n,s)
&\le z_{(\alpha-a_n)/2}u_n+O_\alpha(R/\sqrt n),\\
q_n(R,\alpha-a_n,u_n)
&\ge z_{(\alpha-a_n)/2}u_n-O_\alpha(R/\sqrt n).
\end{aligned}
\]
Since $R/\sqrt n=o(u_n)$ and the upper endpoint is included in
the variance interval, the supremum defining the empirical
quantile equals $z_{\alpha/2}u_n(1+o(1))$. Therefore
\[
W_n^{\mathrm{AM}}
\sim\frac{2z_{\alpha/2}}{\sqrt n}
       R\sqrt{\frac{2\ell_n}{n}}
\sim\frac{2z_{\alpha/2}R\sqrt{\log n}}n,
\]
as asserted in \eqref{eq:AMendpointatom}.
\end{proof}

For the empirical Bernstein interval of \citet{MP2009}, substitute the displayed radius in Section~\ref{sec:infiniteq} and separate its standard-deviation term from its deterministic term of order $R/n$. Since
\[
\frac1{\sqrt{n-1}}-\frac1{\sqrt n}=O\left(n^{-3/2}\right)
\]
and $\hsig\le R$, the fixed-law expansion is
\[
\begin{aligned}
n\left(W_n^{\mathrm{EB}}-\frac{2a_\alpha\sig}{\sqrt n}\right)
&=2a_\alpha\sqrt n(\hsig-\sig)+2b_\alpha R+o_P(1)\\
&\overset{d}{\longrightarrow}
N\left(2b_\alpha R,\frac{a_\alpha^2v_P^2}{\sig^2}\right).
\end{aligned}
\]
Here the last step uses the standard-deviation CLT in
Appendix~\ref{app:boundedwald}. Also, for $n\ge2$,
\[
\begin{aligned}
\E_PW_n^{\mathrm{EB}}
&\le\frac{2a_\alpha\sig}{\sqrt n}+\frac{C_\alpha R}{n},\\
\Prb_P\left(W_n^{\mathrm{EB}}>
\frac{2a_\alpha\sig}{\sqrt n}
+\frac{(C_\alpha+4\sqrt2a_\alpha/\sqrt\delta)R}{n}\right)
&\le\delta.
\end{aligned}
\]
For the first inequality use $\E\hsig\le\sig$ and
$n/(n-1)\le2$; for the second also use
$\Prb(|\hsig-\sig|>2R/\sqrt{n\delta})\le\delta$. For the Poisson assertion, the nonzero count is $N_n\sim\Bin(n,\lambda/n)$, and
\[
\frac{\sqrt n\,\hsig}{R}
=\sqrt{N_n\left(1-N_n/n\right)}\overset{d}{\to}\sqrt{N_\lambda},
\qquad N_\lambda\sim\Pois\left(\lambda\right).
\]
Consequently,
\[
\frac{nW_n^{\mathrm{EB}}}{R}
=2a_\alpha\sqrt{\frac n{n-1}}
  \sqrt{N_n(1-N_n/n)}+2b_\alpha\frac n{n-1}
\overset{d}{\longrightarrow}2a_\alpha\sqrt{N_\lambda}+2b_\alpha,
\]
which proves \eqref{eq:EBpoissonwidth}.

\subsection{Proof of Proposition~\ref{prop:gaffkewidth}}\label{app:gaffkewidth}
We first give a quantile bound that is uniform even when the empirical variance of the knots approaches zero.

\begin{lemma}[Uniform quantiles of Dirichlet averages]\label{lem:dirichletquantiles}
Let $a_1,\ldots,a_m\in[0,R]$, $m\ge2$, and define
\[
\bar a=\frac1m\sum_{j=1}^m a_j,
\qquad s_a^2=\frac1m\sum_{j=1}^m\left(a_j-\bar a\right)^2.
\]
If $(D_1,\ldots,D_m)\sim\operatorname{Dirichlet}(1,\ldots,1)$, then for every fixed $\tau\in(0,1)$ there is a finite $C_\tau$, independent of $m$, $R$, and the knots, such that
\begin{equation}\label{eq:dirichletquantileuniform}
\left|Q_\tau\left(\sum_{j=1}^m a_jD_j\right)
-\bar a-\frac{s_a\Phi^{-1}\left(\tau\right)}{\sqrt m}\right|
\le\frac{C_\tau R}{m}.
\end{equation}
\end{lemma}

\begin{proof}
A Dirichlet vector with all parameters equal to one is obtained by normalizing independent unit exponential variables. This turns a distribution-function calculation for their weighted average into a sum of independent variables. We use normal approximation when the knots have enough variance, and Chebyshev's inequality otherwise.

The assertion is immediate if $s_a=0$. Otherwise let $E_1,\ldots,E_m$ be independent unit exponential variables and write
$A=\sum_j a_jE_j/\sum_jE_j$. The normalized vector $(E_j/\sum_lE_l)_{j=1}^m$ has distribution $\operatorname{Dirichlet}(1,\ldots,1)$; see \citet[Chapter~49]{KBJ2000}. Hence $A$ has the required distribution. For every real $t$,
\[
\Prb\left(A\le t\right)
=\Prb\left(\sum_{j=1}^m\left(a_j-t\right)\left(E_j-1\right)
\le m\left(t-\bar a\right)\right).
\]
The sum on the right has variance $m\{s_a^2+(t-\bar a)^2\}$. The summands are independent and centered, though generally not identically distributed. The Berry--Esseen bound for independent sums \citep[Chapter~5]{Petrov1995} is their summed third absolute moments divided by the cube of the standard deviation, times a universal constant. Since $\E|E_1-1|^3<\infty$, this gives
\[
C\frac{\sum_j|a_j-t|^3}
{\left(\sum_j\left(a_j-t\right)^2\right)^{3/2}}
\le C\frac{R+|t-\bar a|}
{\sqrt{m\left(s_a^2+\left(t-\bar a\right)^2\right)}}
\le C\frac{R}{s_a\sqrt m}.
\]
Here and within this proof $C$ denotes a universal finite constant; the last inequality uses $s_a\le R/2$. Setting $t=\bar a+u s_a/\sqrt m$ yields a normal comparison at $u/\sqrt{1+u^2/m}$. Also,
\[
\sup_{u\in\R}
\left|\Phi\left(\frac{u}{\sqrt{1+u^2/m}}\right)-\Phi\left(u\right)\right|
\le\frac Cm.
\]
Indeed, for $|u|\le\sqrt m$, the mean value theorem bounds the difference by $|u|^3\phi(|u|/\sqrt2)/(2m)$; for $|u|>\sqrt m$, it is at most $1-\Phi(\sqrt{m/2})\le2/m$. Consequently,
\begin{equation}\label{eq:dirichletBE}
\sup_{u\in\R}
\left|\Prb\left(\frac{\sqrt m\left(A-\bar a\right)}{s_a}\le u\right)
-\Phi\left(u\right)\right|
\le C\frac{R}{s_a\sqrt m}.
\end{equation}

Put $e_m=CR/(s_a\sqrt m)$. If
$e_m\le\min\{\tau,1-\tau\}/2$, inversion of \eqref{eq:dirichletBE} gives
\[
\Phi^{-1}(\tau-e_m)
\le\frac{\sqrt m\{Q_\tau(A)-\bar a\}}{s_a}
\le\Phi^{-1}(\tau+e_m).
\]
The derivative of $\Phi^{-1}$ is bounded on this fixed probability
interval, so
\[
\left|Q_\tau(A)-\bar a-\frac{s_a\Phi^{-1}(\tau)}{\sqrt m}\right|
\le C_\tau\frac{s_a e_m}{\sqrt m}
\le\frac{C_\tau R}{m}.
\]
This proves \eqref{eq:dirichletquantileuniform} in the first case.

In the remaining case, $s_a\sqrt m\le C_\tau R$. The Dirichlet moments are $\E D_j=1/m$, $\operatorname{Var}(D_j)=(m-1)/(m^2(m+1))$, and $\operatorname{Cov}(D_i,D_j)=-1/(m^2(m+1))$ for $i\ne j$ \citep[Chapter~49]{KBJ2000}. Expanding the mean and variance of $A=\sum_j a_jD_j$ therefore gives $\E A=\bar a$ and $\operatorname{Var}(A)=s_a^2/(m+1)$. Chebyshev's inequality therefore gives
\[
\left|Q_\tau\left(A\right)-\bar a\right|
\le\frac{s_a}{\sqrt{\left(m+1\right)\min\{\tau,1-\tau\}}}
\le\frac{C_\tau R}{m}.
\]
The normal-quantile term in \eqref{eq:dirichletquantileuniform} has the same bound, completing the proof.
\end{proof}

\begin{proof}[Proof of Proposition~\ref{prop:gaffkewidth}]
We first apply the preceding quantile bound to arbitrary samples. For Bernoulli samples, aggregation of the Dirichlet weights gives beta quantiles, which permit sharper expansions both at fixed positive variance and in the Poisson regime.

For $b\in\{0,R\}$, augment the sample by the knot $b$. The mean and empirical variance of these $n+1$ knots are
\[
\bar a_b=\frac{n\bar X_n+b}{n+1},
\qquad
s_b^2=\frac{n}{n+1}\hsig^2
+\frac{n}{\left(n+1\right)^2}\left(b-\bar X_n\right)^2.
\]
Lemma~\ref{lem:dirichletquantiles}, applied at the two endpoint quantiles, gives
\[
W_n^{\mathrm G}
=\frac{R}{n+1}
+\frac{z_{\alpha/2}\left(s_0+s_R\right)}{\sqrt{n+1}}
+O_\alpha\left(\frac Rn\right),
\]
where the remainder is bounded uniformly over all samples. The displayed variance formula and $|\sqrt{u+v}-\sqrt u|\le\sqrt v$ for $u,v\ge0$ imply
\[
\left|\frac{s_b}{\sqrt{n+1}}-\frac{\hsig}{\sqrt n}\right|
\le\frac{\hsig}{\left(n+1\right)\sqrt n}
+\frac{\sqrt n\,|b-\bar X_n|}{\left(n+1\right)^{3/2}}
\le C\frac Rn.
\]
This proves \eqref{eq:gaffkeuniform}. Since
$\E_P\hsig\le\sqrt{\E_P\hsig^2}\le\sig$,
\eqref{eq:gaffkemean} follows by taking expectations. Every law on $[0,R]$ belongs to $\mathcal P_{\infty,R}$, so \eqref{eq:boundedsdmoment} gives
\[
\Prb_P\left(|\hsig-\sig|>\frac{2R}{\sqrt{n\delta}}\right)\le\delta.
\]
Combining this with \eqref{eq:gaffkeuniform} proves
\eqref{eq:gaffketail}. For the relative convergence, put $z=z_{\alpha/2}$.
If $n\sig^2/R^2\ge m_n\to\infty$, then
\[
\left|\frac{W_n^{\mathrm G}}{2z\sig/\sqrt n}-1\right|
\le\frac{|\hsig-\sig|}{\sig}+\frac{C_\alpha}{2z\sqrt{m_n}}.
\]
For every $\varepsilon>0$, the second term is at most
$\varepsilon/2$ for large $n$, and the uniform second-moment bound yields
\[
\sup_{P:\,n\sig^2/R^2\ge m_n}
\Prb_P\left(\left|\frac{W_n^{\mathrm G}}{2z\sig/\sqrt n}-1\right|
 >\varepsilon\right)
\le\sup_P\frac{4\E_P(\hsig-\sig)^2}{\varepsilon^2\sig^2}
\le\frac{16}{\varepsilon^2m_n}\longrightarrow0,
\]
where both suprema range over the displayed variance-restricted class.

\paragraph{Fixed Bernoulli distributions.}
Let $N_n=\sum_i X_i/R$ and $\widehat p_n=N_n/n$. The total weight on $k$ coordinates of a Dirichlet vector has a beta distribution whose parameters are $k$ and the number of remaining coordinates \citep[Chapter~49]{KBJ2000}. Aggregating the weights on knots equal to $R$ and to zero gives
\begin{equation}\label{eq:gaffkebeta}
\begin{aligned}
\frac{L_n^{\mathrm G}}R
&=Q_{\alpha/2}\left(\operatorname{Beta}\left(N_n,n-N_n+1\right)\right),\\
\frac{U_n^{\mathrm G}}R
&=Q_{1-\alpha/2}\left(\operatorname{Beta}\left(N_n+1,n-N_n\right)\right),
\end{aligned}
\end{equation}
with lower endpoint zero when $N_n=0$ and upper endpoint one when $N_n=n$. This is the Clopper--Pearson representation. Put $z=z_{\alpha/2}$. For fixed $p\in(0,1)$, the endpoint expansions in \citet[Appendix, Lemma~1]{Thulin2014} give
\begin{align*}
\frac{L_n^{\mathrm G}}R
&=\widehat p_n-z\sqrt{\frac{\widehat p_n\left(1-\widehat p_n\right)}n}\\
&\quad+\frac{\left(1-2\widehat p_n\right)\left(z^2-1\right)/3-\widehat p_n}{n}
+O_P\left(n^{-3/2}\right),\\
\frac{U_n^{\mathrm G}}R
&=\widehat p_n+z\sqrt{\frac{\widehat p_n\left(1-\widehat p_n\right)}n}\\
&\quad+\frac{\left(1-2\widehat p_n\right)\left(z^2-1\right)/3+1-\widehat p_n}{n}
+O_P\left(n^{-3/2}\right).
\end{align*}
Subtracting the two expansions cancels the identical terms involving $(1-2\widehat p_n)(z^2-1)/3$ and leaves exactly $1/n$ from their other order-$n^{-1}$ terms. This proves~\eqref{eq:gaffkebernoulliexpansion}, since $\hsig=R\sqrt{\widehat p_n(1-\widehat p_n)}$. Next, $\sqrt n(\widehat p_n-p)\overset{d}{\to}\sqrt{p(1-p)}Z$, and the derivative of $R\sqrt{p(1-p)}$ is $R(1-2p)/(2\sqrt{p(1-p)})$. The delta method \citep[Theorem~3.1]{vdV1998} gives
\[
\sqrt n\left(\hsig-\sig\right)
\ \overset{d}{\to}\ \frac{R\left(1-2p\right)}2Z,
\qquad Z\sim N\left(0,1\right).
\]
Substitution proves \eqref{eq:gaffkebernoullilimit}, including its degenerate case at $p=1/2$.

\paragraph{The Poisson transition.}
Under the bounded family $P_{n,\lambda}$, $N_n\sim\Bin(n,\lambda/n)$ converges to $N_\lambda\sim\Pois(\lambda)$. For every fixed integer $k\ge1$, the beta--gamma representation gives
\[
n\operatorname{Beta}\left(k,n-k+1\right)\overset{d}{\to}\Gamma_k,
\qquad
n\operatorname{Beta}\left(k+1,n-k\right)\overset{d}{\to}\Gamma_{k+1}.
\]
For example, write the first beta variable as $G_k/(G_k+G_{n-k+1})$ with independent gamma variables having unit scale. The denominator divided by $n$ converges to one in probability by the law of large numbers, whereas $G_k$ has the fixed law $\Gamma_k$. Slutsky's lemma proves the first convergence; the second is identical with $k$ replaced by $k+1$. Their fixed-level quantiles converge because the gamma CDFs are continuous and strictly increasing on $(0,\infty)$: for every $\varepsilon>0$, the limiting CDF is strictly below the target probability at $Q_u-\varepsilon$ and strictly above it at $Q_u+\varepsilon$, trapping the approximating quantiles between these values. This is the usual quantile-continuity argument \citep[Section~21.1]{vdV1998}. When $k=0$, the lower endpoint is exactly zero and the upper scaled beta quantile tends to $Q_{1-\alpha/2}(\Gamma_1)$. Thus, for every fixed count $k$, $nW_n^{\mathrm G}/R\to g_\alpha(k)$. For a bounded continuous test function, condition on $N_n=k$ and sum first over $0\le k\le M$. Each summand converges by the preceding quantile limits and binomial-to-Poisson convergence \citep{LeCam1960}. The omitted sum is bounded by the supremum of the test function times $\Prb(N_n>M)$, which tends to a Poisson tail. Letting $M\to\infty$ proves~\eqref{eq:gaffkepoisson}.

For completeness, the first Edgeworth correction for a sum of $k$ unit exponential variables yields, for every fixed $u\in(0,1)$,
\[
Q_u\left(\Gamma_k\right)
=k+\Phi^{-1}\left(u\right)\sqrt k
+\frac{\left(\Phi^{-1}\left(u\right)\right)^2-1}{3}
+O_u\left(k^{-1/2}\right).
\]
For clarity, the standardized sum has CDF
\[
\Phi\left(t\right)+\frac{1-t^2}{3\sqrt k}\phi\left(t\right)+O\left(k^{-1}\right).
\]
The exponential law has mean and variance one, third centered moment two, moments of all orders, and a characteristic function tending to zero at infinity, so the usual Edgeworth expansion applies \citep[Chapter~2]{Hall1992}. Write the standardized $u$-quantile as $z+d/\sqrt k+O(k^{-1})$, where $z=\Phi^{-1}(u)$. Substitution into the CDF gives the order-$k^{-1/2}$ coefficient $\phi(z)\{d+(1-z^2)/3\}$, so $d=(z^2-1)/3$. Multiplying by $\sqrt k$ and adding $k$ gives the displayed gamma-quantile expansion. This inversion is the Cornish--Fisher expansion discussed in the same reference. Applying this at $k$ and $k+1$ cancels the equal quadratic corrections and gives the second assertion in \eqref{eq:gaffkegammaasymptotics}. The first follows from the exponential quantile at $k=0$. Finally,
$\sigma_{n,\lambda}=R\sqrt{(\lambda/n)(1-\lambda/n)}$,
which proves \eqref{eq:gaffkepoissonrelative}. Unbounded support follows because $g_\alpha(k)\to\infty$ and every nonnegative count has positive Poisson probability.
\end{proof}

\subsection{The regular and almost-everywhere convolution assertions}
\begin{proof}[Proof of Theorem~\ref{thm:widthconvolution}]
We regard the rescaled width $T_n$ as an estimator of the population standard deviation. To apply the convolution theorem, we identify the derivatives of that functional along smooth submodels and the variance of its efficient influence function.

For a bounded score $g$ with $\E_Pg=0$, consider
$dP_t=(1+tg)\,dP$ for sufficiently small $|t|$.
Taking $|t|\|g\|_\infty<1$ makes $1+tg$ a nonnegative density with integral one. The theorem assumes regularity along all these tilts. If $\operatorname*{ess\,sup}_P|X-\mu_P|<K$, they remain in $\mathcal P_{\infty,K}$ for sufficiently small $|t|$, because their support is unchanged and $\mu_{P_t}=\mu_P+t\E_P[Xg(X)]\to\mu_P$. At a boundary distribution, some tilts may leave $\mathcal P_{\infty,K}$; the stated regularity assumption includes these tilts in the ambient model of distributions supported on the support of $P$. Regularity only along tilts that remain in $\mathcal P_{\infty,K}$ would not by itself justify the full tangent space used below. For $|t|\|g\|_\infty\le1/2$, Taylor's theorem gives
\[
\int\left(\sqrt{1+tg}-1-\frac{tg}{2}\right)^2\,dP
\le Ct^4\E_Pg^4=o(t^2).
\]
Thus the submodel is differentiable in quadratic mean with score $g$,
as required in \citet[Chapters~7 and~25]{vdV1998}.

Writing $Y=X-\mu_P$, the exact moment identities are
\[
\mu_{P_t}=\mu_P+t\E_P[Yg],\qquad
\sigma_{P_t}^2=\sig^2+t\E_P[Y^2g]-t^2(\E_P[Yg])^2.
\]
Differentiating the square root and using $\E_Pg=0$ gives
\[
\left.\frac{d}{dt}\sigma_{P_t}\right|_{t=0}
=\E_P\left[
\frac{\left(X-\mu_P\right)^2-\sig^2}{2\sig}\,g\left(X\right)\right].
\]
For $h\in L_2^0(P)$, put $h_M=\max\{-M,\min(h,M)\}$ and
$g_M=h_M-\E_Ph_M$. Then $g_M$ is bounded, $\E_Pg_M=0$, and
\[
\|g_M-h\|_{L_2(P)}\le2\|h_M-h\|_{L_2(P)}\longrightarrow0.
\]
Thus bounded mean-zero scores are dense in $L_2^0(P)$, so the tangent
space is all of $L_2^0(P)$. The efficient
influence function for the standard deviation is therefore
\[
\psi_P\left(X\right)=\frac{\left(X-\mu_P\right)^2-\sig^2}{2\sig},
\qquad
\E_P\psi_P^2=\frac{v_P^2}{4\sig^2}.
\]
Apply the semiparametric convolution theorem
\citep[Theorem~25.20]{vdV1998} to the assumed regular estimator
$T_n$. It yields
\[
\sqrt n(T_n-\sig)\overset{d}{\longrightarrow} Z_P+V'_P,
\qquad
Z_P\sim N\left(0,\frac{v_P^2}{4\sig^2}\right),\qquad
Z_P\perp V'_P.
\]
Multiplication by $2c_1z_{\alpha/2}/K$ proves
\eqref{eq:widthconvolution}--\eqref{eq:widthconvolutionvariance}.
If the sum has finite variance, $V'_P$ has finite second moment as
well, since $(V'_P)^2\le2(Z_P+V'_P)^2+2Z_P^2$. Independence then gives
\[
\operatorname{Var}(G_{P,c_1}+V_P)
=\frac{c_1^2z_{\alpha/2}^2v_P^2}{K^2\sig^2}
 +\operatorname{Var}(V_P)
\ge\frac{c_1^2z_{\alpha/2}^2v_P^2}{K^2\sig^2}.
\]
\end{proof}

\begin{proof}[Proof of Corollary~\ref{cor:widthae}]
Here regularity of the estimator is replaced by an almost-everywhere conclusion in a smooth one-parameter model. We verify the information and the change of parameter needed for that theorem.

On the scaled Bernoulli submodel, put
$s(p)=\sqrt{p(1-p)}$ and
$\widehat s_n=\sqrt n\,W_n/(2c_1z_{\alpha/2}K)$.
The asserted existence of $L_p$ is exactly the existence of a
limiting distribution for $\sqrt n(\widehat s_n-s(p))$, after
division by $2c_1z_{\alpha/2}$.
Writing $B=X/K\in\{0,1\}$, the log likelihood for one observation is $B\log p+(1-B)\log(1-p)$. Its derivative is $(B-p)/(p(1-p))$, with second moment $I(p)=1/(p(1-p))$. On every compact subinterval of $(0,1)$, the two positive probabilities have smooth square roots, so the model is differentiable in quadratic mean. Also,
\[
s'\left(p\right)=\frac{1-2p}{2\sqrt{p\left(1-p\right)}},
\qquad
\frac{s'\left(p\right)^2}{I\left(p\right)}=\frac{\left(1-2p\right)^2}{4}.
\]
Because $s$ is one-to-one with nonzero derivative on $J$, one may
also reparametrize the model by $s$. On compact subintervals of $J$, both this map and its inverse have bounded derivatives, so they preserve sets of Lebesgue measure zero. The information for the parameter $s$ is $I(p)/s'(p)^2$.
The almost-everywhere convolution theorem
\citep[Theorem~8.9]{vdV1998} applies to the pointwise limiting
estimator laws. It states that, except on a parameter set of Lebesgue measure zero, each limiting law is a convolution with the centered normal law having variance equal to the inverse information. Here that variance is $s'(p)^2/I(p)$. Rescaling gives~\eqref{eq:widthae}. The exclusion of $p=1/2$ is needed for the invertible change of parameter.
Adding an independent randomization variable to the experiment
does not change its information or this conclusion.
\end{proof}

\paragraph{The concentration assertion without a limiting law.}
For the Bernoulli model above, reparametrize by $s=\sqrt{p(1-p)}$ and use the estimator $\widehat s_n$. Its inverse Fisher information is $(1-2p)^2/4$. For each fixed $p\in J$ and bounded $h$, Taylor expansion gives
\[
\log\frac{dP_{p+h/\sqrt n}^{\otimes n}}{dP_p^{\otimes n}}
=\frac{h}{\sqrt n}\sum_{i=1}^n\frac{X_i/K-p}{p(1-p)}
-\frac{h^2}{2p(1-p)}+o_{P_p}(1).
\]
The expansion is uniform on compact subintervals of $J$; its
central term converges to $N(0,h^2/[p(1-p)])$.
The smooth positive Bernoulli probabilities and this likelihood
expansion verify the local normality and measurability conditions
in \citet[Theorem~2.1(ii)]{Pfanzagl2003}. That theorem applies to an arbitrary estimator, without assuming a limit distribution, and bounds its probability of lying in a centered interval. Apply it along the prescribed subsequence, then multiply the estimation error by $2c_1z_{\alpha/2}$, to obtain
\[
\liminf_{j\to\infty}\Prb_{P_p}
\bigl(|B_{n_j,\infty}(P_p;c_1)|\le t\bigr)
\le 2\Phi\!\left(\frac{t}{c_1z_{\alpha/2}(1-2p)}\right)-1
\]
for almost every $p\in J$. Taking the countable union of the
exceptional sets for positive rational $t$ gives one null set
outside which all these rational-threshold inequalities hold.
This null set may depend on the subsequence. If
$B_{n,\infty}(P_p;c_1)\to b(p)\in\R$ in probability outside that set,
choose a rational $t>|b(p)|$. Then
\[
1=\liminf_j\Prb_{P_p}(|B_{n_j,\infty}(P_p;c_1)|\le t)
\le2\Phi\left(\frac{t}{c_1z_{\alpha/2}(1-2p)}\right)-1<1,
\]
a contradiction.

\subsection{Proof of Lemma~\ref{lem:sqrtpoisson}}\label{app:sqrtpoisson}
\begin{proof}
We use only the support of the distribution and its positive atom at zero. Independence makes every sum of two atoms of the summands an atom of their sum, and the gaps in the set of square roots then rule out two nonconstant summands.

Suppose $\sqrt N$ has the law of $U+V$ for independent $U,V$.
To justify the lower endpoints, choose a finite $M$ with $\Prb(V\le M)>0$. If $U$ were unbounded below, independence would give positive probability that $U+V<0$, a contradiction. Thus $U$, and likewise $V$, has a finite essential infimum. If these are $a$ and $b$, their sum is a lower bound for $U+V$; independence also gives positive probability that both summands are within any prescribed $\varepsilon>0$ of their infima. Therefore $a+b$ is the essential infimum of the sum, namely zero. Shift the summands so both are nonnegative with essential
infimum zero. Independence and nonnegativity give
\[
e^{-\lambda}=\Prb(U+V=0)=\Prb(U=0)\Prb(V=0)>0.
\]
Thus both zero atoms have positive mass.
Put $S=\{\sqrt k:k=0,1,\ldots\}$. Since the sum belongs to $S$ almost surely and $\Prb(V=0)>0$, independence gives $0=\Prb(U\notin S,V=0)=\Prb(U\notin S)\Prb(V=0)$. Thus $U$ belongs to $S$ almost surely, and the same argument applies to $V$. Every support point of either summand is consequently an atom in this discrete set.

The only pairs in $S\times S$ summing to $1$ are $(1,0)$ and $(0,1)$.
Hence
\[
\lambda e^{-\lambda}
=\Prb(U=1)\Prb(V=0)+\Prb(U=0)\Prb(V=1)>0.
\]
Relabel the summands so that $\Prb(U=1)>0$. If $\Prb(V=\sqrt m)>0$,
then independence implies
\[
\Prb(U+V=1+\sqrt m)
\ge\Prb(U=1)\Prb(V=\sqrt m)>0.
\]
Therefore $1+\sqrt m\in S$, so $1+m+2\sqrt m$ is an integer.
A rational square root of an integer is an integer; thus $V$ is
supported on $\{0,1,2,\ldots\}$. Since $\sqrt2-1\notin S$, the only
possible decomposition of the atom at $\sqrt2$ is
\[
\Prb(U+V=\sqrt2)=\Prb(U=\sqrt2)\Prb(V=0)>0.
\]
If $\Prb(V=b)>0$ for some integer $b\ge1$, this would imply a positive
atom at $\sqrt2+b$. But
\[
(\sqrt2+b)^2=2+b^2+2b\sqrt2\notin\mathbb N,
\]
contradicting the support $S$. Thus $\Prb(V=0)=1$, proving the lemma.
\end{proof}

\subsection{Proof of Proposition~\ref{prop:poissonrepresentation}}
\begin{proof}
The nonzero count contains all dependence on the intensity parameter. We take limits of the conditional output laws given that count, and then reassemble those laws using Poisson probabilities. The subsequence must be common to all fixed counts.

Conditional on $N_n=k$, the $k$ nonzero observations occupy a
uniformly chosen subset of the $n$ positions. This conditional
law, and that of any independent auxiliary randomization, does
not depend on $\lambda$. Let $H_{n,k}$ be the resulting conditional
law of $n^{1-1/q}W_n/K$.
Fix one $\lambda_0\in(0,1)$. The assumed convergence under
$\lambda_0$ to a finite law makes the unconditional laws asymptotically tight, and
$\Prb_{\lambda_0}(N_n=k)\to e^{-\lambda_0}\lambda_0^k/k!>0$
for every fixed $k$. Put $Y_n=n^{1-1/q}W_n/K$. For every fixed $k$ there is $c_k>0$
such that, for all sufficiently large $n$,
\[
H_{n,k}((M,\infty])
=\frac{\Prb_{\lambda_0}(Y_n>M,N_n=k)}{\Prb_{\lambda_0}(N_n=k)}
\le\frac{\Prb_{\lambda_0}(Y_n>M)}{c_k}.
\]
Thus, for each fixed $k$,
\[
\lim_{M\to\infty}\limsup_{n\to\infty}H_{n,k}((M,\infty])=0.
\]
If infinite widths are allowed, regard these as laws on the compactification
$[0,\infty]$, identified with $[0,1]$ by $y\mapsto y/(1+y)$;
the displayed tail bound ensures that every subsequential limit assigns
zero mass to infinity. By Prokhorov's theorem \citep[Section~5]{Billingsley1999}, first extract a convergent subsequence for $k=0$, then a further one for $k=1$, and so on. The diagonal subsequence converges for every fixed $k$, giving $H_{n,k}\overset{d}{\to} H_k$, where each $H_k$ is a probability law on $[0,\infty)$.

For each $\lambda\in(0,1)$ and bounded continuous $f$, write
$p_{n,\lambda}(k)=\Prb_\lambda(N_n=k)$ and
$p_\lambda(k)=e^{-\lambda}\lambda^k/k!$. Along the same subsequence,
\[
\begin{aligned}
\left|\E_\lambda f(Y_n)-\sum_{k=0}^M
 p_\lambda(k)\int f\,dH_k\right|
&\le\sum_{k=0}^M\left|
 p_{n,\lambda}(k)\int f\,dH_{n,k}
 -p_\lambda(k)\int f\,dH_k\right|\\
&\quad+\|f\|_\infty\Prb_\lambda(N_n>M).
\end{aligned}
\]
The finite sum tends to zero, and the limit of the last term is
$\|f\|_\infty\Prb(N_\lambda>M)$. Letting $M\to\infty$ and using
the assumed unconditional limit identifies
\[
Q_\lambda
=\sum_{k=0}^\infty e^{-\lambda}\frac{\lambda^k}{k!}\,H_k.
\]
Let $F_k$ denote the distribution function of $H_k$, take $U\sim\operatorname{Uniform}(0,1)$ independently of the count, and set $\mathcal A(k,u)=\inf\{x\ge0:F_k(x)\ge u\}$ for $0<u<1$, with $\mathcal A(k,0)=\mathcal A(k,1)=0$. Then $\Prb(\mathcal A(k,U)\le x)=F_k(x)$, so this construction realizes precisely the conditional law $H_k$.
There is only a countable collection of these functions, so
$\mathcal A$ is measurable. This proves
\eqref{eq:poissonrepresentation}; subtraction of the deterministic
limiting Gaussian term gives \eqref{eq:coefficientrepresentation}.

The same argument applies to jointly tight rescaled endpoints.
Their limits define a conditional random interval
$J(N_\lambda,U)$. Since $n^{1-1/q}\mu_{n,\lambda}/K=\lambda$
exactly and the set $\{(l,u):l\le\lambda\le u\}$ is closed,
the closed-set part of the Portmanteau theorem \citep[Theorem~2.1]{Billingsley1999} gives
\[
\Prb\left(\lambda\in J\left(N_\lambda,U\right)\right)
\ge\limsup_n\Prb_{P_{n,\lambda}}\left(\mu_{n,\lambda}\in\widehat{\mathrm{CI}}_{n,\alpha}\right)
\ge1-\alpha.
\]
This proves~\eqref{eq:poissoncoverageproblem}. For endpoints, the uniform variable realizes their joint conditional law, rather than two independent marginal laws; a probability kernel on $\R^2$ can be realized using one uniform variable by successive conditional inverse CDFs and two independent uniforms encoded in its binary digits.
\end{proof}

\section{Finite-sample local lower bounds}\label{app:locallower}
The Gaussian submodel in Section~\ref{sec:lower} gives a minimax lower bound over locations. This appendix develops finite-sample bounds using submodels through a fixed distribution $P$. The construction requires the tilted laws to remain in the prescribed moment class. Related lower bounds in Gaussian experiments are expressed through moduli of continuity \citep{Donoho1994,CL2004}.

\subsection{Tilted submodels and expected width}\label{app:localexpected}
For the variance contribution, fix a distribution $P$ with $0<\sig<\infty$ and use the standardized mean score $g_P(x)=(x-\mu_P)/\sig$. Consider the normalized smooth tilt
\begin{equation}\label{eq:tanhtilt}
\frac{dP_t}{dP}\left(x\right)
=\frac{1+\tanh\left(tg_P\left(x\right)\right)}{c_P\left(t\right)},
\qquad
c_P\left(t\right)=\E_P\left[1+\tanh\left(tg_P\left(X\right)\right)\right].
\end{equation}
The density ratio is positive and bounded for every $t$, so every moment finite under $P$ remains finite under $P_t$. This is a version of the bounded smooth tilting constructions in \citet[Example~25.16]{vdV1998} and \citet[Section~3.1]{DR2021optimal}.

The mean along this family and its derivative at zero satisfy
\begin{equation}\label{eq:localmeanparam}
\mu_{P_t}=\mu_P+\sig\frac{\E_P\left[g_P\left(X\right)\tanh\left(tg_P\left(X\right)\right)\right]}{c_P\left(t\right)},
\qquad
\dot\mu_P\left(0\right)=\sig,
\end{equation}
where $\dot\mu_P(t)=d\mu_{P_t}/dt$ is continuous near zero. Thus the mean is strictly increasing for sufficiently small $|t|$. If $\E_P|X-\mu_P|^q<K^q$, then $P_t\in\PP$ for all sufficiently small $|t|$, by continuity of the central moment. For the bounded model~\eqref{eq:boundedmodel}, the corresponding sufficient condition is $\operatorname{ess\,sup}_P|X-\mu_P|<K$. When the bound holds with equality, containment in the class must be checked separately.

For $t>0$, consider the original tilt family over $-t\le s\le t$. Write its sample likelihood ratio and its integral as
\begin{equation}\label{eq:localtiltlikelihood}
L_n\left(s\right)
=\prod_{i=1}^n
\frac{1+\tanh\left(sg_P\left(X_i\right)\right)}{c_P\left(s\right)},
\qquad
A_n\left(t\right)=\int_{-t}^tL_n\left(s\right)\,ds.
\end{equation}
Define
\begin{equation}\label{eq:localBayesbound}
\begin{aligned}
B_{n,t}^{P}\left(\lambda\right)
&=\frac1{2t}\E_P\int_{-t}^t
\left(L_n\left(s\right)-\lambda A_n\left(t\right)\right)_+\,ds,
\qquad \lambda>0,\\
\ell_{n,\alpha}\left(P,t\right)
&=\sup_{\lambda>0}
\frac{\left(1-\alpha-B_{n,t}^{P}\left(\lambda\right)\right)_+}{\lambda}.
\end{aligned}
\end{equation}
Here $\E_P$ in the first line is over the sample from $P$. These finite-sample quantities depend on the standardized law of $P$. The bound below uses the Bayes expected-measure framework of \citet[Section~2.2]{EHS2005}, with a uniform prior on the tilt parameter in $[-t,t]$. The derivative factor converts length in the tilt parameter to length in the mean.

\begin{theorem}[Local lower bound for expected width]\label{thm:locallower}
Suppose $\CI$ satisfies~\eqref{eq:honesty}.
For every $P$ with $\sig>0$ and $t>0$ such that $P_s\in\PP$ and $\dot\mu_P(s)>0$ for all $|s|\le t$,
\begin{equation}\label{eq:localexpectedlower}
\sup_{|s|\le t}\E_{P_s}\Width
\ge\left(\inf_{|s|\le t}\dot\mu_P\left(s\right)\right)
\ell_{n,\alpha}\left(P,t\right).
\end{equation}
This finite-sample bound permits randomized intervals. It also holds under honesty over $\mathcal P_{\infty,K}$ when the tilted family lies in that class.
\end{theorem}

\begin{proof}
There are two ingredients. The tilt supplies a smooth family within the moment class, and a posterior-probability inequality converts its coverage requirement into a lower bound on expected length. We verify both directly.

We first verify the properties of the tilt. Since $0<1+\tanh(tg_P)<2$, we have $0<c_P(t)<2$ and, for every $r>0$,
\[
\E_{P_t}|X|^r\le\frac2{c_P\left(t\right)}\E_P|X|^r.
\]
In particular, the tilt introduces no additional moment assumption. The identities $\E_Pg_P=0$ and $\E_Pg_P^2=1$ give the mean formula in~\eqref{eq:localmeanparam}. For details of differentiation, write $m(t)=\E_P[g_P\tanh(tg_P)]$. The dominated convergence theorem gives
\[
\begin{aligned}
m'(t)&=\E_P\left[g_P^2\operatorname{sech}^2\left(tg_P\right)\right],
&c_P'(t)&=\E_P\left[g_P\operatorname{sech}^2\left(tg_P\right)\right],\\
\dot\mu_P(t)&=\sig\frac{m'(t)c_P(t)-m(t)c_P'(t)}{c_P(t)^2}.
\end{aligned}
\]
The two integrable envelopes are $g_P^2$ and $|g_P|$, since $\operatorname{sech}^2\le1$. They also justify continuity of both derivatives. At zero, $m(0)=0$, $m'(0)=1$, $c_P(0)=1$, and $c'_P(0)=0$, giving $\dot\mu_P(0)=\sig$. Only the second moment is needed. These are the differentiation-under-the-integral arguments underlying smooth tilts; compare \citet[Example~25.16]{vdV1998}. In particular,
\[
\inf_{|s|\le t}\dot\mu_P\left(s\right)\longrightarrow\sig
\qquad\text{as }t\downarrow0.
\]

As $t\to0$, the density ratio converges pointwise to one and is bounded by a fixed constant. Since $\mu_{P_t}\to\mu_P$, we may restrict to $t$ for which $|\mu_{P_t}-\mu_P|\le1$. Then $|X-\mu_{P_t}|^q\le2^{q-1}(|X-\mu_P|^q+1)$, an integrable envelope. Dominated convergence therefore gives
\[
\E_{P_t}|X-\mu_{P_t}|^q\longrightarrow\E_P|X-\mu_P|^q.
\]
Thus a strict moment inequality ensures $P_t\in\PP$ for all sufficiently small $|t|$. For $q=\infty$, write $R_P=\operatorname{ess\,sup}_P|X-\mu_P|$. Equivalence of $P_t$ and $P$ gives
\[
\operatorname{ess\,sup}_{P_t}|X-\mu_{P_t}|
\le R_P+|\mu_{P_t}-\mu_P|,
\]
which is less than $K$ for all sufficiently small $|t|$ if $R_P<K$.

Apply the Bayes lower-bound argument of \citet[Section~2.2]{EHS2005} to $\{P_s^{\otimes n}:|s|\le t\}$ with a uniform prior on $[-t,t]$. The prior predictive density relative to $P^{\otimes n}$ is $A_n(t)/(2t)$, and the posterior density of $s$ is
\[
\pi_n\left(s\mid X_1,\ldots,X_n\right)
=\frac{L_n\left(s\right)}{A_n\left(t\right)}\ind\{[-t,t]\}\left(s\right).
\]
Auxiliary randomness $U$ independent of the parameter and data leaves this posterior unchanged. Let
\[
J_n=\left\{s\in[-t,t]:\mu_{P_s}\in\CI\right\}.
\]
The inverse image $J_n$ is an interval because $s\mapsto\mu_{P_s}$ is strictly increasing. For two points $s_1<s_2$ in this interval, the mean value theorem gives
\[
\mu_{P_{s_2}}-\mu_{P_{s_1}}
\ge\left(s_2-s_1\right)\inf_{|s|\le t}\dot\mu_P\left(s\right).
\]
Both means belong to the reported interval, so their difference cannot exceed its width. Taking the supremum over the two points yields
\[
\operatorname{Leb}\left(J_n\right)
\le\frac{\Width}{\inf_{|s|\le t}\dot\mu_P\left(s\right)}.
\]
The elementary inequality $p\ind\{J\}\le\lambda\ind\{J\}+(p-\lambda)_+$, applied to the posterior density, now gives for every realized interval and $\lambda>0$, 
\[
\begin{aligned}
\Prb\left(s\in J_n\mid X_1,\ldots,X_n,U\right)
&=\int_{J_n}\pi_n\left(s\mid X_1,\ldots,X_n\right)\,ds\\
&\le\lambda\operatorname{Leb}\left(J_n\right)+
\int_{-t}^t\left(\pi_n\left(s\mid X_1,\ldots,X_n\right)-\lambda\right)_+\,ds.
\end{aligned}
\]
To average the posterior remainder, multiply it by the predictive density $A_n(t)/(2t)$ relative to $P^{\otimes n}$. Positivity of $A_n(t)$ gives
\[
\frac{A_n(t)}{2t}\left(\frac{L_n(s)}{A_n(t)}-\lambda\right)_+
=\frac{\left(L_n(s)-\lambda A_n(t)\right)_+}{2t}.
\]
Tonelli's theorem then identifies its expectation as $B_{n,t}^P(\lambda)$. The average posterior coverage equals the prior average of the frequentist coverage, which is at least $1-\alpha$ by honesty at every $P_s$. Consequently,
\[
1-\alpha\le
\frac{\lambda\E_{\mathrm{prior}}\Width}{\inf_{|s|\le t}\dot\mu_P\left(s\right)}
+B_{n,t}^{P}\left(\lambda\right).
\]
If the prior expected width is infinite, the conclusion is immediate.
Otherwise, nonnegativity of width and the preceding inequality give
\[
\begin{aligned}
\sup_{|s|\le t}\E_{P_s}\Width
&\ge\frac1{2t}\int_{-t}^t\E_{P_s}\Width\,ds\\
&\ge\left(\inf_{|s|\le t}\dot\mu_P(s)\right)
\frac{(1-\alpha-B_{n,t}^P(\lambda))_+}{\lambda}
\qquad(\lambda>0).
\end{aligned}
\]
Taking the supremum over $\lambda>0$ proves
\eqref{eq:localexpectedlower}. The same proof applies under honesty over $\mathcal P_{\infty,K}$ whenever the tilted family lies in that class.

\end{proof}

\paragraph{Remark on the Bayes--minimax argument.}
Two technical qualifications should be made explicit when using
the general duality argument of \citet{EHS2005}. The minimax interchange
in their Theorem~1 requires an appropriate convexity or convex-like
hypothesis in addition to weak-star compactness. For randomized
acceptance functions, convexity follows directly: if $a_1,a_2$ are
admissible and $0\le\theta\le1$, then
\[
a_\theta=\theta a_1+(1-\theta)a_2\in[0,1],\qquad
\E_Pa_\theta(X,\mu_P)
=\theta\E_Pa_1(X,\mu_P)+(1-\theta)\E_Pa_2(X,\mu_P)
\ge1-\alpha.
\]
Both risk and coverage are linear in the acceptance function.
In the averaging step of their Lemma~2, a normalized test function
should use a measurable set satisfying $0<\nu(A)<\infty$:
\[
h_A=\frac{\ind_A}{\nu(A)},\qquad
\int|h_A|\,d\nu=1.
\]
Sigma-finiteness provides finite-measure sets on which to perform
that step. These are the conditions to check before applying the
general duality result; the present appendix does not require a
strong-duality assertion for arbitrary confidence sets.

Indeed, our argument uses only the direct inequality
\[
\inf_I\sup_{|s|\le t}\E_{P_s}\operatorname{Width}(I)
\ge\inf_I\frac1{2t}\int_{-t}^t
       \E_{P_s}\operatorname{Width}(I)\,ds,
\]
where the infima range over honest intervals, together with the
posterior positive-part inequality proved above. Coverage is imposed
at every tilted law, and the parameter interval has finite Lebesgue
measure. No interchange of an infimum and a supremum, least-favourable
prior, or attainment of the Bayes lower bound is needed.

\subsection{Gaussian limits and minimax consequences}\label{app:localrate}
The local construction also removes the Gaussian-submodel restriction in Corollary~\ref{cor:rate}. Recall the variance-restricted minimax expected width $\mathcal M_n(v)$ from~\eqref{eq:variancerisk}.

\begin{corollary}[Expected width over the full variance range]\label{cor:localrate}
For every $0\le v\le K$ and $n\ge1$, the following bounds hold. In the second line, the supremum ranges over $P,t$ satisfying the conditions of Theorem~\ref{thm:locallower} and $\sup_{|s|\le t}\sigma_{P_s}\le v$, with value zero if there is no such pair:
\begin{equation}\label{eq:localratebounds}
\begin{aligned}
\mathcal M_n\left(v\right)&\ge2d_n\left(\alpha\right),\\
\mathcal M_n\left(v\right)&\ge\sup_{P,t}
\left\{\left(\inf_{|s|\le t}\dot\mu_P\left(s\right)\right)\ell_{n,\alpha}\left(P,t\right)\right\},\\
\mathcal M_n\left(v\right)&\le\frac{2z_{\alpha/2}v}{\sqrt n}
+\frac{2C_{q,\alpha}K}{n^{1-1/q}},
\end{aligned}
\end{equation}
where $C_{q,\alpha}<\infty$ is supplied by Theorem~\ref{thm:construction}. Consequently,
$\mathcal M_n(v)\asymp_{q,\alpha}v/\sqrt n+K n^{-1+1/q}$ uniformly over $n\ge1$ and $0\le v\le K$, including sequences $v=v_n\to0$. Moreover,
\begin{equation}\label{eq:sharpvariance}
\begin{aligned}
\liminf_{n\to\infty}\inf_{0<v\le K}
\frac{\sqrt n\,\mathcal M_n\left(v\right)}v&\ge2z_{\alpha/2},\\
\lim_{n\to\infty}\sqrt n\,\mathcal M_n\left(v\right)&=2z_{\alpha/2}v
\qquad\left(0<v\le K\text{ fixed}\right).
\end{aligned}
\end{equation}
With randomized intervals, replace the first lower bound in~\eqref{eq:localratebounds} by~\eqref{eq:randomatomlower}; the same rate and limiting constants hold.
\end{corollary}

If $\mathcal M_n$ is instead defined using honesty and variance-restricted risk over $\mathcal P_{\infty,K}$, the parametric lower bound in~\eqref{eq:localratebounds} and both limits in~\eqref{eq:sharpvariance} remain valid. Theorem~\ref{thm:boundedwald} supplies the corresponding upper bound, and Proposition~\ref{prop:boundedatom} gives the point-mass contribution of order $K/n$. An uncorrected Gaussian lower bound need not hold at finite $n$: when $n=1$, the interval $[X_1-K,X_1+K]$ has coverage one over $\mathcal P_{\infty,K}$ and width $2K$, which is less than $2z_{\alpha/2}K$ if $z_{\alpha/2}>1$.

\begin{proof}
The finite-sample inequalities follow from the preceding results. For the sharp Gaussian constant, we first approximate the tilted likelihood by a Gaussian likelihood on each fixed local neighborhood. We then control the posterior averages, and finally choose a family whose scaling makes the resulting bound uniform in the variance cap $v$.

The subclass in~\eqref{eq:variancerisk} contains every point mass, which gives the first bound in~\eqref{eq:localratebounds}. For any tilted family satisfying the conditions of Theorem~\ref{thm:locallower} and having standard deviation at most $v$, Theorem~\ref{thm:locallower} gives the second bound. The upper bound is~\eqref{eq:constructionmean}.

\paragraph{The likelihood on a local neighborhood.}
We establish the Gaussian limit of the likelihood quantities for an arbitrary fixed $P$ with positive finite variance. This is a direct verification of local asymptotic normality, the normal likelihood approximation treated in \citet[Chapter~7]{vdV1998}. Set $g_i=g_P(X_i)$ and $Z_n=n^{-1/2}\sum_{i=1}^n g_i$. The identity $1+\tanh u=e^u/\cosh u$ gives the exact formula
\begin{equation}\label{eq:tanhloglikelihood}
\log\frac{dP_t^{\otimes n}}{dP^{\otimes n}}
=t\sum_{i=1}^n g_i-\sum_{i=1}^n\log\cosh\left(tg_i\right)-n\log c_P\left(t\right).
\end{equation}
Differentiation under the expectation gives
\[
c_P'(t)=\E_P[g_P\operatorname{sech}^2(tg_P)],\qquad
c_P''(t)=-2\E_P[g_P^2\operatorname{sech}^2(tg_P)\tanh(tg_P)].
\]
The integrable envelopes $|g_P|$ and $2g_P^2$ justify these
derivatives and their continuity. Thus
$c_P(0)=1$, $c_P'(0)=c_P''(0)=0$, and
\[
c_P(t)=1+o(t^2),\qquad
n\sup_{|u|\le a}|\log c_P(u/\sqrt n)|\longrightarrow0
\quad(a<\infty).
\] Also, $\log\cosh u=u^2/2+o(u^2)$ and $0\le\log\cosh u\le u^2/2$. Dominated convergence, using $g_P^2$ as an integrable envelope, implies for every fixed $C<\infty$ that
\[
\sup_{|t|\le C/\sqrt n}
\left|\sum_{i=1}^n\log\cosh\left(tg_i\right)
-\frac{t^2}{2}\sum_{i=1}^n g_i^2\right|
\longrightarrow0\quad\text{in }L^1\left(P^{\otimes n}\right).
\]
For a detailed bound, define $r(x)=\log\cosh(x)/x^2-1/2$ for $x\ne0$ and $r(0)=0$. Then $r$ is continuous at zero and $|r(x)|\le1/2$. The expectation of the displayed supremum is at most
\[
C^2\E_P\left[g_P^2\sup_{|s|\le C/\sqrt n}\left|r\left(sg_P\right)\right|\right]\longrightarrow0,
\]
by dominated convergence. Also $c_P(t)=1+o(t^2)$ implies $\sup_{|u|\le a}n|\log c_P(u/\sqrt n)|\to0$. The remainder after subtracting $uZ_n-u^2/2$ is bounded by
\[
\begin{aligned}
\sup_{|u|\le a}|R_n(u)|
&\le\frac{a^2}{2}\left|\frac1n\sum_i g_i^2-1\right|
+\frac{a^2}{n}\sum_i g_i^2
   \sup_{|s|\le a/\sqrt n}|r(sg_i)|\\
&\quad+n\sup_{|u|\le a}|\log c_P(u/\sqrt n)|.
\end{aligned}
\]
The first term tends to zero by the law of large numbers, the second
in $L_1$ by the preceding dominated-convergence bound, and the third
deterministically. Together with the central limit theorem, this yields
\begin{equation}\label{eq:localLANfinite}
\log L_n\left(\frac u{\sqrt n}\right)=uZ_n-\frac{u^2}{2}+R_n\left(u\right),
\qquad
\sup_{|u|\le a}|R_n\left(u\right)|\xrightarrow{P}0,
\qquad Z_n\overset{d}{\to} N\left(0,1\right).
\end{equation}
No moment beyond the second is used in this likelihood expansion.

\paragraph{Controlling expectations as well as distributions.}
Convergence in distribution alone is not enough to pass to posterior expectations. We therefore bound second moments. Write $\Gamma_{n,t}(P)=\sup_{|s|\le t}\E_P L_n(s)^2$. Independence gives
\begin{equation}\label{eq:localLRsecondmoment}
\E_P L_n\left(t\right)^2
=\left(1+\frac{\operatorname{Var}_P\left(\tanh\left(tg_P\right)\right)}{c_P\left(t\right)^2}\right)^n
\le\left(1+\frac{t^2}{\left(1-|t|\right)^2}\right)^n,
\qquad |t|<1.
\end{equation}
Here $c_P(t)\ge1-|t|\E_P|g_P|\ge1-|t|$, and $\operatorname{Var}_P(\tanh(tg_P))\le\E_P\tanh^2(tg_P)\le t^2$. Moreover, $\tanh(tg_P)/t\to g_P$ in $L^2(P)$: pointwise convergence and $|\tanh(tg_P)/t|\le|g_P|$ allow dominated convergence for the squared difference. Hence $\operatorname{Var}(\tanh(tg_P))/t^2\to1$ and $c_P(t)\to1$. These limits are uniform for $0<|t|\le a/\sqrt n$ simply because the interval shrinks to zero. Substituting $t=u/\sqrt n$ and using $n\log(1+u^2(1+o(1))/n)=u^2+o(1)$ shows, uniformly over $|u|\le a$, that
\begin{equation}\label{eq:tiltsecondmomentlimit}
\log\E_P L_n\left(\frac u{\sqrt n}\right)^2=u^2+o\left(1\right),
\qquad
\Gamma_{n,a/\sqrt n}\left(P\right)\longrightarrow e^{a^2}.
\end{equation}
For any fixed finite $n,t$, compactness of $[-t,t]$, positivity of $c_P$, and boundedness of $\tanh$ also imply $\Gamma_{n,t}(P)<\infty$.

For a nonnegative continuous function $L$ on $[-a,a]$, define
\[
F_{a,\lambda}\left(L\right)
=\frac1{2a}\int_{-a}^a
\left(L\left(u\right)-\lambda\int_{-a}^aL\left(v\right)\,dv\right)_+\,du.
\]
The inequality $|x_+-y_+|\le|x-y|$ shows that
\[
\left|F_{a,\lambda}\left(L\right)-F_{a,\lambda}\left(M\right)\right|
\le\left(1+2a\lambda\right)\|L-M\|_\infty.
\]
Thus this functional is continuous in the uniform norm. The change of variable $u=\sqrt n\,s$ gives
\[
0\le F_{a,\lambda}\left(L\right)\le\frac1{2a}\int_{-a}^aL\left(u\right)\,du,
\qquad
B_{n,a/\sqrt n}^{P}\left(\lambda\sqrt n\right)
=\E_P F_{a,\lambda}\left(u\mapsto L_n\left(u/\sqrt n\right)\right).
\]
Put $\mathcal L_n(u)=L_n(u/\sqrt n)$ and $f_z(u)=e^{uz-u^2/2}$.
Equation~\eqref{eq:localLANfinite} gives
\[
\|\mathcal L_n-f_{Z_n}\|_\infty
\le e^{a|Z_n|}\left(e^{\|R_n\|_\infty}-1\right)=o_P(1).
\]
The map $z\mapsto f_z$ is continuous into $C([-a,a])$. Thus
$\mathcal L_n\Rightarrow f_Z$ in that space, with $Z\sim N(0,1)$.
For $V_n=F_{a,\lambda}(\mathcal L_n)$, Jensen's inequality gives
\[
\E_PV_n^2
\le\frac1{2a}\int_{-a}^a\E_PL_n(u/\sqrt n)^2\,du
\le\Gamma_{n,a/\sqrt n}(P).
\]
The right side is bounded uniformly in $n$ by
\eqref{eq:tiltsecondmomentlimit} (finitely many initial values are finite).
Consequently,
\[
\sup_n\E_P[V_n\ind\{V_n>M\}]
\le\frac{\sup_n\E_PV_n^2}{M}\longrightarrow0.
\]
The continuous mapping theorem gives convergence in distribution of
$V_n$, and this uniform integrability permits convergence of its
expectations \citep[Sections~2--3]{Billingsley1999}. For every fixed $a,\lambda>0$, 
\begin{equation}\label{eq:localBayesGaussianlimit}
B_{n,a/\sqrt n}^{P}\left(\lambda\sqrt n\right)\longrightarrow
B_a^{\mathrm G}\left(\lambda\right)
:=\E\left[F_{a,\lambda}\left(u\mapsto e^{uZ-u^2/2}\right)\right],
\qquad Z\sim N\left(0,1\right).
\end{equation}

\paragraph{Removing the boundary of the Gaussian prior.}
The likelihood ratio of $N(u,1)$ relative to $N(0,1)$ at $Z$ is $e^{uZ-u^2/2}$. Thus the last expression is exactly the same posterior functional in the Gaussian experiment $Y=u+Z$ with $u$ uniform on $[-a,a]$. Let
\[
s_a\left(y\right)=\int_{-a}^a\phi\left(y-u\right)\,du,
\qquad
\pi_a^{\mathrm G}\left(u\mid y\right)
=\frac{\phi\left(y-u\right)\ind\{[-a,a]\}\left(u\right)}{s_a\left(y\right)},
\]
where $\phi$ is the standard normal density. The predictive density of $Y$ is $s_a(y)/(2a)$. The posterior is $N(y,1)$ conditioned to lie in $[-a,a]$, an event with unconditioned probability $s_a(y)$. With total variation defined as $\sup_A|P(A)-Q(A)|$, direct integration gives
\[
\begin{aligned}
\TV(\pi_a^{\mathrm G}(\cdot\mid y),N(y,1))
&=\frac12\int_{\R}
 \left|\frac{\ind\{|u|\le a\}}{s_a(y)}-1\right|\phi(y-u)\,du\\
&=1-s_a(y).
\end{aligned}
\] The functional
\[
p\longmapsto\int_{\R}\left(p\left(u\right)-\lambda\right)_+\,du
=\sup_{A}\left\{\int_Ap\left(u\right)\,du-\lambda\operatorname{Leb}\left(A\right)\right\}
\]
is Lipschitz with constant one in total variation: for each fixed $A$, the two probabilities differ by at most that distance, and taking suprema preserves this bound. The equality follows by choosing $A=\{p>\lambda\}$; it has finite Lebesgue measure because $\lambda\operatorname{Leb}(A)\le1$. Consequently,
\begin{equation}\label{eq:localBayesboundary}
\left|B_a^{\mathrm G}\left(\lambda\right)
-\int_{\R}\left(\phi\left(u\right)-\lambda\right)_+\,du\right|
\le\frac1{2a}\int_{\R}s_a\left(y\right)\left(1-s_a\left(y\right)\right)\,dy
\le\frac1{a\sqrt\pi}.
\end{equation}
For the last inequality, let $H$ be uniform on $[-a,a]$ and $Z,Z'$ independent standard normals, independent of $H$. Given $Y=H+Z$, the probability that $Y+Z'$ falls outside $[-a,a]$ is $1-s_a(Y)$. Thus the middle expression is $\Prb(|H+Z+Z'|>a)$. For a fixed displacement $d$, the fraction of $h\in[-a,a]$ with $h+d$ outside that interval is $\min\{|d|/(2a),1\}$. Consequently,
\[
\begin{aligned}
\frac1{2a}\int s_a(y)(1-s_a(y))\,dy
&=\Prb(|H+Z+Z'|>a)\\
&=\E\min\left\{\frac{|Z+Z'|}{2a},1\right\}
\le\frac{\E|N(0,2)|}{2a}=\frac1{a\sqrt\pi}.
\end{aligned}
\]

Set $z=z_{\alpha/2}$ and $\lambda=\phi(z)$. Then
\[
\int_{\R}\left(\phi\left(u\right)-\phi\left(z\right)\right)_+\,du
=1-\alpha-2z\phi\left(z\right).
\]
In the definition of $\ell_{n,\alpha}(P,a/\sqrt n)$, evaluate the supremum at $\lambda\sqrt n$. Equations~\eqref{eq:localBayesGaussianlimit}--\eqref{eq:localBayesboundary} give
\begin{equation}\label{eq:localconstantlimit}
\liminf_{n\to\infty}\sqrt n\,\ell_{n,\alpha}\left(P,\frac a{\sqrt n}\right)
\ge\left(2z-\frac1{a\sqrt\pi\,\phi\left(z\right)}\right)_+.
\end{equation}
\paragraph{Uniformity in the variance cap.}
We use one fixed standardized law, so no uniform likelihood limit
over changing laws is needed. Let $G=(\delta_{-1}+\delta_1)/2$.
Fix $0<r<1$ and, for $0<v\le K$, let $P_v$ be the law of $rvZ$
with $Z\sim G$. The standardized score is $Z$, and symmetry gives
$c_{P_v}(s)=1$. The tilted law has the explicit formulas
\[
\begin{aligned}
P_{v,s}(\{rv\})&=\frac{1+\tanh s}{2},&
P_{v,s}(\{-rv\})&=\frac{1-\tanh s}{2},\\
\mu_{P_{v,s}}&=rv\tanh s,&
\dot\mu_{P_v}(s)&=rv\operatorname{sech}^2s,\\
\sigma_{P_{v,s}}&=rv\operatorname{sech}s\le v.&
\end{aligned}
\]
Its centered support radius satisfies, for $|s|\le a/\sqrt n$,
\[
\operatorname*{ess\,sup}_{P_{v,s}}|X-\mu_{P_{v,s}}|
=rv(1+|\tanh s|)
\le rK(1+a/\sqrt n)<K
\]
whenever $n>(ra/(1-r))^2$. This threshold is independent of $v$.
The whole neighborhood therefore lies in both $\PP$ and
$\mathcal P_{\infty,K}$ and has standard deviation at most $v$.
Its likelihood and the functional $\ell_{n,\alpha}$ depend only on
$G$, so \eqref{eq:localratebounds} implies
\[
\inf_{0<v\le K}\frac{\sqrt n\,\mathcal M_n(v)}v
\ge r\operatorname{sech}^2(a/\sqrt n)
       \sqrt n\,\ell_{n,\alpha}(G,a/\sqrt n).
\]
For fixed $a,r$, take the limit inferior and use
\eqref{eq:localconstantlimit} to obtain
\[
\liminf_n\inf_{0<v\le K}\frac{\sqrt n\,\mathcal M_n(v)}v
\ge r\left(2z_{\alpha/2}
-\frac1{a\sqrt\pi\phi(z_{\alpha/2})}\right)_+.
\]
First let $a\to\infty$ and then $r\uparrow1$. This proves the first
assertion of \eqref{eq:sharpvariance}. For fixed $v>0$, the upper bound
gives
\[
\limsup_n\sqrt n\,\mathcal M_n(v)
\le2z_{\alpha/2}v
+2C_{q,\alpha}K\lim_n n^{-1/2+1/q}
=2z_{\alpha/2}v,
\]
which proves the second assertion.

\paragraph{The rate for all sample sizes.}
Fix $r$ and $a$ so that the preceding lower constant is positive.
There are $c_G>0$ and an integer $N_0$, depending only on $\alpha$,
such that
\[
\mathcal M_n(v)\ge c_G v/\sqrt n
\qquad(n\ge N_0, 0\le v\le K).
\]
The positive limit of $n^{1-1/q}d_n(\alpha)/K$ and positivity of
each of its finitely many initial values give
\[
c_A:=\inf_{n\ge1}\frac{2n^{1-1/q}d_n(\alpha)}K>0,
\qquad
\mathcal M_n(v)\ge c_AK n^{-1+1/q}.
\]
For $n<N_0$ and $v\le K$,
\[
\frac v{\sqrt n}+Kn^{-1+1/q}
\le(1+N_0^{1/2-1/q})Kn^{-1+1/q}.
\]
For $n\ge N_0$, use $\max(x,y)\ge(x+y)/2$. Combining the two
sample-size ranges yields the lower rate bound with, for example,
\[
c_{q,\alpha}
=\min\left\{\frac{\min(c_G,c_A)}2,
             \frac{c_A}{1+N_0^{1/2-1/q}}\right\}>0.
\]
For randomized intervals, fix $\gamma=(1+\alpha)/2$ in
\eqref{eq:randomatomlower}; the same argument uses
$2(1-\alpha/\gamma)d_n(\gamma)$ in place of $2d_n(\alpha)$.
For $\mathcal P_{\infty,K}$, replace these atom bounds by
\eqref{eq:boundedatom} or \eqref{eq:boundedrandomatom} and set
$1/q=0$ in the rate comparison. The same two-point tilted family
and Theorem~\ref{thm:boundedwald} prove both Gaussian limits there.
\end{proof}

\subsection{Finite-sample width probabilities}\label{app:localtail}
The same tilted family yields a finite-sample version of the width lower-bound argument in \citet[Theorem~2.1]{RW2000}. For $u>0$, the minimum Bayes probability of estimating the tilt parameter with error greater than $u$, under the uniform prior on $[-t,t]$, is
\begin{equation}\label{eq:localBayesrisk}
r_{n,t}^{P}\left(u\right)
=1-\frac1{2t}\E_P\left[
\sup_{a\in\R}\int_{[-t,t]\cap[a-u,a+u]}L_n\left(s\right)\,ds\right].
\end{equation}
Put $\Gamma_{n,t}(P)=\sup_{|s|\le t}\E_P L_n(s)^2<\infty$. Under the conditions of Theorem~\ref{thm:locallower}, every honest interval, including a randomized one, satisfies
\begin{equation}\label{eq:localwidthtail}
\Prb_P\left(\Width>2u\inf_{|s|\le t}\dot\mu_P\left(s\right)\right)
\ge\frac{\left(r_{n,t}^{P}\left(u\right)-\alpha\right)_+^2}{\Gamma_{n,t}\left(P\right)}.
\end{equation}
For each fixed $P$ with positive finite variance, taking neighborhoods of size $t=a/\sqrt n$ gives
\begin{equation}\label{eq:localBayesrisklimit}
\begin{aligned}
\lim_{a\to\infty}\lim_{n\to\infty}r_{n,a/\sqrt n}^{P}\left(\frac u{\sqrt n}\right)&=2\Phi\left(-u\right),\\
\lim_{n\to\infty}\Gamma_{n,a/\sqrt n}\left(P\right)&=e^{a^2}
\qquad\left(a>0\text{ fixed}\right).
\end{aligned}
\end{equation}
Also, $\inf_{|s|\le a/\sqrt n}\dot\mu_P(s)\to\sig$. If $\E_P|X-\mu_P|^q<K^q$, these neighborhoods lie in $\PP$ for all sufficiently large $n$. Hence, for every such $P$ with $\sig>0$,
\begin{equation}\label{eq:localnonconcentration}
\liminf_{n\to\infty}\Prb_P\left(\Width>\frac{2u\sig}{\sqrt n}\right)>0,
\qquad 0<u<z_{\alpha/2}.
\end{equation}
This is a width obstruction at a fixed $P$, obtained from the finite-sample bound~\eqref{eq:localwidthtail}. The same conclusion holds under honesty over $\mathcal P_{\infty,K}$ when $\operatorname{ess\,sup}_P|X-\mu_P|<K$.

\begin{proof}[Proof of \eqref{eq:localwidthtail}--\eqref{eq:localnonconcentration}]
We turn a short confidence interval into an accurate estimator of the tilt parameter by taking its midpoint in parameter space. A Bayes lower bound for estimation error then forces a positive probability of a long interval. A likelihood-ratio second-moment bound transfers that probability back to the original law $P$.

Under the uniform prior on $[-t,t]$, an estimate $a$ has conditional success probability $\int_{[-t,t]\cap[a-u,a+u]}L_n(s)\,ds/A_n(t)$. Maximizing this probability over $a$ and averaging against the predictive density $A_n(t)/(2t)$ gives~\eqref{eq:localBayesrisk}. The objective is a continuous function of $a$, and centers outside $[-t-u,t+u]$ cannot improve it. Measurability can also be checked by taking the supremum over rational centers; choosing the first rational center within $1/m$ of that supremum gives measurable rules with risks tending to the displayed value. Independent auxiliary randomization only averages these conditional success probabilities and cannot improve their supremum.

Let $T_n$ be the midpoint of $\{s\in[-t,t]:\mu_{P_s}\in\CI\}$, taking $T_n=0$ if this set is empty. This set is an interval contained in $[-t,t]$. Its length is at most the reported width divided by the infimum of the mean derivative, as in the proof of Theorem~\ref{thm:locallower}; every point in an interval is within half its length of its midpoint. If the interval covers $\mu_{P_s}$, the mean value theorem implies that
\[
|T_n-s|\le\frac{\Width}{2\inf_{|v|\le t}\dot\mu_P\left(v\right)}.
\]
Consequently, for every $|s|\le t$,
\[
\Prb_{P_s}\left(|T_n-s|>u\right)
\le\alpha+\Prb_{P_s}\left(\Width>2u\inf_{|v|\le t}\dot\mu_P\left(v\right)\right).
\]
Write $A$ for the width event on the right. Cauchy--Schwarz gives
\[
\Prb_{P_s}\left(A\right)
=\E_P\left[L_n\left(s\right)\ind\{A\}\right]
\le\Gamma_{n,t}\left(P\right)^{1/2}\Prb_P\left(A\right)^{1/2}.
\]
The likelihood ratio is unchanged by independent auxiliary randomization. Average over the uniform prior to obtain
\[
\begin{aligned}
r_{n,t}^P(u)
&\le\frac1{2t}\int_{-t}^t\Prb_{P_s}(|T_n-s|>u)\,ds\\
&\le\alpha+\sqrt{\Gamma_{n,t}(P)\Prb_P(A)}.
\end{aligned}
\]
Subtracting $\alpha$, taking the positive part, and squaring proves
\eqref{eq:localwidthtail}.

For fixed $P,a,u$, the change of variable $v=\sqrt n\,s$, together with the likelihood convergence and uniform integrability proved in Appendix~\ref{app:localrate}, gives
\[
r_{n,a/\sqrt n}^{P}\left(\frac u{\sqrt n}\right)\longrightarrow r_a^{\mathrm G}\left(u\right),
\]
the Bayes error in the Gaussian experiment with a uniform prior on $[-a,a]$. Indeed, the functional
\[
L\longmapsto\frac1{2a}\sup_{w\in\R}
\int_{[-a,a]\cap[w-u,w+u]}L\left(v\right)\,dv
\]
is Lipschitz with constant at most one in the uniform norm: every integration interval has length at most $2a$, and $|\sup f-\sup g|\le\sup|f-g|$. It is bounded by $(2a)^{-1}\int_{-a}^aL(v)\,dv$, whose second moments were bounded in Appendix~\ref{app:localrate}. Thus the continuous mapping and uniform-integrability argument from that appendix applies without any additional assumption. For the untruncated $N(y,1)$ posterior, the mass of an interval
with center $y+d$ and radius $u$ is
\[
H(d)=\Phi(d+u)-\Phi(d-u),\qquad
H'(d)=\phi(d+u)-\phi(d-u)\le0\quad(d\ge0).
\]
Symmetry gives $H(-d)=H(d)$, so the maximum is attained at $d=0$
and equals $1-2\Phi(-u)$. The difference from the largest such mass under the truncated posterior is at most their total variation distance. By~\eqref{eq:localBayesboundary},
\[
\left|r_a^{\mathrm G}\left(u\right)-2\Phi\left(-u\right)\right|\le\frac1{a\sqrt\pi}.
\]
Letting $a\to\infty$, and using~\eqref{eq:tiltsecondmomentlimit} for $\Gamma_{n,a/\sqrt n}(P)$, proves~\eqref{eq:localBayesrisklimit}.
Finally, fix $0<u<w<z_{\alpha/2}$ and choose a finite $a$ with
\[
\frac1{a\sqrt\pi}<2\Phi(-w)-\alpha.
\]
Then $r_a^{\mathrm G}(w)>\alpha$. For this fixed $a$, continuity of
the mean derivative gives, for all sufficiently large $n$,
\[
w\inf_{|s|\le a/\sqrt n}\dot\mu_P(s)>u\sig.
\]
Apply \eqref{eq:localwidthtail} with $t=a/\sqrt n$ and tolerance
$w/\sqrt n$. Its width threshold exceeds $2u\sig/\sqrt n$, so
its width event is contained in $\{\Width>2u\sig/\sqrt n\}$.
Consequently,
\[
\begin{aligned}
\liminf_n\Prb_P\left(\Width>\frac{2u\sig}{\sqrt n}\right)
&\ge\liminf_n
\frac{(r_{n,a/\sqrt n}^P(w/\sqrt n)-\alpha)_+^2}
     {\Gamma_{n,a/\sqrt n}(P)}\\
&=(r_a^{\mathrm G}(w)-\alpha)^2e^{-a^2}>0.
\end{aligned}
\]
The strict moment or centered-support condition ensures that the
tilts lie in the model for these sufficiently large $n$. The choice
of $a$ remains fixed when $n$ tends to infinity, so the positive
lower bound is not lost through the factor $e^{-a^2}$.
\end{proof}
\end{document}